\documentclass[a4paper, reqno, twoside, 10pt]{amsart}

\usepackage{amsmath,amssymb,amscd,mathtools}
\usepackage{booktabs,mathrsfs,array}
\usepackage{enumitem}

\usepackage[T1]{fontenc}
\usepackage{microtype}
\usepackage{newtxtext,newtxmath}
\usepackage{helvet}
\usepackage{courier}

\usepackage[hidelinks]{hyperref}

\newtheorem{theorem}{Theorem}[section]
\newtheorem{maintheorem}{Theorem}

\newtheorem{lemma}[theorem]{Lemma}
\newtheorem{proposition}[theorem]{Proposition}
\newtheorem*{proposition*}{Proposition}
\newtheorem{corollary}[theorem]{Corollary}

\newtheorem*{conjecture*}{Conjecture}

\theoremstyle{definition}

\newtheorem{definition}[theorem]{Definition}

\newtheorem{example}[theorem]{Example}

\newtheorem{remark}[theorem]{Remark}
\newtheorem*{remark*}{Remark}

\numberwithin{equation}{section}

\DeclareMathOperator{\Hom}{Hom}

\DeclareMathOperator{\im}{im}

\DeclareMathOperator{\Supp}{Supp}

\DeclareMathOperator{\Aut}{Aut}

\hypersetup{pdftitle={Q-Gorenstein smoothings of quotient-cusp singularities}, pdfauthor={Heesang Park and Dongsoo Shin}, pdfsubject={Equivariant smoothability and smoothing components of quotient-cusp singularities}, pdfkeywords={quotient-cusp, Q-Gorenstein smoothing, canonical cover, anticanonical pair, triangulation, Milnor fiber}}

\begin{document}
\title[Smoothings of quotient-cusp singularities]{\(\mathbb{Q}\)-Gorenstein smoothings of quotient-cusp singularities}

\author[H. Park]{Heesang Park}

\address{Department of Mathematics, Konkuk University, Seoul, Republic of Korea}

\email{HeesangPark@konkuk.ac.kr}

\author[D. Shin]{Dongsoo Shin}

\address{Department of Mathematics, Chungnam National University, Daejeon, Republic of Korea}

\email{dsshin@cnu.ac.kr}


\thanks{Corresponding author: Dongsoo Shin (dsshin@cnu.ac.kr).}



\begin{abstract}
We study \(\mathbb{Q}\)-Gorenstein smoothings of a quotient-cusp singularity \((X,0)\). Let \(p_X\colon (X^\#,0) \to (X,0)\) be the canonical cover of \((X,0)\) with covering involution \(\iota\). Suppose that \((X^\#,0)\) admits an \(\iota\)-equivariant smoothing with trivial action on the base. We prove that its dual cycle \(D\) can be realized as an anticanonical cycle on a smooth rational surface \(Y\) so that the reflection of \(D\) induced by \(\iota\) extends to a holomorphic antisymplectic involution of \(Y\) acting freely on \(Y \setminus D\). Together with the converse proved by Simonetti, this gives a geometric criterion for the existence of a \(\mathbb{Q}\)-Gorenstein smoothing of \((X,0)\). We next consider an arbitrary quotient-cusp \((X,0)\) whose canonical cover \((X^\#,0)\) is not a complete intersection. From the ordered resolution graph of \((X,0)\), we construct a finite set \(\mathcal{K}(X)\) of integer sequences, called admissible ordered chains, using triangulations of a polygon. We prove that \((X,0)\) admits a \(\mathbb{Q}\)-Gorenstein smoothing if and only if \(\mathcal{K}(X) \ne \varnothing\). For each \(\mathbb{Q}\)-Gorenstein smoothing component \(B\) of \((X,0)\), the Milnor fiber \(F_B\), together with its boundary identification, determines a chain \(\kappa(B) \in \mathcal{K}(X)\). Conversely, for each \(k \in \mathcal{K}(X)\), we construct a \(\mathbb{Q}\)-Gorenstein smoothing of \((X,0)\) and prove that every resulting component \(B\) satisfies \(\kappa(B) = k\). When the fundamental cycle of \((X,0)\) is reduced, \(\kappa\) classifies the \(\mathbb{Q}\)-Gorenstein smoothing components of \((X,0)\) up to diagonal automorphisms.
\end{abstract}

\maketitle

\section{Introduction}\label{sec:introduction}

We determine which quotient-cusp singularities admit a \(\mathbb{Q}\)-Gorenstein smoothing and study how to distinguish the components of such smoothings. Our existence criterion depends only on the resolution graph. When the canonical cover is not a complete intersection, the criterion amounts to finding a triangulation of a polygon subject to bounds on its vertex incidences. We recover an ordered chain of these incidences from the Milnor fiber with its boundary identification. If, in addition, the fundamental cycle is reduced, the chain determines the component up to diagonal automorphisms.

A quotient-cusp singularity \((X,0)\) is a rational surface singularity of canonical index two whose canonical cover \((X^\#,0)\) is a cusp. Let \(p_X\colon (X^\#,0) \to (X,0)\) be the covering map and \(\iota\) its covering involution. We write \(X\) and \(X^\#\) for these singularities. The exceptional divisor on the minimal resolution of \(X\) consists of a chain of smooth rational curves of self-intersections \(-b_1,\ldots,-b_\ell\) and two additional \((-2)\)-curves at each end. Here \(\ell \ge 2\), \(b_i \ge 2\) for all \(i\), and some \(b_i > 2\). We write \(X = Q(b_1,\ldots,b_\ell)\). The involution \(\iota\) acts freely on \(X^\#\setminus\{0\}\) and acts by \(-1\) on a generator of \(\omega_{X^\#}\). We call an involution admitting such a generator \emph{antisymplectic}. A smoothing of \(X\) is \(\mathbb{Q}\)-Gorenstein if and only if it lifts to an \(\iota\)-equivariant smoothing of \(X^\#\) with trivial action on the base (see Corollary~\ref{def:cor:equivariant-smoothing-only} and its proof).

Let \(D\) be the cycle dual to the exceptional cycle of \(X^\#\), with the reflection prescribed by the covering involution. A pair \((Y,D)\), where \(Y\) is a smooth rational surface and \(D \in |-K_Y|\) is a cycle of rational curves, is called a \emph{Looijenga pair}, or a rational anticanonical pair. An involution of the pair is antisymplectic if it acts by \(-1\) on \(H^0(Y,K_Y+D)\). Looijenga's compactification associates such a pair to a smoothing of a cusp, with the Milnor fiber diffeomorphic to the complement of an open plumbing neighborhood of \(D\) (see Looijenga~\cite{Looijenga1981}). Simonetti~\cite[Theorem~0.2]{Simonetti} proved that a Looijenga pair carrying an antisymplectic involution inducing the prescribed reflection and acting freely on \(Y\setminus D\) gives an equivariant smoothing of \(X^\#\). Our first result proves the converse for equivariant smoothings with trivial action on the base, answering Simonetti's question~\cite[Conjecture~3.2]{Simonetti}. Together, these results give the following equivalence.

\begin{maintheorem}[Theorem~\ref{thm:simonetti-equivariant}]\label{thm:main-equivariant}
The canonical cover \(X^\#\) admits an \(\iota\)-equivariant smoothing with trivial action on the base if and only if its dual cycle \(D\) is anticanonical on a smooth rational surface \(Y\) admitting an antisymplectic involution that induces the prescribed reflection and acts freely on \(Y\setminus D\).
\end{maintheorem}

We explain the converse when the canonical cover is not a complete intersection. We extend the deck involution on the Milnor fiber to a free smooth involution \(g\) on Looijenga's compactification \(Y\). On the dual plumbing, \(g\) is antiholomorphic. Thus it is \(-g_*\) that permutes the boundary classes according to the prescribed reflection. We choose a period compatible with \(-g_*\) for which the pair has no internal \((-2)\)-curves. By prescribing the marked period on the two invariant boundary components, we arrange that the holomorphic involution obtained by Torelli on a deformation of the pair has normal eigenvalue \(-1\) at all four boundary fixed points. A fixed curve would then be an internal \((-2)\)-curve, and antisymplecticity excludes isolated fixed points off \(D\). We treat complete intersection covers separately at the end of Section~\ref{sec:necessity}.

Jiang~\cite[Theorem~1.2]{Jiang} considers finite group actions on cusps for which the quotient is again a cusp. He gives a criterion for the existence of an equivariant smoothing that induces a smoothing of the quotient. His proof of necessity uses a holomorphic group action on the Inoue--Hirzebruch surface. In our setting the quotient \(X\) has canonical index two, a case that Jiang discusses separately in \cite[Section~1.1]{Jiang}.

The covering involution \(\iota\) cannot extend to a holomorphic involution of the Inoue--Hirzebruch surface associated with \(X^\#\). Indeed, let \(L^\#\) and \(L\) be the links of \(X^\#\) and \(X\), respectively. Since \(L\) is a rational homology sphere, transfer for the double cover \(L^\# \to L\) gives \(1+\iota_* = 0\) on \(H_1(L^\#;\mathbb{Q})\). By Pinkham~\cite[Section~1]{Pinkham}, the complement of the two cycles in the surface is homeomorphic to \(\mathbb{R}\times L^\#\), and the inclusion of a collar of the end corresponding to \(X^\#\) induces an isomorphism on first homology. In Pinkham's notation, \(G(M,V) = \pi_1(L^\#)\), where \(M\) is the translation lattice and \(V = \langle\alpha\rangle\) is infinite cyclic. Since \(M/(\alpha-1)M\) is finite, the projection \((v,m) \mapsto v\) identifies \(H_1(L^\#;\mathbb{Q})\) with \(V\otimes_{\mathbb{Z}}\mathbb{Q} \simeq \mathbb{Q}\). By Pinkham~\cite[Section~2, Theorem on p.~304 and Corollary~(2) on p.~308]{Pinkham}, the action of every holomorphic automorphism of the surface on first homology fixes the \(v\)-coordinate. An extension of \(\iota\) would preserve the chosen end and hence act by \(+1\) on \(H_1(L^\#;\mathbb{Q})\), contradicting \(\iota_* = -1\).

We next express the existence criterion in terms of the ordered resolution graph. Put \(q = \sum_{i = 1}^{\ell}(b_i-2)\). By Karras's criterion, the canonical cover \(X^\#\) is a complete intersection precisely when \(q = 1\) or \(2\) (see Neumann and Wahl~\cite[Proposition~2.5]{NW}). In these two cases \(X\) has a unique \(\mathbb{Q}\)-Gorenstein smoothing component. In Corollary~\ref{cor:small-q} we deduce uniqueness from the smoothness of the equivariant deformation base of \(X^\#\). For earlier work on deformations of normalizations, rational quadruple points and \(\mathbb{Q}\)-Gorenstein smoothings of index two, see de Jong and van Straten~\cite{DJVS90,DJVS91,DJVS92} and Stevens~\cite{Stevens91Quad}.

For the triangulation criterion and the results on components, assume \(q \ge 3\). Fix an order on the central chain and label one half of the dual cycle \(D_0,D_1,\ldots,D_q\), starting at the end corresponding to \(b_\ell\) and ending at the one corresponding to \(b_1\). The reflection preserves \(D_0\) and \(D_q\) setwise. Write \(d_i = -D_i^2\). The weights \(d_0,d_q\) are even, and Lemma~\ref{lem:v26-dual-weights} computes all the \(d_i\) from the ordered graph. Put \(H = (d_0+d_q)/2\).

Label the vertices of a convex \(q\)-gon cyclically by \(1,\ldots,q\) and distinguish the vertex \(q\). For a triangulation, let \(\nu_i\) be the number of triangles containing vertex \(i\). An \emph{admissible ordered chain} is a tuple \(k = (k_1,\ldots,k_{q-1}) = (\nu_1,\ldots,\nu_{q-1})\) arising from a triangulation satisfying
\[
\nu_i \le d_i \quad (1 \le i < q),\quad \nu_q \le H.
\]
Write \(\mathcal{K}(X)\) for the finite set of admissible ordered chains. Since a triangulation has \(q-2\) triangles, the chain determines the remaining incidence \(\nu_q(k) = 3(q-2)-\sum_{i = 1}^{q-1}k_i\).

\begin{maintheorem}[Theorem~\ref{thm:QG-criterion}]\label{thm:main-smoothability}
A quotient-cusp \(X\) with \(q \ge 3\) admits a \(\mathbb{Q}\)-Gorenstein smoothing if and only if \(\mathcal{K}(X) \ne \varnothing\).
\end{maintheorem}

By Simonetti~\cite[Theorem~2.17 and Remark~2.19]{Simonetti}, the pair in Theorem~\ref{thm:main-equivariant} admits an equivariant toric presentation. The weights of the exchanged boundary components on the toric surface, together with half the sum of the two invariant weights, are the vertex incidences of a triangulation. Blowing up a free orbit of smooth boundary points increases the weights of two exchanged components by one each or the weight of one invariant component by two. Thus \(d_i-k_i\) counts blowup orbits on the \(i\)-th exchanged pair, and \(H-\nu_q(k)\) counts those on the two invariant components together. Conversely, these numbers prescribe the internal blowups needed to construct the pair (Proposition~\ref{sw:prop-triangulation-pair-equivalence}). This proves Theorem~\ref{thm:main-smoothability}.

By Corollary~\ref{cor:small-q}, every quotient-cusp with \(q \le 5\) admits a \(\mathbb{Q}\)-Gorenstein smoothing. For \(q = 6\) the polygon is a hexagon and the canonical cover has embedding dimension twelve. In this dimension exactly ten smoothable symmetric cusps, up to cyclic permutation and reversal of the cyclic weight sequence, admit no equivariant smoothing with trivial action on the base (Theorem~\ref{thm:dimension-twelve}). Nine occur in Simonetti's Table~1. The other three cusps in her table admit no ordinary smoothing (Proposition~\ref{prop:three-unsmoothable}). This proves Simonetti's Conjecture~3.6 (Corollary~\ref{cor:simonetti-twelve}). The tenth smoothable cusp is the canonical cover of \(Q(2,6,3,3)\). It lies outside Table~1 and is the unique counterexample to the assertion in \cite[Proposition~3.4]{Simonetti} for smoothable symmetric cusps of embedding dimension twelve (Remark~\ref{rem:Q2633}).

On the toric surface the entries \(k_i\) are the negatives of the self-intersections of the components of a reducible fiber of a rational ruling. Let \(Z\) be the cyclic quotient singularity with dual Hirzebruch--Jung sequence \((d_1,\ldots,d_{q-1})\). The smoothing components of \(Z\) are parametrized by bounded zero chains (see Christophersen~\cite{Christophersen1991} and Stevens~\cite{Stevens1991Cyclic}). Altmann~\cite[Section~4.2]{Altmann1998} describes the corresponding \(P\)-resolutions torically. Section~\ref{sec:cyclic-comparison} shows that the additional bound \(\nu_q(k) \le H\) selects precisely the chains for which the two reflected fibers can be completed with invariant boundary sections of self-intersections \(-d_0\) and \(-d_q\).

We next recover an admissible chain from each smoothing component. Let \(\mathscr{B}(X)\) denote the set of irreducible components of the reduced semi-universal deformation base of \(X\) on which a general arc induces a \(\mathbb{Q}\)-Gorenstein smoothing. For each \(B \in \mathscr{B}(X)\), let \(F_B\) be a Milnor fiber of a smoothing on \(B\), with its boundary identified with the link of \(X\). Let \(\mathcal{D}_X\) be the group of \emph{diagonal automorphisms} of \(X\), induced by torus translations in the affine torus-bundle description of \(X^\#\) that descend to the cusp and commute with the covering involution. We describe these translations in Section~\ref{sec:marked-components}. For \(g \in \Aut(X)\), the action on \(\mathscr{B}(X)\) is induced by replacing the central-fiber isomorphism \(\alpha\colon \mathcal{X}_0 \xrightarrow{\sim} X\) of a deformation by \(g\circ\alpha\). We restrict this action to \(\mathcal{D}_X\).

\begin{maintheorem}[Proposition~\ref{mc:recovery} and Theorem~\ref{thm:input-recovery}]\label{thm:main-recovery}
For \(q \ge 3\), the Milnor fiber \(F_B\) and its boundary identification determine a \(\mathcal{D}_X\)-invariant surjection
\[
\kappa\colon \mathscr{B}(X) \to \mathcal{K}(X).
\]
For every \(k \in \mathcal{K}(X)\), the equivariant construction of Section~\ref{sec:standard-construction} produces a \(\mathbb{Q}\)-Gorenstein smoothing, and every component \(C\) obtained from this construction satisfies \(\kappa(C) = k\).
\end{maintheorem}

For \(B \in \mathscr{B}(X)\), let \(g\) be the free smooth involution on the compactified double cover of \(F_B\). Scale the intersection form on the \(g_*\)-invariant lattice by \(-1/2\). For \(1 \le i < q\), count the pairs \(\{u,-u\}\) of norm-one vectors for which the absolute value of the pairing with \([D_j]-[D_{-j}]\) is \(\delta_{ij}\) for \(1 \le j < q\). Here we index the cycle modulo \(2q\) so that the reflection sends \(j\) to \(-j\). This count \(n_i(B)\) equals the number of internal blowup orbits on the \(i\)-th exchanged pair. Hence \(\kappa(B)_i = d_i-n_i(B)\) (Proposition~\ref{mc:recovery}).

Conversely, let \(C_k\) be any component constructed from an admissible chain \(k\). For each \(i\) with \(d_i > k_i\), we use the corresponding ray chart to construct \(d_i-k_i\) vanishing thimbles and determine their boundary framings. Capping them gives \(n_i(C_k) \ge d_i-k_i\), an inequality that is automatic if \(d_i = k_i\). The arc may vary with \(i\) because the counts are constant on \(C_k\). Thus \(\kappa(C_k)_i \le k_i\) for every \(i\). Two admissible chains comparable in this order coincide (Lemma~\ref{lem:v26-comparable-chains}), which proves \(\kappa(C_k) = k\).

It remains to determine when two components give the same chain. We answer this question when the fundamental cycle is reduced.

\begin{maintheorem}[Theorem~\ref{mc:reduced-orbit}]\label{thm:reduced-components}
Suppose that \(q \ge 3\) and the fundamental cycle of \(X\) is reduced, equivalently \(b_1,b_\ell \ge 3\) by Lemma~\ref{sw:lem-reduced-fundamental-cycle}. For \(B,B' \in \mathscr{B}(X)\),
\[
\kappa(B) = \kappa(B') \quad \Longleftrightarrow \quad B' \in \mathcal{D}_X B.
\]
Consequently, \(\kappa\) induces a bijection
\[
\mathscr{B}(X)/\mathcal{D}_X \to \mathcal{K}(X).
\]
\end{maintheorem}

Given two components with the same chain, we can change the central-fiber identification on one component by a diagonal automorphism so that the kernels of the maps on first homology from the boundary to the canonical-cover Milnor fibers agree and the filling lattices with their boundary discriminant maps are isometric (Proposition~\ref{mck:effective-test}). This comparison holds without the reducedness assumption. When the fundamental cycle is reduced, we fix a labeled decorated curve and represent the smoothings by picture deformations in the sense of de Jong and van Straten~\cite{DJV}. The boundary data determine the incidence matrix up to column permutation (Lemma~\ref{mcr:cap-picture}). Pictures with the same matrix give components in a single diagonal orbit (Lemma~\ref{mcr:picture-orbit}).

The distinction between components and their diagonal orbits already occurs for \(X = Q(3,5)\). Its two admissible chains are \((2,1,2)\) and \((1,2,1)\), with \(\nu_4 = 1\) and \(2\), respectively. Exactly one component gives the first chain, and at least two give the second. Thus \(X\) has two diagonal orbits and at least three \(\mathbb{Q}\)-Gorenstein smoothing components (Corollary~\ref{mc:reduced-criterion} and Example~\ref{mcr:q35}).

Section~\ref{sec:preliminaries} recalls the canonical cover and the deformation theory of quotient-cusps. Sections~\ref{sec:necessity} and~\ref{sec:triangulations} prove Theorems~\ref{thm:main-equivariant} and~\ref{thm:main-smoothability}, respectively. Section~\ref{sec:marked-components} defines \(\kappa\) and constructs smoothings from chains. Section~\ref{sec:input-chain-recovery} proves that these smoothings recover the prescribed chain. Section~\ref{sec:boundary-diagonal} compares the boundary data for a fixed chain. Section~\ref{sec:reduced-components} gives a numerical criterion for a smoothing of any quotient-cusp to be \(\mathbb{Q}\)-Gorenstein and uses picture deformations to prove Theorem~\ref{thm:reduced-components}.

\subsection*{Acknowledgements}

Heesang Park was supported by the Basic Science Research Program through the National Research Foundation of Korea (NRF) (RS-2026-25590534). Dongsoo Shin was supported by the Basic Science Research Program through the National Research Foundation of Korea (NRF) (NRF-2023R1A2C1007293). HP and DS thank the Korea Institute for Advanced Study for its warm hospitality during their appointments as associate members.

\section{Quotient-cusps and equivariant smoothings}\label{sec:preliminaries}

We recall the canonical cover of a quotient-cusp and the deformation results used below. We show that a smoothing determines an irreducible component independently of its classifying map, and identify \(\mathbb{Q}\)-Gorenstein smoothings with equivariant smoothings of the canonical cover. We deduce existence for \(q \le 5\) from Simonetti's results and prove uniqueness of the \(\mathbb{Q}\)-Gorenstein smoothing component for \(q = 1\) or \(2\).

\subsection{Canonical covers and smoothing components}

Write
\[
X = Q(b_1,\ldots,b_\ell),\quad \ell \ge 2,\quad b_i \ge 2,
\]
for the quotient-cusp whose minimal resolution has a chain of rational curves with self-intersections \(-b_1,\ldots,-b_\ell\) and two \((-2)\)-curves attached to each end. At least one \(b_i\) is greater than two. The condition \(\ell \ge 2\) excludes the graph with a single central curve and four \((-2)\)-leaves, whose canonical cover is simple elliptic. Put
\[
q = \sum_{i = 1}^{\ell}(b_i-2),\quad m = \ell+4-q.
\]
In a weighted sequence, \(2^a\) denotes \(a\) consecutive entries equal to two.

A quotient-cusp is rational and taut and has canonical index two. Its canonical double cover \(X^\#\) is a cusp whose exceptional cycle has weights
\[
(2b_1-2,b_2,\ldots,b_{\ell-1},2b_\ell-2,b_{\ell-1},\ldots,b_2),
\]
where each weight is the negative of the corresponding self-intersection number. For these facts and the covering construction, see Neumann and Wahl~\cite[Introduction]{NW} and Simonetti~\cite[Propositions~1.9 and~1.11]{Simonetti}. The covering involution \(\iota\) acts freely on the punctured cusp, and \(\omega_{X^\#}\) has a local generator \(\omega\) satisfying \(\iota^*\omega = -\omega\).

Let \((S_X,0)\) be the semi-universal deformation base of \(X\), with relative analytic versality as in Buchweitz and Flenner~\cite[Definition~3.4.8]{BFDef}. Recall that \(\mathscr{B}(X)\) consists of the irreducible components of \((S_X)_{\mathrm{red}}\) on which a general arc induces a \(\mathbb{Q}\)-Gorenstein smoothing.

In fact, it suffices to find one such smoothing arc on a component. The Milnor fibers over the smooth-fiber locus of a smoothing component are diffeomorphic by parallel transport. By Proposition~\ref{prop:basic-defect-identities}, which applies to every quotient-cusp, a smoothing is \(\mathbb{Q}\)-Gorenstein precisely when the second Betti number of its Milnor fiber is \(m\). Thus the condition holds for one smoothing arc on the component if and only if it holds for every smoothing arc on it.

We first check that the component determined by a smoothing is independent of its classifying map.

\begin{lemma}\label{lem:analytic-arc-component}
The image of every classifying map of a smoothing over a disc lies in a unique local irreducible component of \(S_X\) at \(0\), and this component is independent of the classifying map.
\end{lemma}

\begin{proof}
Let \(h_1,h_2\) classify the given smoothing over the disc with coordinate \(s\). Let \((u,v)\) be coordinates on \((\mathbb{C}^2,0)\), let \(A = V(uv)\) be the union of the coordinate axes, and pull the family back to the plane by \(s = u+v\). The maps \(h_1\) and \(h_2\), placed on the two axes, glue on \(A\) together with their family isomorphisms, since the latter agree on the central fiber and flatness identifies the algebra on the axes with the fiber product of its restrictions. Relative versality extends the classifying map and the chosen isomorphism from \(A\) to the plane.

Since the plane is irreducible, its image lies in a single local component of \(S_X\) at \(0\). Off \(u+v = 0\), the family has smooth fibers. The semi-universal base is smooth on the smooth-fiber locus by openness of versality (see Buchweitz and Flenner~\cite[Section~6.1]{BFDef}). The punctured axes therefore map to points that belong to only one component. This proves uniqueness and shows that the components determined by \(h_1\) and \(h_2\) agree.
\end{proof}

\subsection{Equivariant smoothings}

For a smoothing \(\mathcal{X} \to \Delta\) of \(X\), we use the \(\mathbb{Q}\)-Gorenstein condition that all reflexive powers of \(\omega_{\mathcal{X}/\Delta}\) commute with base change (cf. Lee and Nakayama~\cite[Definition~7.1 and Lemma~7.3]{LeeNakayama2018}). To pass from an equivariant smoothing of \(X^\#\) to a smoothing of \(X\), we first show that the involution acts freely on the nearby smooth fibers.

\begin{lemma}\label{def:prop:automatic-freeness}
Let \((V,0)\) be a normal Gorenstein surface singularity with an involution \(\iota\) that is free on \(V\setminus\{0\}\) and acts as \(-1\) on a generator of its dualizing module. For every \(\iota\)-equivariant smoothing over a disc with trivial action on the base, \(\iota\) acts freely on the smooth fibers after shrinking the representatives.
\end{lemma}

\begin{proof}
Write \(f\colon\mathcal{V} \to \Delta\) for the smoothing and retain the notation \(\iota\) for the involution of \(\mathcal{V}\). Since the central fiber is Gorenstein and \(f\) is flat, \(f\) is Gorenstein near the central point. Thus \(\omega_{\mathcal{V}/\Delta}\) is invertible there. Lift an anti-invariant generator of \(\omega_V\) to a local section \(\eta\) and replace it by \((\eta-\iota^*\eta)/2\). This section restricts to the chosen generator, and hence is nowhere zero after shrinking. Denote it by \(\omega\); then \(\iota^*\omega = -\omega\).

The central fiber of the fixed locus \(\mathcal{V}^\iota\) is supported at the origin. The analytic finiteness criterion therefore gives representatives for which \(\mathcal{V}^\iota \to \Delta\) is finite. In particular, every fiber of this fixed locus is zero-dimensional. If \(p\) were a fixed point on a smooth fiber, the derivative of \(\iota\) on its two-dimensional tangent space would have determinant \(-1\), because \(\omega\) is anti-invariant. Its eigenvalues would be \(1,-1\). A finite-order holomorphic automorphism is locally linearizable, so the fixed locus in that fiber would be a smooth curve through \(p\). This contradicts finiteness. Thus \(\iota\) acts freely on every sufficiently small smooth fiber.
\end{proof}

\begin{corollary}\label{def:cor:equivariant-smoothing-only}
Let \((X^\#,\iota)\) be the canonical cover of \(X\) with its canonical involution. Then \(X\) admits a \(\mathbb{Q}\)-Gorenstein smoothing if and only if \(X^\#\) admits an \(\iota\)-equivariant smoothing with trivial action on the base.
\end{corollary}

\begin{proof}
Let \(\mathcal{X} \to \Delta\) be a \(\mathbb{Q}\)-Gorenstein smoothing of \(X\). Since \(X\) has index two and reflexive powers commute with base change, \(\omega_{\mathcal{X}/\Delta}^{[2]}\) is locally free of rank one near the singular point (see Lee and Nakayama~\cite[Lemma~7.3 and Proposition~7.11(i)]{LeeNakayama2018} and the analytic argument in Park and Shin~\cite[Proposition~8.5]{PS}). Choose a trivialization lifting the one used to define \(X^\#\), which is possible since units lift from the central fiber. It defines the relative canonical cover with algebra
\[
\mathcal{O}_{\mathcal{X}}\oplus\omega_{\mathcal{X}/\Delta}.
\]
This algebra is flat over the disc and restricts to the canonical cover algebra of \(X\). The cover is étale over the smooth fibers, and the involution acting by \(-1\) on the second summand fixes the base.

Conversely, let \(\mathcal{V} \to \Delta\) be an \(\iota\)-equivariant smoothing of \(X^\#\) with trivial action on \(\Delta\). By Lemma~\ref{def:prop:automatic-freeness}, the quotient map
\[
h\colon\mathcal{V} \to \mathcal{X} = \mathcal{V}/\langle\iota\rangle
\]
is étale away from the central singular point. The total space \(\mathcal{V}\) is normal by flatness over the smooth disc and normality of the fibers. Hence \(\mathcal{X}\) is normal. The projectors \((1\pm\iota)/2\) split \(h_*\mathcal{O}_{\mathcal{V}}\) into two eigensheaves, both flat over the disc and compatible with base change. In particular, the quotient is a flat family with central fiber \(X\) and smooth general fiber.

On the étale locus, multiplication by the \(i\)-th power of the anti-invariant generator in the proof of Lemma~\ref{def:prop:automatic-freeness} identifies the eigensheaf of character \((-1)^i\) with the \(i\)-th relative canonical power. Both on the total space and on each fiber, the eigensheaves are reflexive, being direct summands of the finite pushforward of the Cohen--Macaulay structure sheaf of the cover. The identifications thus extend across the central singular point and identify the base change maps for the eigensheaves with those for the reflexive canonical powers. Hence \(\mathcal{X} \to \Delta\) is a \(\mathbb{Q}\)-Gorenstein smoothing.
\end{proof}

Let \(V = X^\#\) and let \(G = \langle\iota\rangle\) be its deck group. Since \(G\) is finite and the isolated singularity \(V\) has finite-dimensional \(T^1_V\), the construction of Doan~\cite[Theorem~2.3 and its proof]{Doan} gives a semi-universal deformation \(\mathcal{V} \to (S_V,0)\) of \(V\) with compatible \(G\)-actions on the family and the base extending the given action on \(V\). Over a base with trivial \(G\)-action, the restriction to the fixed analytic subspace \(S_V^\iota\) is semi-universal for equivariant deformations~\cite[Theorem~2.6, Definitions~4.12--4.13 and Remark~4.14]{Doan}. In particular, each such analytic deformation is equivariantly isomorphic to a pullback by a holomorphic map to \(S_V^\iota\).

\begin{corollary}\label{cor:small-q}
Every quotient-cusp with \(1 \le q \le 5\) admits a \(\mathbb{Q}\)-Gorenstein smoothing. If \(q = 1\) or \(2\), there is exactly one \(\mathbb{Q}\)-Gorenstein smoothing component.
\end{corollary}
\begin{proof}
If \(E\) is the exceptional cycle of the canonical cover, then \(-E^2 = 2q\) by the exceptional-cycle weights displayed above. The cover therefore has multiplicity \(\max(2,-E^2) = 2q \le 10\) (see Simonetti~\cite[Section~1.1]{Simonetti}). Since the covering involution is antisymplectic and acts freely away from the cusp, the result of Simonetti~\cite[Corollary~0.3]{Simonetti} gives an equivariant smoothing. The action on the base is trivial, by the explicit hypersurface smoothing for \(q = 1\) and the restriction to the fixed locus on the base for \(q \ge 2\) (see Simonetti~\cite[Section~3.1 and proof of Proposition~3.3]{Simonetti}). Its quotient is a \(\mathbb{Q}\)-Gorenstein smoothing by Corollary~\ref{def:cor:equivariant-smoothing-only}.

Suppose now that \(q = 1\) or \(2\). By Karras's criterion~\cite[Proposition~2.5]{NW}, the cover \(V\) is an isolated complete intersection. Its semi-universal base \(S_V\) is therefore smooth (see Greuel~\cite[Lemma~1.15 and Theorem~1.22]{Greuel}). Linearizing the involution at the origin shows that \(T = S_V^\iota\) is smooth and hence irreducible at the origin.

The quotient of \(\mathcal{V}|_T\) by \(G\) is a flat deformation of \(X\) over \(T\), since the projector \((1+\iota)/2\) splits off the invariants and commutes with base change. Fix a classifying map \(h\colon (T,0) \to (S_X,0)\) for this quotient. Its image lies in an irreducible component \(B\) of \((S_X)_{\mathrm{red}}\). Every \(\mathbb{Q}\)-Gorenstein smoothing of \(X\) lifts to a \(G\)-equivariant smoothing of \(V\) with trivial action on the base by the proof of Corollary~\ref{def:cor:equivariant-smoothing-only}. This equivariant smoothing is induced by an arc in \(T\). Composing the arc with \(h\) gives a classifying map for the original smoothing, so Lemma~\ref{lem:analytic-arc-component} shows that it determines \(B\). Since such a smoothing exists, the observation preceding that lemma gives \(B \in \mathscr{B}(X)\). Thus \(\mathscr{B}(X) = \{B\}\).
\end{proof}

\section{Equivariant smoothings and anticanonical pairs}\label{sec:necessity}\label{sec:necessary}

Simonetti~\cite[Theorem~0.2]{Simonetti} constructs an equivariant smoothing from a rational anticanonical pair with a suitable involution. We prove the converse. Starting from an equivariant smoothing, we extend the deck involution to a free smooth involution on the rational compactification. Using its lattice action, we choose a compatible period and apply the Torelli theorem to a pair realizing this period. This gives a holomorphic involution with the prescribed boundary action and no fixed points off the boundary.

\begin{theorem}\label{thm:simonetti-equivariant}
Let \((V,o)\) be a cusp with an antisymplectic involution \(\iota\) acting freely on \(V\setminus\{o\}\). Then \(V\) admits an \(\iota\)-equivariant smoothing with trivial action on the base if and only if its dual cycle \(D\) is anticanonical on a smooth rational surface \(Y\) admitting an antisymplectic involution that induces the prescribed action on \(D\) and acts freely on \(Y\setminus D\).
\end{theorem}

Let \(q\) be the integer of Section~\ref{sec:preliminaries} for the quotient-cusp \(X = V/\langle\iota\rangle\). The auxiliary results below hold for \(q \ge 2\). In the proof of Theorem~\ref{thm:simonetti-equivariant} we apply them for \(q \ge 3\) and treat \(q = 1,2\) separately.

\subsection{A free smooth involution on the rational compactification}

The cusp \(V\) is the canonical cover of its quotient-cusp \(X = V/\langle\iota\rangle\) (see Simonetti~\cite[Proposition~1.11]{Simonetti}). Corollary~\ref{def:cor:equivariant-smoothing-only} identifies its equivariant smoothings with trivial action on the base with the \(\mathbb{Q}\)-Gorenstein smoothings of \(X\). Fix a \(\mathbb{Q}\)-Gorenstein smoothing of \(X\), and let \(F^\#\) be the Milnor fiber of the induced smoothing of \(X^\#\). Denote its free deck involution by \(\iota\).

Let \((Y,D)\) be the Looijenga compactification of this smoothing of the cover, that is, \(Y\) is a smooth rational surface, \(D \in |-K_Y|\) is the dual cycle, and the complement of a plumbing neighborhood of \(D\) is the Milnor fiber, up to the addition of a collar. Index the components of \(D\) cyclically as \(D_0,\ldots,D_{2q-1}\) so that the prescribed reflection \(\sigma\) sends \(D_i\) to \(D_{-i}\), with indices taken modulo \(2q\). The two invariant boundary components \(D_0,D_q\) have even self-intersection, and the intersection matrix of \(D\) is negative definite. Write \(D = \sum_i D_i\) and \(P = H_2(Y;\mathbb{Z}) = \operatorname{Pic}(Y)\). Let \(\Lambda = D^\perp \subset P\) be the orthogonal complement of the classes of all the components \(D_i\). The inclusion of \(F^\#\) in \(Y\) will identify its Milnor lattice modulo its radical with \(\Lambda\).

Use the affine torus-bundle description of the canonical cover \(X^\#\) given by Simonetti~\cite[Propositions~1.9 and~1.11]{Simonetti}. For the lattice \(N\) of real translations and the hyperbolic monodromy \(A \in \operatorname{SL}(N)\), the given deck involution is conjugate to \(z \mapsto \Gamma z+\tau\) on the tube modulo \(N\rtimes\langle A\rangle\). Here \(\Gamma \in \operatorname{GL}(N)\), and \(\tau \in \tfrac{1}{2}N\) is chosen as in the proof given by Simonetti~\cite[Proposition~1.9]{Simonetti} so that the action is free on the punctured cusp. They satisfy
\[
\Gamma^2 = 1,\quad \Gamma A = A^{-1}\Gamma,\quad
(\Gamma+1)\tau \in N,\quad A\tau-\tau \in N.
\]
Write \(z = x+\sqrt{-1}y\) in real coordinates given by eigenvectors of \(A\). The two adjacent cones are \(C = \{y_1 > 0,y_2 > 0\}\) and \(C' = \{y_1 > 0,y_2 < 0\}\), and for some \(\lambda_A > 1\), \(c > 0\),
\[
A(y_1,y_2) = (\lambda_A y_1,\lambda_A^{-1}y_2),\quad
\Gamma(y_1,y_2) = (c y_2,c^{-1}y_1).
\]

\begin{lemma}\label{lem:free-antiholomorphic-dual-plumbing}
The standard plumbing of the dual cycle admits a free antiholomorphic involution \(g_D\) inducing \(\sigma\) on its components. The link of \(X^\#\) and the boundary of the plumbing of \(D\) are both torus bundles over the circle, identified by cusp duality. Under this identification, the boundary action of \(g_D\) agrees with that of \(\iota\).
\end{lemma}

\begin{proof}
Let \(v_i\) be the successive boundary lattice points of the convex hull of \(C\cap N\), indexed so that \(Av_i = v_{i+n}\) and \(\Gamma v_i = v_{-i}\), where \(n\) is the length of the cusp cycle. Write \(v_{i-1}+v_{i+1} = e_iv_i\) and put \(w_i = v_i-v_{i-1}\). In the dual cone \(C'\), the segment from \(w_i\) to \(w_{i+1}\) has lattice points \(w_i+jv_i\), \(0 \le j \le e_i-2\). After repeated endpoints are identified, these points generate the successive rays of the dual fan by cusp duality (see Looijenga~\cite{Looijenga1981} and Simonetti~\cite[Remark~1.2 and Proposition~1.4]{Simonetti}). Since \(e_{-i} = e_i\),
\begin{equation}\label{eq:v26-dual-reflection}
-\Gamma(w_i+jv_i) = w_{-i}+(e_i-2-j)v_{-i}.
\end{equation}
Thus \(-\Gamma\) reverses each segment onto the segment indexed by \(-i\). At each of the two fixed indices modulo \(n\), the weight \(e_i\) is even and the midpoint gives the fixed dual ray, including the case \(e_i = 2\) when the segment is a single lattice point. This is the prescribed reflection \(\sigma\) (see Simonetti~\cite[Remarks~1.8 and~1.13]{Simonetti}).

On the dual tube set \(g_D(z) = \Gamma\overline{z}+\tau\). Its square translates by \((\Gamma+1)\tau \in N\), and \(g_D(Az)-A^{-1}g_D(z) = \tau-A^{-1}\tau \in N\). Since \(\Gamma\) preserves \(N\), the map descends. Complex conjugation in multiplicative torus coordinates lifts to \(z \mapsto -\overline{z}\) in the additive tube coordinates. Composing this lift with the fan automorphism \(-\Gamma\) and the torus translation defined by \(\tau\) extends \(g_D\) over the dual cycle.

For \(t = y_1y_2 \ne 0\), put \(r = \log y_1-\tfrac{1}{2}\log|t|\). On each level of \(t\), the torus bundle has coordinates \((x,r)\) modulo \(x \mapsto x+n'\), \(n' \in N\), and \((x,r) \mapsto (Ax,r+\log\lambda_A)\). The original involution for \(t > 0\) and \(g_D\) for \(t < 0\) both act by
\[
(x,r) \longmapsto (\Gamma x+\tau,\log c-r).
\]
Consequently the two boundary actions agree, and freeness on the punctured cusp gives freeness off the dual cycle.

A fixed point on the cycle would lie on a smooth totally real surface of fixed points, as one sees from the exponential map of an invariant metric. Such a surface cannot lie in a complex curve or in two transverse complex branches, so it would meet the complement. Thus \(g_D\) is free on an invariant plumbing neighborhood of the cycle.
\end{proof}

\begin{lemma}\label{lem:v26-compactification-lattice}
Inclusion identifies the image of \(H_2(F^\#;\mathbb{Z})\) in \(P\) with \(\Lambda = D^\perp\), and induces an integral isometry
\[
H_2(F^\#;\mathbb{Z})/\operatorname{rad}H_2(F^\#;\mathbb{Z})
\xrightarrow{ \sim }\Lambda.
\]
The radical is primitive and infinite cyclic, and \(\iota\) acts on it by multiplication by \(-1\).
\end{lemma}
\begin{proof}
Write \(N_D\) for the closed dual plumbing. Excision and Poincar\'e--Lefschetz duality identify
\[
 H_2(Y,F^\#;\mathbb{Z}) \simeq H_2(N_D,\partial N_D;\mathbb{Z})
 \simeq H^2(N_D;\mathbb{Z}).
\]
The plumbing retracts onto \(D\), with \(H_1(D;\mathbb{Z}) = \mathbb{Z}\) and \(H_2(D;\mathbb{Z})\) freely generated by the \(D_i\). Hence the relative map sends \(u \in H_2(Y;\mathbb{Z})\) to \((u\cdot D_i)_i\). The exact sequence of the pair identifies its kernel \(D^\perp\) with the integral image of \(H_2(F^\#;\mathbb{Z})\).

The Milnor lattice \(L = H_2(F^\#;\mathbb{Z})\) is free with radical \(\mathbb{Z}\gamma\) (see Engel and Friedman~\cite[Introduction, before Theorem~0.5]{EF}). As the kernel of the intersection homomorphism \(L \to L^\vee\), the radical is primitive. The form on \(L\) is pulled back from \(D^\perp\), which is nondegenerate because the intersection matrix of \(D\) is negative definite. Thus the kernel of \(L \to D^\perp\) is exactly its radical, giving the integral isometry. The boundary torus represents \(\gamma\), and the affine boundary action of Lemma~\ref{lem:free-antiholomorphic-dual-plumbing} has \(\det\Gamma = -1\). Therefore \(\iota\gamma = -\gamma\).
\end{proof}

The deck involution preserves the radical of the Milnor lattice and therefore induces an involution on \(\Lambda\), which we also denote by \(\iota\).

Looijenga's globalization of the contracted Inoue--Hirzebruch surface identifies its deformation functor with the product of the two local cusp deformation functors (see Engel and Friedman~\cite[Introduction, p.~3]{EF}). Take the given smoothing in the \(X^\#\) factor and the constant family in the dual factor. The trivial simultaneous resolution of the constant dual family keeps the analytic plumbing of \(D\) fixed. Use the affine tube coordinates fixed before Lemma~\ref{lem:free-antiholomorphic-dual-plumbing}, and put \(t = y_1y_2\).

\begin{lemma}\label{lem:v26-equivariant-collar}
For sufficiently large \(T\), the tube boundary \(t = T\) is equivariantly isotopic to a Milnor boundary. The resulting identification of the truncated smoothing with \(F^\#\) respects the boundary identification transported from the central fiber. In \(Y\), the region between this boundary and the fixed dual plumbing is a product collar compatible with the common torus-bundle identification and the actions of \(\iota\) and \(g_D\).
\end{lemma}
\begin{proof}
Before deformation the complement of the two cycles is \((\mathbb{H}\times\mathbb{C})/(N\rtimes\langle A\rangle)\) (see Koll\'{a}r and N\'{e}methi~\cite[paragraphs~68--69]{KN}). For large \(T > 0\), the region \(|t| \le T\) is a product of the common torus bundle and an interval. Indeed, with \(s = \log y_1-\tfrac{1}{2}\log T\), the coordinates \((x,s,t)\) extend across \(t = 0\). The lattice translates \(x\), and \(A\) sends \((x,s,t)\) to \((Ax,s+\log\lambda_A,t)\). At \(t = \pm T\) we have \(s = r\), so Lemma~\ref{lem:free-antiholomorphic-dual-plumbing} gives the same free action on both ends of this product.

To compare the cut \(t = T\) with the Milnor boundary, let \(\delta\) be the squared norm in an equivariant local embedding of the smoothing, for an invariant Hermitian metric. On the central fiber, principalize the maximal ideal on the toric cusp resolution by point blowups so that the exceptional divisor has normal crossings. Near a point of that divisor, write \(r_j = |u_j|\) for the moduli of local equations of the branches through the point. Then
\[
 \delta = a\prod_j r_j^{2m_j},\quad y = \sum_j b_j(-\log r_j)+h,
\]
where \(a > 0\) and \(h\) are smooth, and \(m_j > 0\). The vectors \(b_j\) of the original toric rays lie in \(C\). At a blowup the vector of the new exceptional curve is the sum of those of the branches through the center, so it too lies in \(C\). Near the divisor the field \(-\sum_j r_j\partial_{r_j}\) decreases \(\log\delta\) and increases both coordinates of \(y\), since its derivatives of \(\log a\) and \(h\) tend to zero at the center of the chart. A partition of unity on the punctured cusp and averaging over the deck involution give an invariant field decreasing both \(\delta\) and \(1/t\).

Both functions tend to zero at the divisor and have positive lower bounds on the outer boundary of a fixed compact neighborhood of it. For large \(T\), the levels \((1-\theta)/t+\theta\delta = 1/T\), with \(0 \le \theta \le 1\), therefore form a compact family transverse to this field and give an equivariant isotopy from the tube boundary to the embedding sphere.

Extend \(1/t\) smoothly to the local smoothing near these levels and average the extension over the involution. Compactness and transversality preserve the isotopy after shrinking the base disk. Equivariant horizontal transport and isotopy extension identify the truncated smoothing with \(F^\#\), with the boundary identification transported from the central fiber.

At the dual end this trivial simultaneous resolution fixes the plumbing and its boundary. Extend the prescribed horizontal lifts at the two ends across the compact intervening region by a partition of unity. Transport then identifies that region with the central product, respecting both boundary identifications.
\end{proof}

The globalization above keeps the dual cycle constant. After a finite base change, the resulting family of pairs admits a semistable model of Type~III (see Engel and Friedman~\cite[Introduction, after Definition~0.4]{EF}). Let \(\lambda \in \Lambda\) be its monodromy class as in \cite[Theorem~0.5 and Corollary~3.8]{EF}, with the sign chosen as in \cite[Proposition~3.11]{EF}. For the monodromy calculation it suffices that the deck involution act on the family of Milnor fibers over the punctured disc.

\begin{theorem}\label{thm:free-smooth-extension}
The rational compactification \(Y\) admits a free orientation-preserving smooth involution \(g\) restricting to \(\iota\) on \(F^\#\) and to \(g_D\) on the dual plumbing, with the boundary identifications of Lemma~\ref{lem:v26-equivariant-collar}. Its action on \(P\) satisfies
\[
g_*[D_i] = -[D_{\sigma(i)}],\quad g_*|_\Lambda = \iota.
\]
The integral involution \(\rho = -g_*\) fixes \(K_Y\) and the positive monodromy class \(\lambda\) and satisfies
\[
\rho[D_i] = [D_{\sigma(i)}],\quad \rho|_\Lambda = -\iota.
\]
\end{theorem}

\begin{proof}
Use \(\iota\) on \(F^\#\), \(g_D\) on the plumbing, and their common boundary action on each slice of the product. Invariant collar neighborhoods on the two pieces make these actions products near the attaching boundaries, so they glue smoothly. Each action is free. The holomorphic action on \(F^\#\) and the antiholomorphic action in complex dimension two on the plumbing both preserve the four-dimensional orientation.

An antiholomorphic map reverses the orientation of each complex curve, so \(g_*[D_i] = -[D_{\sigma(i)}]\). Lemma~\ref{lem:v26-compactification-lattice} identifies \(\Lambda\) with the image of the Milnor lattice, where \(g_*\) induces \(\iota\). Thus \(\rho = -g_*\) has the asserted integral action and fixes \(K_Y = -\sum_i[D_i]\).

After semistable base change the monodromy logarithm on the Milnor lattice satisfies
\[
\mathcal{N}(x) = -(x\cdot\lambda)\gamma,
\quad \lambda^2 > 0,
\]
where \(\gamma\) generates its radical and \(\lambda\) is the positive monodromy class (see Engel and Friedman~\cite[Theorem~0.5 and Corollary~3.8]{EF}). The deck involution commutes with monodromy and sends \(\gamma\) to \(-\gamma\) by Lemma~\ref{lem:v26-compactification-lattice}. The formula then gives \(\iota\lambda = -\lambda\) in \(\Lambda\), hence \(\rho\lambda = \lambda\).
\end{proof}

\subsection{The lattice action and compatible periods}

The smooth involution imposes cohomological and parity conditions on its lattice action. We use these conditions to choose a compatible period and then show that the action preserves the ample cone of a pair realizing this period. For an involution \(\rho\) of a lattice \(P\), write \(P_\rho\) for the \(C_2\)-module whose nonidentity element acts by \(\rho\).

\begin{lemma}\label{lem:free-action-cohomology-parity}
Let \(Y\) be a simply connected closed oriented smooth four-manifold and let \(g\) be a free orientation-preserving smooth involution. Put \(P = H_2(Y;\mathbb{Z})\) and \(\rho = -g_*\). Then
\[
H^1(C_2,P_\rho) = 0,
\quad y\cdot\rho y \in 2\mathbb{Z}\quad(y \in P).
\]
\end{lemma}
\begin{proof}
Put \(Q = Y/\langle g\rangle\). Since \(\pi_1(Q) = C_2\), Poincar\'e duality gives \(H_3(Q;\mathbb{Z}) = H^1(Q;\mathbb{Z}) = 0\). In the homological Cartan--Leray spectral sequence (see Brown~\cite[Section~5 and Example~3.2]{BrownCohomology}), the term \(E^2_{1,2} = H_1(C_2,P_{g_*})\) has no outgoing differential. The possible incoming differentials come from \(E^2_{3,1} = 0\), since \(H_1(Y) = 0\), and \(E^3_{4,0} = 0\), since \(H_4(C_2;\mathbb{Z}) = 0\). Thus \(E^2_{1,2} = E^\infty_{1,2} = 0\), since \(H_3(Q;\mathbb{Z}) = 0\). The cyclic resolution identifies it with
\[
\ker(1-g_*)/(1+g_*)P
 = \ker(1+\rho)/(1-\rho)P = H^1(C_2,P_\rho).
\]
For the parity assertion, represent \(y\) by an oriented two-cycle transverse to its translate by \(g\). The free involution pairs the intersection points, so \(y\cdot g_*y\), and hence \(y\cdot\rho y\), is even (see Viro~\cite[Lemma~1.2.A]{Viro}).
\end{proof}

Since \(Y\) is simply connected, Lemma~\ref{lem:free-action-cohomology-parity} applies to the involution \(g\) of Theorem~\ref{thm:free-smooth-extension}.

Let \(F^\# \to F\) be the canonical double cover of the Milnor fiber of a \(\mathbb{Q}\)-Gorenstein smoothing of a quotient-cusp. Write \(\iota\) for its deck involution, and put
\[
L = H_2(F^\#;\mathbb{Z}),\quad L_0 = \operatorname{rad}L.
\]
By Lemma~\ref{lem:v26-compactification-lattice}, \(L_0 = \mathbb{Z}\gamma\) is primitive, \(\iota\gamma = -\gamma\), and inclusion induces an integral isometry \(L/L_0 \simeq \Lambda\).

\begin{lemma}\label{lem:anti-invariant-transfer}
Let \(\mathbb{Z}_\chi\) be the sign local system of \(F^\# \to F\), and let \(L^- = \ker(1+\iota) \subset L\). Transfer identifies \(H_2(F;\mathbb{Z}_\chi)\) with \(L^-\) and multiplies the intersection form by two. In particular, \(x\cdot y \in 2\mathbb{Z}\) for \(x,y \in L^-\).
\end{lemma}
\begin{proof}
Put \(G = \langle\iota\rangle\). In the relative Cartan--Leray spectral sequence with sign coefficients (see Brown~\cite[Sections~3.3 and~5]{BrownCohomology}), the rows \(q = 0,1\) vanish by Poincar\'e--Lefschetz duality, since \(F^\#\) has the homotopy type of a two-dimensional CW complex. Thus the edge map identifies \(H^2(F,\partial F;\mathbb{Z}_\chi)\) with the \(G\)-invariants of \(H^2(F^\#,\partial F^\#;\mathbb{Z})\otimes\mathbb{Z}_\chi\). Under duality this is transfer onto \(L^-\), and the projection formula gives the asserted factor of two.
\end{proof}

For a class in \(\Lambda\), the corresponding line bundle restricts to a line bundle of degree zero on every component of \(D\), and its class in \(\operatorname{Pic}^0(D)\) is the value of the period. We shall choose this character so that the pair realizing it has no internal \((-2)\)-curves.

Simonetti~\cite[Proposition~2.11]{Simonetti} describes periods compatible with the involution. For the involution from the canonical cover, we prescribe the character on the torsion subgroup of the coinvariant group \(\Lambda/(\iota-1)\Lambda\) and choose an extension satisfying the nonvanishing condition in Theorem~\ref{thm:period-from-free-canonical-cover}.

Write \(\Lambda^- = \ker(1+\iota \mid \Lambda)\) for the anti-invariant sublattice.

\begin{theorem}\label{thm:period-from-free-canonical-cover}
There exists a homomorphism \(\varphi:\Lambda \to \mathbb{C}^*\) such that \(\varphi\circ\iota = \varphi\) and \(\varphi(\alpha) \ne 1\) for every \(\alpha \in \Lambda\) with \(\alpha^2 = -2\). On the anti-invariant sublattice it satisfies
\[
\varphi(x) = (-1)^{x^2/2}\quad(x \in \Lambda^-).
\]
\end{theorem}

\begin{proof}
If \(\widetilde{x} \in L\) lifts \(x \in \Lambda^-\), then \((1+\iota)\widetilde{x}\) lies in the anti-invariant radical \(\mathbb{Z}\gamma\). It is also invariant, so it vanishes. Lemma~\ref{lem:anti-invariant-transfer} now gives \(x\cdot x' \in 2\mathbb{Z}\) for \(x,x' \in \Lambda^-\). Hence \(x \mapsto x^2/2 \bmod 2\) is additive on \(\Lambda^-\).

For \(y \in \Lambda = D^\perp\), the characteristic class \(K_Y = -D\) gives \(y^2 \equiv 0 \pmod{2}\). Also \(y\cdot\iota y = -y\cdot\rho y\) is even by Lemma~\ref{lem:free-action-cohomology-parity}. It follows that \(((\iota-1)y)^2/2 = y^2-y\cdot\iota y\) is even. In the group \(\Lambda_\iota = \Lambda/(\iota-1)\Lambda\), the torsion subgroup is \(\Lambda^-/(\iota-1)\Lambda\), since \(\Lambda^-\) is primitive and \(2\Lambda^- \subset (\iota-1)\Lambda \subset \Lambda^-\). We therefore have a character
\[
\chi:(\Lambda_\iota)_{\mathrm{tors}} \to \{1,-1\},\quad [x] \longmapsto (-1)^{x^2/2}.
\]
If \(\alpha^2 = -2\) and \([\alpha]\) is torsion in \(\Lambda_\iota\), then \(\alpha \in \Lambda^-\) and \(\chi([\alpha]) = -1\). Since \(\Lambda_\iota/(\Lambda_\iota)_{\mathrm{tors}}\) is free, the extensions of \(\chi\) to \(\Lambda_\iota\) form a nonempty torsor under \(\operatorname{Hom}(\Lambda_\iota/(\Lambda_\iota)_{\mathrm{tors}},\mathbb{C}^*)\). For each remaining class \(\alpha\) of square \(-2\), the equation \(\varphi(\alpha) = 1\) defines a proper closed hypersurface in this space of extensions. The Baire category theorem gives an extension outside the union of these countably many hypersurfaces. Its pullback to \(\Lambda\) is the required \(\varphi\).
\end{proof}

We use the generic ample cone of the deformation type of \((Y,D)\) in the sense of Gross, Hacking and Keel~\cite[Definition~1.7, Lemmas~2.13 and~2.15]{GHK}. Under the lattice identifications in a deformation family, this is the ample cone of a pair with no internal \((-2)\)-curves.

\begin{lemma}\label{lem:cone-preservation}
The involution \(\rho\) preserves the generic ample cone of the Looijenga compactification \((Y,D)\).
\end{lemma}
\begin{proof}
By Theorem~\ref{thm:free-smooth-extension}, \(\rho\) fixes the positive monodromy class \(\lambda\), and hence preserves the component of the positive cone containing it. We choose the sign of \(\lambda\) as in Engel and Friedman~\cite[Proposition~3.11]{EF}. With this choice, \(\lambda\) is nef on a generic pair and has positive intersection with every effective numerical exceptional class (see Engel and Friedman~\cite[Definition~1.3]{EF}).

Conversely, if \(E^2 = K_Y\cdot E = -1\) and \(\lambda\cdot E > 0\), Riemann--Roch gives \(h^0(E)+h^0(K_Y-E) \ge 1\). Since \(\lambda\cdot K_Y = 0\), the divisor \(K_Y-E\) has negative intersection with the nef class \(\lambda\). Thus \(E\) is effective. As \(\rho\) fixes \(K_Y\) and \(\lambda\), it preserves the set of effective numerical exceptional classes. These classes and the boundary components determine the generic nef cone inside the positive cone (see Gross, Hacking and Keel~\cite[Definition~1.7, Lemmas~2.13 and~2.15]{GHK}). The involution permutes the boundary components, so it preserves the cone and its interior.
\end{proof}

\begin{proposition}\label{prop:realized-compatible-period}
The period of Theorem~\ref{thm:period-from-free-canonical-cover} is realized by a pair in the deformation type of \((Y,D)\) with no internal \((-2)\)-curves. On this pair \(\rho\) preserves the ample cone.
\end{proposition}
\begin{proof}
Gross, Hacking and Keel~\cite[Theorem~6.1]{GHK} prove that the period map is surjective. On a pair realizing \(\varphi\), an internal \((-2)\)-curve would give a class of square \(-2\) whose restriction to \(D\) is trivial, contrary to the choice of \(\varphi\). The ample cone is therefore the generic ample cone. Apply Lemma~\ref{lem:cone-preservation}.
\end{proof}

\subsection{Boundary characters and the holomorphic involution}

We first compute the action on the normal lines along \(D\) for a pair already equipped with a holomorphic involution. We shall use this calculation to choose the full period when constructing the involution in Theorem~\ref{thm:algebraic-freeness-bridge}.

Let \(j\) be a holomorphic involution of an anticanonical pair \((Y,D)\) reversing the cyclic order of \(D\) and sending \(D_i\) to \(D_{-i}\), with indices modulo \(2q\). On each of \(D_0,D_q\) it interchanges the two nodes. Choose points \(p_i \in D_i^\circ\) with \(j(p_i) = p_{-i}\). In the convention of Gross, Hacking and Keel~\cite[Definition~1.11]{GHK}, the full period for these points is
\[
\Phi(\mathcal{L}) = (\mathcal{L}|_D)^{-1}\otimes\mathcal{O}_D\left(\sum_i (\mathcal{L}\cdot D_i)p_i\right)
 \in \operatorname{Pic}^0(D) \simeq \mathbb{C}^*.
\]
Thus \(\Phi|_\Lambda = \varphi^{-1}\), where \(\varphi\) is the period defined by restriction to \(D\).

For a \(j\)-linearized line bundle \(\mathcal{N}\) on \(D\) and a fixed point \(p\) of \(j\), the \emph{fiber character} at \(p\) is the scalar by which \(j\) acts on the fiber \(\mathcal{N}_p\).

\begin{proposition}\label{prop:normal-character-marked-period}\label{lem:degree-zero-character-ratio}
Suppose that \(D_0\) and \(D_q\) have even self-intersection. For each \(E \in \{D_0,D_q\}\), the eigenvalue of \(j\) on the normal line to \(E\) at either fixed point is \(\Phi([E])\). Thus all four boundary fixed points are isolated precisely when \(\Phi([D_0]) = \Phi([D_q]) = -1\).
\end{proposition}
\begin{proof}
We first compute the character ratio without the parity assumption. Let \(\mathcal{N}\) be a \(j\)-linearized line bundle of multidegree zero on \(D\), and let \(\chi_0,\chi_q\) denote its fiber characters at \(p_0,p_q\). Its class in \(\operatorname{Pic}^0(D)\) is \(\chi_q/\chi_0\). Choose a nowhere-zero frame \(e_i\) on each component. At the node from \(D_i\) to \(D_{i+1}\) write \(e_{i+1} = t_i e_i\), and write \(j(e_i) = a_i e_{-i}\). Compatibility at the nodes gives \(a_{i+1} = t_i t_{-i-1}a_i\). Multiplication for \(0 \le i < q\) gives \(\prod_{i = 0}^{2q-1}t_i = a_q/a_0 = \chi_q/\chi_0\). This product represents \(\mathcal{N}\) up to inversion (see Gross, Hacking and Keel~\cite[Lemma~2.1]{GHK}), and the ratio of characters is a sign.

The fiber characters of a linearized bundle of degree \(d\) on an invariant rational curve differ by the factor \((-1)^d\) at the two fixed points. Thus the two normal eigenvalues on \(E\) agree. With its divisor linearization, \(\mathcal{O}_Y(E)\) has this normal character on \(E\) and character \(1\) at a fixed point of the other invariant component. The correction divisor in \(\Phi([E])\) has even multiplicities at \(p_0,p_q\), namely \(E^2\) on \(E\) and either zero or two on the other component. Since the tangent eigenvalue is \(-1\), a multiplicity \(d\) contributes the character \((-1)^d\). The correction therefore contributes \(1\) at both points. The ratio formula gives the asserted normal eigenvalue. A fixed point with tangent eigenvalue \(-1\) on \(E\) is isolated precisely when its normal eigenvalue is also \(-1\).
\end{proof}

For Lemma~\ref{lem:v26-full-period-extension} and Theorem~\ref{thm:algebraic-freeness-bridge}, we now use the lattice data abstractly. Fix a deformation type of negative definite rational anticanonical pairs \((Y,D)\), and put \(P = \operatorname{Pic}(Y)\) and \(\Lambda = D^\perp\). Let \(\rho \in O(P)\) be an involution acting on the cyclically indexed boundary classes by \(\rho[D_i] = [D_{-i}]\). Assume that \(D_0,D_q\) have even self-intersection and that \(y\cdot\rho y \in 2\mathbb{Z}\) for every \(y \in P\). Let \(\varphi:\Lambda \to \mathbb{C}^*\) be a homomorphism satisfying
\[
\varphi(\rho x) = \varphi(x)^{-1}\quad(x \in \Lambda),\quad
\varphi(x) = (-1)^{x^2/2}\quad(x \in \ker(\rho-1 \mid \Lambda)).
\]

\begin{lemma}\label{lem:v26-full-period-extension}
There is a homomorphism \(\Phi:P \to \mathbb{C}^*\) such that
\[
\Phi|_\Lambda = \varphi^{-1},\quad
\Phi(\rho\mathcal{L}) = \Phi(\mathcal{L})^{-1},\quad
\Phi([D_0]) = \Phi([D_q]) = -1.
\]
\end{lemma}
\begin{proof}
We extend \(\varphi^{-1}\) to a character of \(P/(1+\rho)P\) taking the value \(-1\) on \(D_0,D_q\). These two classes have order at most two in the quotient. To check the relations, let \(W = aD_0+bD_q\) with \(a,b \in \{0,1\}\) and suppose \(x+W = (1+\rho)y\) for \(x \in \Lambda\) and \(y \in P\). Then \(\rho x = x\). Since \(x\cdot W = x\cdot D = 0\), we have \(2y\cdot D = W\cdot D\) and \(x^2/2 = y^2+y\cdot\rho y-W^2/2\). The characteristic class \(K_Y = -D\) and the parity of \(y\cdot\rho y\) give
\[
\frac{x^2}{2} \equiv y\cdot D-\frac{W^2}{2}
 = \frac{W\cdot D-W^2}{2} = a+b-ab(D_0\cdot D_q) \equiv a+b \pmod{2} .
\]
Here \(D\cdot D_i = D_i^2+2\) for \(i = 0,q\), and \(D_0\cdot D_q\) is zero or two. Thus \(\varphi(x) = (-1)^{a+b}\), including \(a = b = 0\). The prescribed character on the subgroup generated by \(\Lambda,D_0,D_q\) in the quotient extends to the whole quotient because \(\mathbb{C}^*\) is divisible. Its pullback \(\Phi:P \to \mathbb{C}^*\) has the required properties.
\end{proof}

\begin{theorem}\label{thm:algebraic-freeness-bridge}
Suppose in addition that \(H^1(C_2,P_\rho) = 0\), that \(\rho\) preserves the generic ample cone, and that a pair with no internal \((-2)\)-curves realizes \(\varphi\). Then a pair with this period admits a holomorphic involution inducing \(\rho\) and acting freely off its anticanonical cycle.
\end{theorem}
\begin{proof}
Take a pair \((Y,D)\) realizing \(\varphi\) with no internal \((-2)\)-curves. By Lemma~\ref{lem:v26-full-period-extension} and Gross, Hacking and Keel~\cite[Lemma~2.5 and Proposition~2.6]{GHK}, we may choose \(p_i \in D_i^\circ\) so that the full period is \(\Phi\). Indeed, changing the boundary points realizes every extension of \(\varphi^{-1}\) to \(P\).

Relabel the target components and points by \(i \mapsto -i\) and reverse the orientation of the cycle. The target period is then \(\Phi^{-1}\), so the two full periods agree under \(\rho\). Since there are no internal \((-2)\)-curves, the nef cone is the closure of the generic ample cone and is preserved by \(\rho\). The global Torelli theorem~\cite[Theorem~1.8 and Remark~1.9]{GHK} gives an isomorphism of the underlying pairs inducing \(\rho\).

To match the points, compare the images of the source marking with the target marking. The element of \(\Aut^0(D)\) carrying the former to the latter has trivial image in \(\Hom(P,\operatorname{Pic}^0(D))\), since the full periods agree. By the exact sequence of \cite[Proposition~2.6]{GHK}, it lifts uniquely to an automorphism acting trivially on \(P\). Thus there is a unique isomorphism \(j\) inducing \(\rho\) and sending \(p_i\) to \(p_{-i}\). Its square acts trivially on \(P\) and fixes the marking, so \(j^2 = 1\). Since the reflection on \(D\) is nontrivial, \(j\) has order two.

Proposition~\ref{prop:normal-character-marked-period} and \(\Phi([D_0]) = \Phi([D_q]) = -1\) show that the four fixed points on \(D\) are isolated. Any fixed curve is therefore disjoint from \(D\). Since \(Y\) is rational, \(H^1(Y,\mathbb{Z}) = 0\) and \(H^2(Y,\mathbb{Z}) \simeq P\). The group has order two, the involution has fixed points, and \(H^1(C_2,P_\rho) = 0\). Shinder's fixed-curve formula~\cite[Theorem~1.1]{Shinder} now implies that every fixed curve is rational. By adjunction such a curve would be an internal \((-2)\)-curve.

Finally, the reflection reverses the cyclic order of the residues of a generator \(\omega\) of \(H^0(Y,K_Y+D)\), so \(j^*\omega = -\omega\). At an isolated fixed point off \(D\), both tangent eigenvalues would be \(-1\), and their product would be \(1\). This contradicts the action on \(\omega\), which is nowhere zero off \(D\).
\end{proof}

\begin{proof}[Proof of Theorem~\ref{thm:simonetti-equivariant}]
By Simonetti~\cite[Proposition~1.11]{Simonetti}, \(V\) is the canonical cover of its quotient-cusp \(X\). For \(q = 1,2\) an equivariant smoothing exists by Corollaries~\ref{cor:small-q} and~\ref{def:cor:equivariant-smoothing-only}. For \(q = 2\), Simonetti~\cite[Proposition~2.20 and proof of Proposition~3.3]{Simonetti} constructs the required pair with four boundary components.

For \(q = 1\), the cusp duality rule gives two rational curves of even weights \(d_0,d_1 \ge 2\) (see Looijenga~\cite{Looijenga1981} and Simonetti~\cite[Remark~1.2]{Simonetti}). The reflection preserves both components and exchanges their two nodes (see Simonetti~\cite[Proposition~1.6(ii), Remark~1.8 and Theorem~1.12]{Simonetti}). Start with the pair of weights \((2,2)\) with this reflection constructed by Simonetti~\cite[proof of Proposition~3.9]{Simonetti}. On component \(i\) blow up \((d_i-2)/2\) disjoint free orbits of smooth boundary points. The strict transform is anticanonical with the prescribed weights, and the lifted involution exchanges the exceptional curves over each orbit, so it remains free off the boundary. On each component an involution interchanging \(0\) and \(\infty\) has the form \(z \mapsto a/z\), so rescaling identifies the boundary action with the prescribed one. The reflection reverses the residues of the logarithmic two-form, hence the involution is antisymplectic.

Suppose now that \(q \ge 3\) and that \(V\) admits an \(\iota\)-equivariant smoothing with trivial action on the base. By Corollary~\ref{def:cor:equivariant-smoothing-only}, its quotient is a \(\mathbb{Q}\)-Gorenstein smoothing of \(X\). The involution \(\rho = -g_*\) of Theorem~\ref{thm:free-smooth-extension} induces the prescribed reflection on the boundary classes and restricts to \(-\iota\) on \(\Lambda\). Lemma~\ref{lem:free-action-cohomology-parity} gives \(H^1(C_2,P_\rho) = 0\) and \(y\cdot\rho y \in 2\mathbb{Z}\) for \(y \in P\).

Theorem~\ref{thm:period-from-free-canonical-cover} gives a period satisfying \(\varphi\circ\rho = \varphi^{-1}\) and \(\varphi(x) = (-1)^{x^2/2}\) on \(\Lambda^- = \ker(\rho-1 \mid \Lambda)\). By Lemma~\ref{lem:cone-preservation} and Proposition~\ref{prop:realized-compatible-period}, \(\rho\) preserves the generic ample cone, and a pair \((Y,D)\) with no internal \((-2)\)-curves realizes this period. The boundary cycle is negative definite and the two invariant boundary components have even self-intersection.

Theorem~\ref{thm:algebraic-freeness-bridge} now gives a holomorphic involution \(j\) with \(j_* = \rho = -g_*\) under the prescribed lattice identification, inducing the prescribed reflection on \(D\) and acting freely on \(Y\setminus D\). The reflection reverses the cyclic order of the residues along \(D\), so this involution acts by \(-1\) on \(H^0(Y,K_Y+D)\).

Conversely, suppose that \(q \ge 3\) and that the required pair \((Y,D)\) exists. Contracting \(D\) gives the cusp dual to \(V\), with the involution prescribed by the reflection of \(D\) (see Simonetti~\cite[Proposition~1.11 and Remark~1.13]{Simonetti}). It is \(V\), of multiplicity \(2q \ge 6\), that Simonetti~\cite[Theorem~0.2 and Section~3.1]{Simonetti} smooths equivariantly, by restricting the family of Gross, Hacking and Keel to the fixed locus on the base. The action on the base is therefore trivial.
\end{proof}

\section{Triangulations and smoothability}\label{sec:triangulations}

Assume \(q \ge 3\). We express the existence of the equivariant anticanonical pair in Theorem~\ref{thm:simonetti-equivariant} by inequalities on the vertex incidences of a polygon triangulation. This gives the smoothability criterion of Theorem~\ref{thm:QG-criterion}. In Section~\ref{sec:dimension-twelve} we apply it to smoothable symmetric cusps of embedding dimension twelve. The entries of an admissible chain \(k\) are the negatives of the self-intersections of the components of a fiber of a rational ruling. In the last subsection, we compare this ruling with the compactification of a cyclic quotient smoothing and interpret the additional inequality required by the prescribed reflection and boundary sections.

\subsection{Triangulations and anticanonical pairs}

Retain the cyclic indexing of \(D\) from Section~\ref{sec:necessity}. Write its weights as
\[
(d_0,d_1,\ldots,d_{q-1},d_q,d_{q-1},\ldots,d_1),
\]
and put \(H = (d_0+d_q)/2\). The two invariant boundary components have even weights \(d_0,d_q\). Write the central chain as
\[
(2^{a_0},c_1,2^{a_1},c_2,\ldots,c_s,2^{a_s}),
\quad c_i \ge 3.
\]
Choose the numbering of \(D\) so that the end \(2^{a_s}\) of the displayed central chain corresponds to \(D_0\).

\begin{lemma}\label{lem:v26-dual-weights}
The weights of the invariant boundary components are \(d_0 = 2(a_s+1)\) and \(d_q = 2(a_0+1)\). The intervening weights are
\[
(d_1,\ldots,d_{q-1}) =
(2^{c_s-3},a_{s-1}+3,2^{c_{s-1}-3},\ldots,
 a_1+3,2^{c_1-3}),
\]
where the sequence is \((2^{c_1-3})\) if \(s = 1\). Moreover,
\[
\sum_{j = 1}^{q-1}d_j+H = 2q+\ell-1.
\]
\end{lemma}
\begin{proof}
The weights follow from cusp duality as in Looijenga~\cite{Looijenga1981}, using the cyclic weight formula recalled by Simonetti~\cite[Remark~1.2]{Simonetti}. A reflected run of \(2t+1\) twos gives an invariant component of the dual cycle with self-intersection \(-((2t+1)+3) = -(2t+4)\). At an end of the central chain with \(a \ge 1\) twos, the run on the cover has length \(2a-1\), so its dual weight is \(2(a+1)\). If \(a = 0\), the invariant component of the cover cycle has even weight greater than two, and the middle component of its odd dual run has weight two. For the location of the invariant boundary components under the dual reflection, see Simonetti~\cite[Remarks~1.8 and~1.13]{Simonetti}. Adding these weights gives the asserted sum.
\end{proof}

Label the vertices of a convex \(q\)-gon cyclically by \(1,\ldots,q\); we call the vertex \(q\) the \emph{distinguished vertex}. The \emph{incidence} \(\nu_i\) of a triangulation at the vertex \(i\) is the number of its triangles containing \(i\), and \((\nu_1,\ldots,\nu_q)\) is the \emph{quiddity} of the triangulation.

For \(M(x) = \left(\begin{smallmatrix}x&-1\\1&0\end{smallmatrix}\right)\), the Conway--Coxeter identity~\cite{ConwayCoxeter} gives \(M(\nu_1)\cdots M(\nu_q) = -\mathrm{Id}\). Omitting the distinguished vertex gives
\[
M(\nu_1)\cdots M(\nu_{q-1}) = -M(\nu_q)^{-1}
 = \begin{pmatrix}0&-1\\1&-\nu_q\end{pmatrix}.
\]
For the identity and the effect of a fan subdivision on the weights, see Conley and Ovsienko~\cite[Sections~1.2 and~8.2]{ConleyOvsienko}. The bounds at the first \(q-1\) vertices also occur for cyclic quotient singularities (see N\'{e}methi and Popescu-Pampu~\cite[equation~(4.1.3) and Section~7.2]{NPPcyclic}). The reflection imposes the additional bound \(H\) at the distinguished vertex.

In a fan invariant under the reflection \((x,y) \mapsto (-x,y)\), we call the rays through \((0,1)\) and \((0,-1)\) the \emph{axial rays}; the other rays are \emph{nonaxial}.

\begin{lemma}\label{lem:v26-fan-quiddity}
Let \(q \ge 3\), and let \(\Sigma\) be a smooth complete fan in \(\mathbb{Z}^2\), invariant under \((x,y) \mapsto (-x,y)\) and containing the rays through \((0,\pm1)\). Suppose that its ordered right half has primitive generators \(v_0 = (0,1),v_1,\ldots,v_{q-1},v_q = (0,-1)\). Let \(w_0,w_q\) be the weights of the axial rays and \(w_1,\ldots,w_{q-1}\) the weights of the intervening rays. Then \(w_0,w_q\) are even, and
\[
(w_1,\ldots,w_{q-1},(w_0+w_q)/2)
\]
is the quiddity of a triangulation of a convex \(q\)-gon. Conversely, every such quiddity is obtained from a fan of this form, with any prescribed even \(w_0,w_q\) whose sum is twice its last entry.
\end{lemma}
\begin{proof}
Write \(v_i = (a_i,b_i)\), so that \(a_0 = a_q = 0\) and \(a_i > 0\) for \(1 \le i < q\). The relations \(v_{i-1}+v_{i+1} = w_i v_i\) give \(w_i a_i = a_{i-1}+a_{i+1}\). Thus all nonaxial weights are positive. Smoothness at the two axial rays gives \(a_1 = a_{q-1} = 1\), and reflection gives \(w_0 = 2b_1\) and \(w_q = -2b_{q-1}\).

If all the intervening weights were at least two, the sequence \(a_i\) would be convex with zero endpoints, contrary to its positivity. Hence some nonaxial weight is one. That ray and its reflected ray can be contracted: they lie on opposite sides of the axis, and the relation for a weight-one ray makes each contraction smooth. For \(q > 3\), contracting the pair decreases each neighboring nonaxial weight by one and any neighboring axial weight by two. These are precisely the changes obtained by removing an ear whose tip is not the distinguished vertex, with \((w_0+w_q)/2\) as the incidence at that vertex. For \(q = 3\), smoothness gives \(a_1 = a_2 = 1\) and \(b_1-b_2 = 1\), so the quiddity is \((1,1,1)\). Induction proves the first assertion.

Conversely, for a triangle and prescribed even \(w_0,w_q\) with \(w_0+w_q = 2\), take the right-half rays generated by \((0,1),(1,w_0/2),(1,w_0/2-1),(0,-1)\), and reflect them to obtain the left half. For a larger triangulation, remove an ear whose tip is not the distinguished vertex. Decrease each neighboring nonaxial weight by one. If the tip is adjacent to the distinguished vertex, decrease the corresponding axial weight by two and leave the other unchanged. Otherwise leave both axial weights unchanged. The axial weights remain even and their sum is twice the new distinguished incidence. By induction the smaller triangulation has the required fan. Reinserting each removed ear by subdividing the corresponding pair of reflected cones produces the desired fan.
\end{proof}

The fan in Lemma~\ref{lem:v26-fan-quiddity} also gives a geometric interpretation of the incidence sequence. Let \(\overline{Y}\) be its smooth toric surface, write \(v_i = (m_i,n_i)\), and denote the divisors of the axial rays by \(S_0,S_q\) and those of the intervening right-hand rays by \(C_1,\ldots,C_{q-1}\). Let \(j\) be the involution induced on \(\overline{Y}\) by \((z,w) \mapsto (z^{-1},-w)\).

We use negative continued fractions, with \([c_1,\ldots,c_r] = c_1-1/[c_2,\ldots,c_r]\) and \([c_r] = c_r\). A zero continued fraction is admissible if the matrix with diagonal \(c_1,\ldots,c_r\) and adjacent entries \(-1\) is positive semidefinite of corank one and its proper principal submatrices are positive definite.

\begin{lemma}\label{lem:toric-ruling}
The projection \((x,y) \mapsto x\) defines a rational ruling \(p\colon \overline{Y} \to \mathbb{P}^1\) with sections \(S_0,S_q\) and fibers
\[
F_0 = p^{-1}(0) = \sum_{i = 1}^{q-1}m_iC_i,\quad p^{-1}(\infty) = jF_0.
\]
Here \(C_i^2 = -w_i\), and the multiplicities satisfy
\[
\begin{gathered}
w_im_i = m_{i-1}+m_{i+1},\quad m_i > 0\quad (1 \le i < q),\\
m_0 = m_q = 0,\quad m_1 = m_{q-1} = 1.
\end{gathered}
\]
The sequence \((w_1,\ldots,w_{q-1})\) is an admissible zero continued fraction, and the incidence at the distinguished vertex is
\[
\nu_q = -\frac{S_0^2+S_q^2}{2}.
\]
\end{lemma}
\begin{proof}
Every cone in the right half of the fan maps into the nonnegative ray, and every cone in the left half maps into the nonpositive ray. Thus the lattice projection defines a toric morphism to \(\mathbb{P}^1\). The lattice map is surjective, so its fibers are connected, and its general fiber is the smooth complete toric curve \(\mathbb{P}^1\). On either axial divisor the induced map from the quotient lattice to the base lattice is an isomorphism, so both divisors are sections. The base coordinate \(z\) has order \(m_i\) along \(C_i\), giving the asserted fiber over \(0\). Since \(j\) sends \(z\) to \(z^{-1}\), it exchanges the fibers over \(0\) and \(\infty\). On the open torus, \(j\) acts freely and sends the logarithmic two-form \((dz/z)\wedge(dw/w)\) to its negative.

The toric intersection formula gives \(C_i^2 = -w_i\). Intersecting \(F_0\) with \(C_i\) gives the displayed recurrence, with \(m_0 = m_q = 0\). The multiplicities are positive because the intervening rays lie in the open right half-plane. Smoothness of the cones adjacent to the axial rays gives \(m_1 = m_{q-1} = 1\).

Let \(Q\) be the matrix with diagonal \(w_1,\ldots,w_{q-1}\) and adjacent entries \(-1\). The recurrence gives \(Qm = 0\), where \(m = (m_1,\ldots,m_{q-1})^{\mathsf{t}}\), and for every real vector \(u = (u_1,\ldots,u_{q-1})^{\mathsf{t}}\),
\[
u^{\mathsf{t}}Qu = \sum_{i = 1}^{q-2}m_im_{i+1}\left(\frac{u_i}{m_i}-\frac{u_{i+1}}{m_{i+1}}\right)^2.
\]
Hence \(Q\) is positive semidefinite with kernel \(\mathbb{R}m\). Its proper principal submatrices are positive definite, since a nonzero vector supported on a proper subset of the indices cannot be a multiple of \(m\). The determinant formula for negative continued fractions therefore shows that \([w_1,\ldots,w_{q-1}]\) is well defined and equals zero. Finally, \(S_0^2 = -w_0\) and \(S_q^2 = -w_q\), so the formula for \(\nu_q\) follows from Lemma~\ref{lem:v26-fan-quiddity}.
\end{proof}

A \emph{corner blowup} of a Looijenga pair is the blowup of a node of its boundary; the new boundary is the reduced inverse image, including the exceptional curve. An \emph{internal blowup} is the blowup of a smooth boundary point; the new boundary is the strict transform, excluding the exceptional curve. Both operations preserve the anticanonical condition.

A \emph{toric model morphism} \(\pi\colon(Y,D) \to (\overline{Y},\overline{D})\) is a composition of internal blowups of a smooth toric surface with its toric boundary, so \(\pi\) restricts to an isomorphism from \(D\) to \(\overline{D}\) (see Gross, Hacking and Keel~\cite[Definition~1.2]{GHK}). A chosen \emph{toric presentation} records these blowups together with the corner blowups used to construct the toric target. All corner blowups are included in \((\overline{Y},\overline{D})\). For involutions \(j\) and \(\overline{j}\), equivariance means \(\pi\circ j = \overline{j}\circ\pi\); in the chosen presentation, the center of each blowup step must be invariant under the involution on the preceding surface. In the equivariant constructions below, each such center consists of two distinct points exchanged by the involution.

We now obtain the prescribed boundary weights by internal blowups of the reflected toric surface.

\begin{proposition}\label{sw:prop-triangulation-pair-equivalence}
There exists a Looijenga pair \((Y,D)\) with the prescribed ordered boundary weights and an antisymplectic involution inducing the prescribed reflection and free on \(Y\setminus D\) if and only if a convex \(q\)-gon has a triangulation whose vertex incidences satisfy
\[
\nu_i \le d_i\quad(1 \le i < q),\quad \nu_q \le H.
\]
\end{proposition}

\begin{proof}
Suppose first that the triangulation satisfies the stated bounds. Put \(\eta_i = d_i-\nu_i\) for \(1 \le i < q\) and choose nonnegative integers \(\eta_0,\eta_q\) with \(\eta_0+\eta_q = H-\nu_q\). By Lemma~\ref{lem:v26-dual-weights},
\[
\sum_{i = 0}^q\eta_i = 2q+\ell-1-3(q-2) = m+1.
\]
For \(1 \le i < q\), the integer \(\eta_i\) counts the orbits to be blown up on the \(i\)-th exchanged pair. The remaining \(\eta_0+\eta_q\) orbits lie on the two invariant sections.

Set \(w_i = \nu_i\) for \(1 \le i < q\), \(w_0 = d_0-2\eta_0\), and \(w_q = d_q-2\eta_q\). The axial weights are even and \(w_0+w_q = 2\nu_q\). Lemma~\ref{lem:v26-fan-quiddity} gives a smooth complete fan with these weights and the prescribed reflection. Let \(p\colon\overline{Y} \to \mathbb{P}^1\) and \(j\) be as in Lemma~\ref{lem:toric-ruling}.

For \(1 \le i < q\), blow up \(\eta_i\) free orbits, each consisting of a smooth boundary point on \(C_i\) and its image on \(jC_i\). The two strict transforms have square \(-w_i-\eta_i = -d_i\). The exceptional curves belong to the total transforms of the fibers and are omitted from the boundary. On \(S_i\) for \(i = 0,q\), blow up \(\eta_i\) free orbits of smooth boundary points. Both points of each orbit lie on the same section, so its strict transform has square \(-w_i-2\eta_i = -d_i\).

The strict transform of the toric boundary is anticanonical. The involution is free on the open torus and exchanges the exceptional curves over each orbit. Thus its lift acts freely off the new boundary and still negates the logarithmic two-form.

Conversely, the prescribed boundary is negative definite and has \(2q \ge 6\) components. By Simonetti~\cite[Theorem~2.17]{Simonetti}, the pair is obtained from \(\mathbb{P}^1\times\mathbb{P}^1\) with its toric boundary by blowing up pairs of boundary points exchanged by the involution. An internal blowup leaves the nodes unchanged and commutes with any immediately following corner blowup. Performing the corner blowups first gives a toric surface with a reflected fan, and the internal blowups give the equivariant toric model morphism to it (see \cite[Remark~2.19]{Simonetti}).

By Lemma~\ref{lem:v26-fan-quiddity}, the nonaxial weights of this fan and half the sum of its axial weights form a triangulation quiddity. Each internal blowup orbit increases either the two weights of an exchanged pair by one each or a single axial weight by two. The resulting boundary weights therefore give \(\nu_i \le d_i\) for \(1 \le i < q\) and \(\nu_q \le H\).
\end{proof}

\begin{remark}
The bounds admit a triangulation if and only if some sequence of vertex deletions reduces the polygon to a triangle, each deletion decreasing the bounds at the two neighboring vertices by one and leaving all bounds positive. One direction follows by successively removing ears from an admissible triangulation. Conversely, start with the triangle and reverse the deletions by attaching ears; the positivity of the bounds at each stage ensures that the resulting incidences satisfy the original bounds.
\end{remark}

\subsection{The smoothing criterion}

The incidences away from the distinguished vertex determine its incidence through the total number of triangles. We record them as an ordered chain and apply Proposition~\ref{sw:prop-triangulation-pair-equivalence} to the equivariant smoothing criterion.

\begin{definition}\label{mc:chain}
Fix the order on the central chain and orient the half of the dual cycle as above. The \emph{admissible ordered chains} are the tuples \(k = (k_1,\ldots,k_{q-1})\), with \(k_i = \nu_i\), obtained from triangulations satisfying Proposition~\ref{sw:prop-triangulation-pair-equivalence}. The incidence at the distinguished vertex is
\[
\nu_q(k) = 3(q-2)-\sum_{i = 1}^{q-1}k_i.
\]
\end{definition}

We write \(\mathcal{K}(X)\) for the set of admissible ordered chains.

\begin{theorem}\label{thm:QG-criterion}
A quotient-cusp \(X\) with \(q \ge 3\) admits a \(\mathbb{Q}\)-Gorenstein smoothing if and only if there exists an admissible ordered chain.
\end{theorem}

\begin{proof}
By Corollary~\ref{def:cor:equivariant-smoothing-only} and Theorem~\ref{thm:simonetti-equivariant}, \(X\) admits a \(\mathbb{Q}\)-Gorenstein smoothing if and only if \(D\) is anticanonical on a smooth rational surface admitting an antisymplectic involution that induces the prescribed reflection and acts freely off \(D\). Proposition~\ref{sw:prop-triangulation-pair-equivalence} identifies this condition with the existence of a triangulation satisfying the incidence bounds. By Definition~\ref{mc:chain}, this is equivalent to the existence of an admissible ordered chain.
\end{proof}

\subsection{Smoothable symmetric cusps of embedding dimension twelve}\label{sec:dimension-twelve}

Let \((V,o)\) be a symmetric cusp of embedding dimension twelve, and let \(\iota\) be an antisymplectic involution acting freely on \(V\setminus\{o\}\). Throughout this subsection equivariant smoothings have trivial action on the base. We call a smoothing \emph{ordinary} when no extension of the involution is required. By Simonetti~\cite[Propositions~1.6, 1.9 and~1.11]{Simonetti}, the involution induces a reflection of the exceptional cycle \(E\) fixing two opposite components of even weight, and \(V\) is the canonical cover of its quotient \(Q(b_1,\ldots,b_\ell)\). For a given half-cycle with weights \((e_0,\ldots,e_h)\) and fixed ends, the quotient chain is \((1+e_0/2,e_1,\ldots,e_{h-1},1+e_h/2)\). The cover formula of Section~\ref{sec:preliminaries} gives \(-E^2 = 2q\). Since the embedding dimension is twelve, \(-E^2 = 12\) by the cusp multiplicity and embedding dimension formulas (see Simonetti~\cite[Section~1.1]{Simonetti}). Thus \(q = 6\).

The polygon in Theorem~\ref{thm:QG-criterion} is therefore a hexagon. Write \(B = (d_1,\ldots,d_5,H)\), where \(H = (d_0+d_6)/2\). Every entry of \(B\) is at least two. Up to dihedral symmetry, the incidence vectors of hexagon triangulations are
\[
(4,1,2,2,2,1),\quad (1,3,2,1,3,2),\quad (3,1,3,1,3,1).
\]
Number the vertices cyclically from \(1\) to \(6\) and write \(ij\) for the diagonal joining \(i\) to \(j\). The triples \(\{13,14,15\}\), \(\{25,26,35\}\), and \(\{13,15,35\}\) give these vectors, respectively. Their dihedral orbits have sizes \(6,6,2\), accounting for all fourteen triangulations. Hence an admissible chain exists if and only if, for some \(i\) modulo six, at least one of the following inequalities holds.
\begin{equation}\label{eq:hexagon-bounds}
B_i \ge 4,\quad
\min(B_i,B_{i+3}) \ge 3,\quad
\min(B_i,B_{i+2},B_{i+4}) \ge 3.
\end{equation}

\begin{theorem}\label{thm:dimension-twelve}
Suppose \(V\) admits an ordinary smoothing. Then \(V\) has no \(\iota\)-equivariant smoothing if and only if the cyclic weight sequence of \(E\) agrees, up to rotation and reversal, with a row of Table~\ref{tab:ten-cusps}. The cusp associated with each row admits an ordinary smoothing. Its weighted cycle has a unique reflection fixing two opposite components of even weight, and the quotient of the cusp by the prescribed involution has no \(\mathbb{Q}\)-Gorenstein smoothing.
\end{theorem}

\begin{table}[htbp]
\caption{The ten smoothable cusps without an equivariant smoothing. Row numbers refer to Simonetti's Table~1. The asterisk denotes the canonical cover of \(Q(2,6,3,3)\). The set \(S\) records the vertices of bound three, and the tuple \(I\) lists the centers of internal blowups by component.}
\label{tab:ten-cusps}
\centering\small
\setlength{\tabcolsep}{3pt}
\begin{tabular}{@{}ccccc@{}}
\toprule
Row & Cover cycle \(E\) & Quotient chain \(b\) & \(S\) & \(I\)\\
\midrule
1 & \((3,10,3,4)\) & \((6,3,3)\) & \(\{1,2\}\) & \((2,2,6,10)\) \\
2 & \((3,8,3,6)\) & \((5,3,4)\) & \(\{2,3\}\) & \((2,5,10,10)\) \\
5 & \((12,3,2,3)\) & \((7,3,2)\) & \(\{1,6\}\) & \((2,2,7,11)\) \\
7 & \((6,2,6,6)\) & \((4,6,2)\) & \(\{4,6\}\) & \((1,2,6,10)\) \\
8 & \((4,7,2,7)\) & \((3,7,2)\) & \(\{5,6\}\) & \((2,7,8,11)\) \\
9 & \((3,3,8,3,3,4)\) & \((5,3,3,3)\) & \(\{1,2,3\}\) & \((1,2,3,5,10,10)\) \\
10 & \((3,3,6,3,3,6)\) & \((4,3,3,4)\) & \(\{2,3,4\}\) & \((2,5,5,9,10,10)\) \\
11 & \((3,3,2,3,3,10)\) & \((6,3,3,2)\) & \(\{1,2,6\}\) & \((1,1,2,2,6,10)\) \\
12 & \((6,3,2,3,6,4)\) & \((3,6,3,2)\) & \(\{1,5,6\}\) & \((1,2,2,6,7,11)\) \\
\(\ast\) & \((2,6,3,4,3,6)\) & \((2,6,3,3)\) & \(\{1,2,6\}\) & \((1,2,2,6,11,11)\) \\
\bottomrule
\end{tabular}
\end{table}

In Table~\ref{tab:ten-cusps} and the four additional rows of Lemma~\ref{lem:hexagon-chains}, the bound at a vertex outside \(S\) is two. The ordered axial weights are \(d_0 = 4\) if the displayed chain ends in two and \(d_0 = 2\) otherwise, and \(d_6 = 4\) if it starts in two and \(d_6 = 2\) otherwise. Together these data recover the entire ordered dual cycle. For example, the first row gives \(Q(6,3,3)\), with \(d_0 = d_6 = 2\) and \(B = (3,3,2,2,2,2)\).

\begin{lemma}\label{lem:hexagon-chains}
Up to reversal, precisely eighteen central chains with \(q = 6\) fail the test \eqref{eq:hexagon-bounds}. Four have length two, nine have length three, and five have length four. Those of length two are \((2,8),(3,7),(4,6),(5,5)\). Those of lengths three and four are the ten in Table~\ref{tab:ten-cusps} and the four chains displayed below.
\[
\begin{array}{c|c|c|c}
\text{Simonetti row}& E & b & S\\ \hline
3 &(4,8,4,4)&(5,4,3)&\{1,3\}\\
4 &(6,4,6,4)&(4,4,4)&\{2,4\}\\
4 &(6,4,6,4)&(3,6,3)&\{1,5\}\\
6 &(10,4,2,4)&(6,4,2)&\{2,6\}
\end{array}
\]
Row~\(4\) has one reflection axis through the two components of weight six and another through the two of weight four.
\end{lemma}

\begin{proof}
If \eqref{eq:hexagon-bounds} fails, every bound is two or three, and \(S = \{i:B_i = 3\}\) contains neither an opposite pair nor an alternating triple. In particular \(|S| \le 3\). A set of size three with no opposite pair chooses one vertex from each of the three opposite pairs. Of the eight choices, six are consecutive triples and two are alternating. Thus a three-element \(S\) must be consecutive. Lemma~\ref{lem:v26-dual-weights} now gives
\[
 \ell-1 = \sum_{i = 1}^{6}(B_i-2) = |S| \le 3.
\]
This bounds the length of every possible central chain.

Write \(b = (2^{a_0},c_1,2^{a_1},\ldots,c_s,2^{a_s})\) as in Lemma~\ref{lem:v26-dual-weights}. Each interior weight \(a_j+3\) is at most three and \(H = a_0+a_s+2\) is at most three. Thus all interior \(a_j\) vanish and there is at most one end of weight two, consisting of a single component. The positive integers \(c_j-2\) form a composition of six. Let \(P \subseteq \{1,\ldots,5\}\) be the set of proper partial sums of \((c_s-2,\ldots,c_1-2)\). The lemma gives \(B_i = 3\) for \(1 \le i \le 5\) precisely when \(i \in P\). Conversely the successive differences between \(0\), the elements of \(P\), and \(6\) recover the composition.

If neither end has weight two, \(S = P\) and chain reversal sends \(P\) to \(6-P\). If one end has weight two, put it last. Then \(S = P\cup\{6\}\) and the orientation is fixed. For \(\ell = 2\), the allowed singleton cuts up to reversal and the empty cut with an end of weight two give the four chains in the statement. For \(\ell = 3\) with neither end of weight two, the allowable pairs are all two-element subsets of \(\{1,\ldots,5\}\) other than \(\{1,4\}\) and \(\{2,5\}\). They give five reversal classes. With an end of weight two, the single cut is \(1,2,4\), or \(5\), giving four more chains. For \(\ell = 4\) with neither end of weight two, the consecutive triples in \(\{1,\ldots,5\}\) give two reversal classes. With an end of weight two the allowable pairs are \(\{1,2\},\{1,5\},\{4,5\}\). Taking successive differences in these cases gives the displayed chains and those in Table~\ref{tab:ten-cusps}, up to reversal. The formula for the cover gives the indicated cycles \(E\).
\end{proof}

By Looijenga~\cite{Looijenga1981} and Gross, Hacking and Keel~\cite[Theorem~0.5]{GHKmirror}, \(V\) admits an ordinary smoothing if and only if its dual cycle \(D\) is anticanonical on a smooth rational surface. To test this condition, write \(C_j = D_{j-1}\) for \(1 \le j \le 12\). In the orientation specified by \(b\), their weights \(w_j = -C_j^2\) are
\[
 (w_1,\ldots,w_{12}) = (d_0,d_1,d_2,d_3,d_4,d_5,d_6,d_5,d_4,d_3,d_2,d_1).
\]
In particular \(\sum_j w_j = 2\sum_i B_i\), so \(D^2 = 24-\sum_j w_j = -2(\ell-1)\).

\begin{proposition}\label{prop:three-unsmoothable}
The cusps with exceptional cycles \((4,8,4,4)\), \((6,4,6,4)\), and \((10,4,2,4)\) admit no ordinary smoothing.
\end{proposition}

\begin{proof}
Suppose that one of the three dual cycles is an anticanonical divisor \(D\) on a smooth rational surface \(Y\). For row~\(4\) use the first of the two chains in Lemma~\ref{lem:hexagon-chains}. In each case \(K_Y^2 = D^2 = -4\), so \(L = \operatorname{Pic}(Y)\) is unimodular of signature \((1,13)\) and \(\det L = -1\). Since \(D = -K_Y\) is characteristic, \(v^2 \equiv v\cdot D \pmod{2}\) for every \(v \in L\). Write \(G\) for the intersection matrix of \(C_1,\ldots,C_{12}\). Its diagonal entries are \(-w_j\), and the only nonzero off-diagonal entries are the ones at cyclic neighbors.

Suppose first that the classes \(C_j\) are independent modulo two. We compute \(\det L\) modulo eight by splitting off \(U = \langle C_3,\ldots,C_{12}\rangle\) in \(L/8L\). Let \(F(i,j)\) be the determinant of the chain \(C_i,\ldots,C_j\), with values \(1\) for the empty chain and \(-w_i\) for a single vertex. Expansion along the last row gives \(F(i,j) = -w_jF(i,j-1)-F(i,j-2)\) for \(j > i\).

The determinant \(u = F(3,12)\) is odd in each case, so \(U\) is an orthogonal summand. Let \(s_1,s_2\) be the projections of \(C_1,C_2\) to \(U^\perp\), and let \(A\) be their Gram matrix. The numerators of the rational Schur complement with denominator \(u\) are \(-w_1u-F(3,11)\), \(u+1\), and \(-w_2u-F(4,12)\), respectively. Reducing the resulting fractions modulo eight gives the last column below.
\[
\begin{array}{c|r|rrr|c}
\text{Row}&u&uA_{11}&uA_{12}&uA_{22}&(A_{11},A_{12},A_{22})\bmod 8\\ \hline
 3&155&-244&156&-364&(4,4,4)\\
 4&419&-572&420&-660&(4,4,4)\\
 6&55&-184&56&-84&(0,0,4)
\end{array}
\]
The vectors \(s_1,s_2\) are independent modulo two. Choose dual vectors modulo two, lift them to \(U^\perp\), and invert the pairing matrix modulo eight to obtain \(t_1,t_2\) with \(s_i\cdot t_j = \delta_{ij}\). Since \(A \equiv 0 \pmod{2}\), the four vectors are independent modulo two and form a basis of \(U^\perp\). Its Gram matrix in this basis is \(\left(\begin{smallmatrix}A&I\\I&C\end{smallmatrix}\right)\). Both diagonal entries of \(C\) are odd, since \(t_i^2 \equiv D\cdot t_i \equiv (s_1+s_2)\cdot t_i \equiv 1 \pmod{2}\). All entries of \(A\) are divisible by four. Thus the determinant of this block matrix is \(\det(I-AC) \equiv 1-A_{11}-A_{22} \pmod{8}\). An odd change of basis has determinant with square one modulo eight. Consequently, in all three rows,
\[
\det L \equiv u\det(I-AC) \equiv u(1-A_{11}-A_{22}) \equiv 3 \pmod{8},
\]
contrary to \(\det L = -1\).

Suppose next that the classes are dependent modulo two. A nonzero relation gives an integral class \(Z = \frac{1}{2}\sum_j x_jC_j\) with \(x_j \in \{0,1\}\). Since \(D\) is characteristic, \(Z^2-Z\cdot D\) must be even. Pairing \(2Z\) with \(C_j\) gives \(x_{j+1} \equiv w_jx_j-x_{j-1} \pmod{2}\) with cyclic indices. Thus \((x_1,x_2)\) determines the relation. The three possible initial pairs give the following values of \(\frac{1}{4}x^{\mathsf{t}}Gx-\frac{1}{2}\mathbf{1}^{\mathsf{t}}Gx = Z^2-Z\cdot D\).
\[
\begin{array}{c|rrr|c}
\text{Row}&(0,1)&(1,0)&(1,1)&\{j:x_j = 0\}\text{ for the even value}\\ \hline
 3&-1&-3&0&\{3,11\}\\
 4&-3&-1&0&\{4,10\}\\
 6&-3&0&-1&\{2,12\}
\end{array}
\]
In each row only the even entry is possible. Hence \(2Z = D-R\), where \(R\) is the sum of the two indicated disjoint \((-2)\)-components. Since \(R^2 = -4\) and \(D\cdot R = 0\), we obtain \(Z^2 = Z\cdot D = -2\). Riemann--Roch gives \(\chi(\mathcal{O}_Y(-Z)) = 1\). Both \(-Z\) and \(K_Y+Z = -(D+R)/2\) have negative intersection with an ample divisor. By Serre duality, \(h^0(Y,\mathcal{O}_Y(-Z)) = h^2(Y,\mathcal{O}_Y(-Z)) = 0\), a contradiction.
\end{proof}

\begin{proof}[Proof of Theorem~\ref{thm:dimension-twelve}]
By Corollary~\ref{def:cor:equivariant-smoothing-only} and Theorem~\ref{thm:QG-criterion}, the central chains in Lemma~\ref{lem:hexagon-chains} exhaust the equivariant obstructions. If \(\ell = 2\), an anticanonical realization of \(D\) would have \(K_Y^2 = -2\), so \(b_2(Y) = 10-K_Y^2 = 12\). The twelve components of the negative-definite dual cycle would span a negative-definite subspace of rank twelve. The Hodge index theorem gives negative index eleven. Thus these four chains cannot have smoothable covers. Proposition~\ref{prop:three-unsmoothable} excludes the other four chains outside Table~\ref{tab:ten-cusps}.

For each of the ten remaining chains we construct a rational anticanonical realization. Starting with \(w\), subtract one from \(w_j\) for each occurrence of \(j\) in the tuple \(I\) in Table~\ref{tab:ten-cusps}. From the resulting cyclic sequence delete the component of weight one with the smallest surviving original label, and decrease both neighboring weights by one. Repeat until four components remain. In each row the resulting four weights are a cyclic permutation of \((-1,0,1,0)\). For example, after subtraction in row~\(1\) the weights are
\[
 (2,1,3,2,2,1,2,2,2,1,3,3).
\]
Deleting the original labels \(2,1,3,4,5,10,9,8\) in this order leaves \((0,1,0,-1)\). In every row one can therefore start with the toric boundary of \(\mathbb{F}_1\), reverse the eight deletions by corner blowups, and then perform the internal blowups on the components listed in \(I\). The resulting anticanonical boundary has weights \(w\). The ordinary smoothing criterion gives a smoothing in each case.

Finally an axis through positions \(a\) and \(a+h\) on a cycle of length \(2h\) is admissible precisely when both fixed weights are even and \(e_{a-j} = e_{a+j}\) for \(1 \le j < h\), with cyclic indices. Each of the ten displayed cycles has exactly one such axis. Thus the calculation applies to every allowed involution on each of these cusps. Corollary~\ref{def:cor:equivariant-smoothing-only} gives the assertion about its quotient.
\end{proof}

\begin{corollary}[Simonetti's Conjecture~3.6]\label{cor:simonetti-twelve}
Let \((V,o)\) be one of the twelve cusp surface singularities in Simonetti's Table~1, and let \(\iota\) be an antisymplectic involution acting freely on \(V\setminus\{o\}\). Then \(V\) admits no \(\iota\)-equivariant smoothing with trivial action on the base. Equivalently, \(V/\langle\iota\rangle\) admits no \(\mathbb{Q}\)-Gorenstein smoothing.
\end{corollary}

\begin{proof}
Theorem~\ref{thm:dimension-twelve} applies to rows \(1,2,5,7,8,9,10,11,12\) of Simonetti's Table~1. Rows \(3,4,6\) have no ordinary smoothing by Proposition~\ref{prop:three-unsmoothable}. These twelve rows are the ones in \cite[Conjecture~3.6]{Simonetti}.
\end{proof}

\begin{remark}\label{rem:Q2633}
For the canonical cover of \(Q(2,6,3,3)\), the bound is \(B = (3,3,2,2,2,3)\), so the vertices of bound three are consecutive across the end of the sequence. Its cycle \(E = (2,6,3,4,3,6)\) has the same multiset of weights as row~\(12\) of Simonetti's Table~1. The component of weight two has neighbors of weights \(6,6\) here and \(3,3\) in row~\(12\), so the two cyclic types are distinct. By Theorem~\ref{thm:dimension-twelve} this cover is the unique exception to the assertion of equivariant smoothability outside Table~1 in \cite[Proposition~3.4]{Simonetti}.
\end{remark}

\subsection{Comparison with cyclic quotient smoothings}\label{sec:cyclic-comparison}

We compare the compactification of a cyclic quotient smoothing with the equivariant anticanonical pairs used above. This identifies the additional inequality \(\nu_q(k) \le H\) with the condition for completing the two reflected fiber configurations with the prescribed boundary sections. Proposition~\ref{prop:cyclic-equivariant-completion} realizes the choice \(\eta_0 = 0\) in Proposition~\ref{sw:prop-triangulation-pair-equivalence}; the resulting pairs can be used in the smoothing construction of Section~\ref{sec:standard-construction}.

Put \(r = q-1\), and write \(N/A = [d_1,\ldots,d_r]\), with \(N > A > 0\) coprime. Consider the cyclic quotient singularity \(Z = \frac{1}{N}(1,N-A)\). Thus \((d_1,\ldots,d_r)\) is the dual Hirzebruch--Jung sequence of \(Z\).

Let \(\mathcal{K}(Z)\) consist of the integer tuples \(k = (k_1,\ldots,k_r)\) with \(k_i \le d_i\) for which the tridiagonal matrix with diagonal entries \(k_i\) and adjacent entries \(-1\) is positive semidefinite of corank one. These bounded admissible zero chains are precisely the \(k\)-sequences in the Christophersen--Stevens classification of the smoothing components of \(Z\). They satisfy \([k_1,\ldots,k_r] = 0\). Christophersen~\cite{Christophersen1991} constructed the corresponding deformations, and Stevens~\cite{Stevens1991Cyclic} proved that they account for all smoothing components of \(Z\) (see also N\'{e}methi and Popescu-Pampu~\cite[Section~5.2]{NPPcyclic}). Altmann~\cite[Section~4.2]{Altmann1998} described the corresponding \(P\)-resolutions in terms of their fans. By the triangulation description of the zero chains~\cite[Section~7.2]{NPPcyclic}, we have
\[
\mathcal{K}(X) = \{k \in \mathcal{K}(Z):\nu_q(k) \le H\}.
\]

The zero chain has the same multiplicities in the ruling of Lemma~\ref{lem:toric-ruling} and in the toric description of the corresponding \(P\)-resolution. Normalize the positive kernel vector by
\[
m_0 = m_{r+1} = 0,\quad m_1 = m_r = 1,\quad k_i m_i = m_{i-1}+m_{i+1}.
\]
For an index \(i\) with \(d_i > k_i\), the corresponding cone in Altmann's subdivision has roof height \(m_i\) and roof length \((d_i-k_i)m_i\) (see~\cite[Section~4.2]{Altmann1998}). If \(d_i = k_i\), the interval has length zero and gives no two-dimensional cone. Thus \(m_i\) is also the multiplicity of the \(i\)-th component of the ruling fiber, and \(d_i-k_i\) is the number of internal blowups needed to change its self-intersection from \(-k_i\) to \(-d_i\).

We now identify these blowups in the compactification of a cyclic quotient smoothing. Fix \(k \in \mathcal{K}(Z)\) and put \(\eta_i = d_i-k_i\) and \(\nu = \nu_q(k)\). The construction of N\'{e}methi and Popescu-Pampu~\cite[Theorem~8.4.6, Corollary~8.4.11 and Figure~9]{NPPcyclic} gives a rational surface \(A_k\) with a boundary chain \(V_0,\ldots,V_r\) satisfying
\[
V_0^2 = 1,\quad V_1^2 = 1-d_1,\quad V_i^2 = -d_i\quad(2 \le i \le r).
\]
There are \(\eta_i\) disjoint \((-1)\)-curves meeting \(V_i\) transversely once and disjoint from the other boundary components. The surface is obtained from \(\mathbb{P}^2\) by \(r-1\) toric blowups above the intersection of two coordinate lines, followed by these internal blowups at distinct points of the open torus orbits of the boundary components. Here \(V_0\) is the strict transform of the line at infinity and \(V_1\) is the strict transform of one of the other coordinate lines. The point \(o = V_0\cap V_1\) is untouched by this construction.

To exhibit the ruling, blow up \(o\), and write \(A_k' = \operatorname{Bl}_o A_k\). The pencil of lines through \(o\) gives a ruling \(A_k' \to \mathbb{P}^1\). Its fiber \(F_\infty = V_0'\) is smooth, and another fiber \(F_0\) consists of the chain \(V_1',\ldots,V_r'\), now with squares \(-d_1,\ldots,-d_r\), and the attached exceptional curves, with their fiber multiplicities.

The new exceptional curve \(S_0\) and the strict transform \(S_q\) of the third coordinate line are disjoint sections. They satisfy
\[
S_0^2 = -1,\quad S_q^2 = 1-\nu.
\]
Indeed, before the internal blowups, this surface is obtained from \(\mathbb{F}_1\) by \(r-1\) corner blowups over \(F_0\). Each corner blowup decreases the sum of the toric boundary self-intersections by three. The other boundary squares are \(0,-1,-k_1,\ldots,-k_r\), so
\[
-1-\sum_{i = 1}^{r}k_i+S_q^2 = -3(r-1).
\]
This gives the asserted square because \(\nu = 3(r-1)-\sum_i k_i\). The internal centers avoid the sections. In particular, precisely \(\nu\) of the corner blowups meet the section \(S_q\).

When \(k\) satisfies the additional bound for \(X\), elementary transformations, the construction over \(F_\infty\), and internal blowups on \(S_q\) complete the prescribed boundary. The following proposition carries this out while preserving a neighborhood of \(F_0\).

\begin{proposition}\label{prop:cyclic-equivariant-completion}
For \(k \in \mathcal{K}(X)\), there is a Looijenga pair \((Y,D)\) with the prescribed ordered boundary weights and a birational map \(A_k' \dashrightarrow Y\) that is an isomorphism on a neighborhood of the entire fiber \(F_0\). The pair admits an antisymplectic involution inducing the prescribed reflection and free on \(Y\setminus D\). The chosen presentation has \(\eta_0 = 0\) internal blowup orbits on \(S_0\) and \(\eta_q = H-\nu_q(k)\) on \(S_q\).
\end{proposition}

\begin{proof}
First adjust the sections by performing \(d_0-1\) elementary transformations at the intersection of \(S_0\) with the smooth fiber \(F_\infty\). Each consists of blowing up this intersection and contracting the strict transform of the fiber. It decreases \(S_0^2\) by one and increases \(S_q^2\) by one, and is an isomorphism near \(F_0\). The two section squares become \(-d_0\) and \(d_0-\nu\). The resulting surface is obtained from \(\mathbb{F}_{d_0}\) by the original sequence of blowups over \(F_0\).

Since \(d_0\) is even, \(\mathbb{F}_{d_0}\) has an involution preserving its two toric sections, exchanging the fibers over \(0\) and \(\infty\), and free off the toric boundary. To see this, use a base coordinate \(z\) and a fiber coordinate \(w\) on \(\mathcal{O}_{\mathbb{P}^1}(-d_0)\), with transition \(w' = z^{d_0}w\). The formula \((z,w) \mapsto (z^{-1},-z^{d_0}w)\) extends over the projective bundle and squares to the identity. At both fixed base points \(z = \pm1\), it acts on the fiber by \(w \mapsto -w\), so its only fixed points are the four points on the two sections. It changes the sign of the logarithmic two-form.

On \(\mathbb{F}_{d_0}\), perform the original sequence of corner and internal blowups over \(F_0\) together with its image sequence over \(F_\infty\). Centers on the two sides lie on disjoint fibers, so the sequences commute and the involution lifts after each pair of blowups. Equivalently, starting from the surface already constructed, perform only the image sequence over \(F_\infty\). This leaves a neighborhood of \(F_0\) unchanged.

The new fiber has the same boundary chain and attached exceptional curves as \(F_0\). The additional corner blowups meet \(S_q\) exactly \(\nu\) times and avoid \(S_0\); the internal blowups avoid both sections. The section squares are therefore \(-d_0\) and \(d_0-2\nu\).

It remains to obtain the prescribed weight on \(S_q\). Put \(h = H-\nu \ge 0\), and blow up \(h\) disjoint free orbits of smooth points of \(S_q\), away from the two distinguished fibers. The square of \(S_q\) decreases by \(2h\), giving \(d_0-2\nu-2h = -d_q\). The calculation is summarized below.

\begin{center}
\begin{tabular}{lcc}
\toprule
Surface & \(S_0^2\) & \(S_q^2\) \\
\midrule
\(A_k'\) & \(-1\) & \(1-\nu\) \\
After elementary transformations & \(-d_0\) & \(d_0-\nu\) \\
After the construction over \(F_\infty\) & \(-d_0\) & \(d_0-2\nu\) \\
After blowing up \(h\) orbits on \(S_q\) & \(-d_0\) & \(-d_q\) \\
\bottomrule
\end{tabular}
\end{center}

Let \(D\) consist of the two sections and the two chains of weights \((d_1,\ldots,d_r)\), omitting the exceptional curves of all internal blowups. Its cyclic weights are
\[
(d_0,d_1,\ldots,d_r,d_q,d_r,\ldots,d_1).
\]
Starting with the toric boundary on \(\mathbb{F}_{d_0}\), corner blowups preserve \(K+D = 0\) when the new exceptional curve is included, and internal blowups preserve it when that curve is omitted. Hence \(D\) is anticanonical. Every center is paired with a distinct image center, so the lifted involution remains free off \(D\). It preserves the two sections and exchanges the two chains, giving the prescribed reflection. Its action on the logarithmic two-form is still multiplication by \(-1\). All internal blowup orbits on the two sections lie on \(S_q\), and their number is \(h\), as asserted.
\end{proof}

\begin{remark}
The initial corner blowup preserves the open surface representing the cyclic quotient smoothing:
\[
A_k\setminus\bigcup_{i = 0}^{r}V_i \simeq A_k'\setminus\left(S_0\cup\bigcup_{i = 0}^{r}V_i'\right).
\]
The equivariant completion adds \(S_q\) to the boundary, constructs the reflected fiber over \(\infty\), and adjusts \(S_q^2\). In both constructions the components of the boundary chain in the fiber over \(0\) have self-intersections \(-k_i\) before the internal blowups and \(-d_i\) afterwards. The inequality \(\nu_q(k) \le H\) is exactly the condition that the required number \(H-\nu_q(k)\) of blowup orbits on \(S_q\) be nonnegative.

Conversely, let \(k \in \mathcal{K}(Z)\) and consider a ruling on a smooth projective surface with disjoint sections \(S_0,S_q\) satisfying \(S_0^2 = -d_0\) and \(S_q^2 = -d_q\). Suppose that two fibers, together with the sections, have the prescribed neighborhoods. Undo the internal and corner blowups in these two fibers. The images \(\overline{S}_0\) and \(\overline{S}_q\) of the sections remain disjoint. In each fiber exactly \(\nu = \nu_q(k)\) of the blowup centers lie on a section, so the sum of the self-intersections increases by \(2\nu\). For a general fiber \(F\) of the resulting ruling, \(F^2 = 0\) and \((\overline{S}_0-\overline{S}_q)\cdot F = 0\). The Hodge index theorem gives \(-d_0-d_q+2\nu = (\overline{S}_0-\overline{S}_q)^2 \le 0\), hence \(\nu_q(k) \le H\).
\end{remark}

\section{Ordered chains and smoothing components}\label{sec:marked-components}

Fix an order on the central chain of a quotient-cusp whose canonical cover is not a complete intersection. We recover the ordered chain of a smoothing component by counting rank-one subgroups in the compactification of the canonical-cover Milnor fiber. The counts are invariant under diagonal automorphisms and give the numbers of internal blowups on the nonaxial boundary components in any equivariant toric presentation of the associated pair. Starting from an admissible chain, we construct formal smoothing arcs and determine the analytic components of their quotients. To recover the original chain from these components in Section~\ref{sec:input-chain-recovery}, we keep track of the coefficient point and the identification of the central fiber.

\subsection{Recovering the ordered chain from a smoothing}
\label{mck:section}

Assume \(q \ge 3\) and consider only components \(B \in \mathscr{B}(X)\). Every smoothing arc on such a component is \(\mathbb{Q}\)-Gorenstein by Proposition~\ref{prop:basic-defect-identities}, so the corresponding Milnor fiber has the canonical double cover used in Section~\ref{sec:necessity}. We retain the ordered half \(D_0,D_1,\ldots,D_q\) of the dual cycle from Section~\ref{sec:triangulations}.

Fix \(B \in \mathscr{B}(X)\) and put \(F = F_B\). We regard \(F\), with its boundary identified with the link of \(X\), as a Stein filling of the link. Put \(Y_B = F^\#\cup \operatorname{nbd}(D)\). Use the free smooth involution \(g\) of Theorem~\ref{thm:free-smooth-extension}. On the lattice of invariant classes we use the positive form given by
\[
 P_B^+ = \ker(g_*-1 \mid H_2(Y_B;\mathbb{Z})),\quad
 (u,v)_+ = -\tfrac{1}{2} u\cdot v .
\]
For \(1 \leq i < q\), write \(\tau_i = [D_i]-[D_{\sigma(i)}]\). The relation \(g_*[D_i] = -[D_{\sigma(i)}]\) puts \(\tau_i\) in \(P_B^+\). Define an integer from the filling with its boundary identification by
\begin{equation}\label{mck:singleton}
 n_i(F) = \#\{\mathbb{Z}u \subset P_B^+:
  (u,u)_+ = 1, \lvert(u,\tau_j)_+\rvert = \delta_{ij}
       \text{ for every }1 \leq j < q\}.
\end{equation}
The count identifies the two generators \(u\) and \(-u\) of each rank-one subgroup. Once constancy on \(B\) is established, write \(n_i(B)\) for these counts.

We use the axial and nonaxial rays of Section~\ref{sec:triangulations}. To state diagonal invariance, recall the tube coordinates of Lemma~\ref{lem:free-antiholomorphic-dual-plumbing}, with lattice \(N\), monodromy \(A\) and reflection \(\Gamma\). The group \(\mathcal{D}_X\) is induced by the translations \(z \mapsto z+\delta\), modulo \(N\), satisfying
\[
 (A-I)\delta \in N,\quad (\Gamma-I)\delta \in N.
\]
These conditions express descent and commutation with the involution. On deformations with a central-fiber identification \(\alpha\), an element \(d \in \mathcal{D}_X\) acts by replacing \(\alpha\) with \(d\circ\alpha\). We first show that this action preserves the filling counts, then compute them from equivariant toric presentations.

\begin{lemma}\label{lem:v26-filling-count-invariance}

The integers \(n_i(F)\) depend only on the component \(B\). For every \(d \in \mathcal{D}_X\), one has \(n_i(dB) = n_i(B)\).

\end{lemma}

\begin{proof}

Along a path in the regular smoothing locus of \(B\), smooth transport on a Milnor representative fixes the central collar. The relative handle decomposition of the Stein filling gives a surjection \(\pi_1(L) \to \pi_1(F)\), so the boundary character determines the canonical double cover of \(F\). Transport lifts with the chosen boundary basepoints. Gluing the cap of Lemma~\ref{lem:free-antiholomorphic-dual-plumbing} identifies the lattices and each \(\tau_j\). The regular smoothing locus of the irreducible component is connected near the origin, so the counts \eqref{mck:singleton} are constant.

For invariance under \(\mathcal{D}_X\), take a translation \(z \mapsto z+\delta\) as above. Since \(A-I\) is invertible, the descent condition implies that \(\delta\) is real. Translation extends over the dual toric plumbing, preserves the labeled divisors and commutes with \(z \mapsto \Gamma\bar{z}+\tau\) modulo \(N\). It therefore identifies the two capped lattices with their scaled forms and their individual classes \(\tau_j\).
\end{proof}

For the next lemma, let \((Y,D,j)\) be the equivariant pair obtained from the filling as in Section~\ref{sec:necessity}. The involution is free on \(Y\setminus D\), and \(j_* = -g_*\) under the prescribed lattice identification. Choose an equivariant toric presentation and contract paired corner curves to a reflected Hirzebruch surface. For a total exceptional class \(E\), its pairing column is \(((E-jE,\tau_i)_+)_i\), and \(e_i\) denotes the \(i\)-th standard basis vector of \(\mathbb{Z}^{q-1}\). For a corner blowup inserting a ray \(c\), its parent rays are the two rays bounding the subdivided cone.

\begin{lemma}\label{lem:v26-toric-blowup-columns}

The classes \(E-jE\), one for each blowup orbit, form an orthonormal integral basis of \(P_B^+\). Their pairing columns are \(\pm e_i\) for internal orbits on \(D_i\), \(1 \le i < q\), zero for internal orbits on \(D_0,D_q\), and \(\pm(e_c-\sum_p e_p)\) for corner orbits, where \(p\) runs over the nonaxial parent rays. Every equivariant toric presentation therefore has exactly \(n_i(F)\) internal blowups on \(D_i\).

\end{lemma}

\begin{proof}

The construction in the proof of Theorem~\ref{thm:simonetti-equivariant} gives a holomorphic involution \(j\) on a deformation of the compactifying pair. Under the specified identification of Picard lattices, its action is \(j_* = -g_*\). By Simonetti~\cite[Theorem~2.17 and Remark~2.19]{Simonetti}, the pair has a presentation by equivariant blowups of \(\mathbb{P}^1\times\mathbb{P}^1\) with its toric boundary, whose two ruling classes are fixed by \(j\).

Consider now any equivariant toric presentation of the pair. Its internal centers form free \(j\)-orbits. Indeed, a fixed internal center would give an invariant exceptional curve meeting the boundary in one point, hence a fixed point off the boundary. The toric self-intersections of the two invariant boundary components therefore differ from \(-d_0,-d_q\) by even numbers. To see the resulting form of the lattice reflection \(M\), complete the primitive vector \(u\) of a fixed ray to a basis \(u,v\), and write \(Mv = au-v\). The neighbors of \(u\) are \(w = xu+v\) and \(Mw\). Since \(w+Mw = (2x+a)u\), evenness of the self-intersection forces \(a\) to be even. Replacing \(v\) by \(v-\tfrac a2u\) and using coordinates with respect to the basis \(v,u\) gives the reflection \((x,y) \mapsto (-x,y)\) of Section~\ref{sec:triangulations}. In these coordinates a fixed ray has even self-intersection in every smooth reflected fan containing the two fixed rays.

A smooth complete fan with more than four rays has a \((-1)\)-ray by the classification of smooth complete toric surfaces. Its reflection is a distinct \((-1)\)-ray on the other side of the fixed line. The fixed rays separate the two, so both can be contracted. Successive paired contractions end at a four-ray fan with rays \((0,\pm1),(\pm1,c)\). Its surface is \(\mathbb{F}_{2|c|}\). The exchanged rays give linearly equivalent fibers and the fixed rays give sections. Thus a fiber and a section form a \(j\)-fixed basis of its Picard group. On one half of this fan the inner weight is zero and the axial weights are \(2c,-2c\), whose half-sum is zero. The calculation in Lemma~\ref{lem:v26-fan-quiddity} therefore has the same initial data for every such presentation.

We now compute the invariant lattice from the blowup sequence. Starting with this fiber and section, use total transforms. Every subsequent blowup orbit contributes an orthogonal pair of exceptional classes \(E,jE\) of square \(-1\). Consequently the differences \(E-jE\) are an orthonormal integral basis of \(P_B^+\). Its rank-one subgroups generated by a vector of norm one are precisely their spans. Up to a common sign the pairing of \(E-jE\) with \(\tau_i\) in the scaled form is \(E\cdot(D_i-D_{\sigma(i)})\).

To compute the pairing columns, choose \(E\) on the ordered half when the centers are exchanged between halves. An internal orbit on a nonaxial component gives the column \(e_i\) of these pairings, up to sign. An internal orbit on an invariant boundary component gives the zero column. A corner orbit between two old rays inserts a new nonaxial ray \(c\), and its column has an entry on \(c\) and an entry of opposite sign on each nonaxial parent. There is at least one such parent. Indeed, the initial four-ray fan has one nonaxial ray on each half, and subdividing a cone never makes the two axes adjacent. The new and old row indices are distinct. These descriptions remain valid after later blowups because total transform preserves intersection with the strict transform of an old divisor and pairs to zero with a later exceptional divisor.

It follows that exactly the internal orbits over row \(i\) contribute to \eqref{mck:singleton}. Subtracting them gives the toric boundary weight \(k_i\). The fan calculation in Proposition~\ref{sw:prop-triangulation-pair-equivalence} gives the ordered chain and its admissibility, including the bound at the distinguished vertex.
\end{proof}

\begin{proposition}[Recovery of the ordered chain]\label{mc:recovery}
The assignment
\[
 \kappa\colon \mathscr{B}(X) \to \mathcal{K}(X),\quad
 B \mapsto (d_i-n_i(F))_{1 \le i < q},
\]
where \(F\) is a Milnor fiber on \(B\), is a well-defined \(\mathcal{D}_X\)-invariant map.
\end{proposition}

\begin{proof}
Lemma~\ref{lem:v26-filling-count-invariance} gives constancy and diagonal invariance. Lemma~\ref{lem:v26-toric-blowup-columns} identifies the internal multiplicities, and Lemma~\ref{lem:v26-fan-quiddity} shows that subtracting them from the boundary weights gives an admissible ordered chain.
\end{proof}

\subsection{Formal constructions and analytic smoothing components}\label{sec:formal-realization}

Section~\ref{sec:triangulations} gives a criterion for the existence of smoothings. To compare the components constructed below, we also need to preserve a chosen coefficient point, the central-fiber identification and finite-order coordinate data. The Gross--Hacking--Keel construction first gives formal families. We show that each formal smoothing determines a unique analytic smoothing component and admits analytic realizations with any prescribed finite jet. The finite-order statement will be used in Section~\ref{sec:input-chain-recovery}. Let \((S_X,0)\) be the semi-universal deformation base of \(X\).

\begin{lemma}\label{lem:v26-formal-smoothing-component}
Let \(\widehat{\mathcal{X}} \to \operatorname{Spf}\mathbb{C}[[w]]\) be a flat formal deformation of \(X\) with smooth generic fiber. Every formal classifying map to the completion of \((S_X,0)\) factors through the completion of a unique analytic irreducible component of \(S_X\), and this component is independent of the classifying map.
\end{lemma}

\begin{proof}
Two classifying maps and their isomorphisms with the given family glue on \(uv = 0\), since the isomorphisms agree on the central fiber. Pull the formal family back by \(w = u+v\). Relative formal versality extends the map and isomorphism to \(\mathbb{C}[[u,v]]\). At each order, glue the lift on the preceding thickening of the plane to the prescribed lift on the coordinate axes, then lift over the resulting Artinian extension (see Buchweitz and Flenner~\cite[Lemma~3.4.7 and Definition~3.4.8]{BFDef}). Since \(\mathbb{C}[[u,v]]\) is a domain, the restrictions of the classifying map to the two axes factor through the same analytic component. The semi-universal base is smooth on the smooth-fiber locus by openness of versality. The intersection of two distinct components therefore lies in the discriminant, and the analytic Nullstellensatz gives the same implication on formal arcs. A formal deformation with smooth generic fiber therefore determines a unique component, independently of its classifying map.
\end{proof}

Recall from Section~\ref{sec:preliminaries} that the semi-universal deformation \(\mathcal{V} \to (S_V,0)\) of \(V = X^\#\) carries compatible actions of \(G = \langle\iota\rangle\) on the family and the base. Its restriction to \(S_V^\iota\) is semi-universal for equivariant deformations with trivial action on the base. We need the corresponding lifting property with a prescribed isomorphism to finite order.

\begin{lemma}\label{lem:v26-equivariant-formal-lifting}
Every \(G\)-equivariant formal deformation of \(V\) over \(\mathbb{C}[[w]]\), with trivial action on the base, is induced by a formal arc in \(S_V^\iota\). Any classifying map and equivariant pullback isomorphism prescribed modulo \(w^n\) extend to such an arc and isomorphism.
\end{lemma}

\begin{proof}
Let \(A' \twoheadrightarrow A\) be a small extension of local Artin \(\mathbb{C}\)-algebras with trivial \(G\)-action. Given an equivariant deformation over \(A'\), fix a classifying map and an equivariant pullback isomorphism over \(A\). Versality of the semi-universal deformation, without the group action, lifts the corresponding maps of the base and total space (see Buchweitz and Flenner~\cite[Definition~3.4.8]{BFDef}). All \(G\)-conjugates of these lifts agree over \(A\). Average their homomorphisms on local rings, on both the base and the total space. These averages preserve products because the differences have values in square-zero ideals, and the two averaged maps still commute with the structure morphisms. The base map now factors through \(S_V^\iota\). The induced equivariant map to the pullback is an isomorphism by flatness over \(A'\) and reduction to \(A\). Iteration on \(\mathbb{C}[[w]]/(w^n)\) gives a formal classifying arc in \(S_V^\iota\) and a compatible equivariant isomorphism, extending any prescribed such data to finite order.
\end{proof}

Let \(\widehat{\mathcal{V}} \to \operatorname{Spf}\mathbb{C}[[w]]\) be a \(G\)-equivariant formal deformation of \(V = X^\#\), with trivial action on the base. Suppose that both \(\widehat{\mathcal{V}}\) and its quotient have smooth generic fibers.

\begin{lemma}\label{lem:v26-analytic-realization}
For every \(n\), there is an analytic equivariant deformation agreeing with \(\widehat{\mathcal{V}}\) modulo \(w^n\), whose quotient is a \(\mathbb{Q}\)-Gorenstein smoothing on the component determined by the formal quotient. Moreover, agreement to sufficiently high finite order, including the equivariant identification, forces every analytic equivariant deformation to give a quotient smoothing on that component.
\end{lemma}

\begin{proof}
Lemma~\ref{lem:v26-equivariant-formal-lifting} classifies the formal deformation in the completion of \(S_V^\iota\). Composing with an analytic classifying map for the quotient gives a formal classifying map to the semi-universal base of \(X\); its component is well defined by Lemma~\ref{lem:v26-formal-smoothing-component}. The approximation theorem of Artin~\cite[Theorem~1.2]{ArtinAnalytic} in the fixed base preserves any given finite jet. Choose one discriminant equation for the quotient and one for the cover, and one element of the defining ideal of each other component of the semi-universal base of \(X\), all with nonzero pullback along the formal arc. Choose the order of approximation greater than the orders of vanishing of these pullbacks and at least \(n\). The analytic arc then smooths the cover equivariantly, and its quotient determines the same component. Corollary~\ref{def:cor:equivariant-smoothing-only} shows that this quotient smoothing is \(\mathbb{Q}\)-Gorenstein.

For any analytic equivariant deformation agreeing with the formal one to this order, Lemma~\ref{lem:v26-equivariant-formal-lifting} supplies a formal classifying map extending the prescribed finite-order classifying data and isomorphism. The chosen functions still have nonzero pullback, so the cover and quotient are smoothings and the component is unchanged. Lemma~\ref{lem:v26-formal-smoothing-component} makes this component independent of the chosen formal classifying map.
\end{proof}

\subsection{Coefficient spaces and smoothing arcs}\label{sec:standard-construction}

Fix an admissible ordered chain \(k\) and an equivariant pair \((Y,D,j)\) obtained from the toric construction in Proposition~\ref{sw:prop-triangulation-pair-equivalence}. Proposition~\ref{prop:cyclic-equivariant-completion} describes the choice \(\eta_0 = 0\) through a cyclic quotient compactification.

Choose a blowup presentation in which all corner blowups precede blowups at distinct internal centers in free \(j\)-orbits. Let \(\bar{Y}\) be the smooth toric surface obtained after the corner blowups, and let \(\pi_{\mathrm{tor}}:Y \to \bar{Y}\) be the toric model morphism contracting the internal exceptional curves. Write \(E\) for an internal exceptional curve. Set \(n = 2q\) and \(Q = -(D_r\cdot D_s)\), with subscripts cyclic modulo \(n\). Here \(q \ge 3\), so \(n \ge 6\). The union \(V_n\) of the coordinate planes indexed by the edges of the \(n\)-cycle will occur in the family comparison of Section~\ref{sec:input-chain-recovery}.

Put \(P = \operatorname{Pic}(Y)\). For a coefficient monoid \(\mathcal{P} \subset P\) with group completion \(P\), write \(B_{\mathcal{P}} = \operatorname{Spec}\mathbb{C}[\mathcal{P}]\) for its affine toric coefficient base. We will choose a \(j\)-invariant saturated monoid whose cone contains the effective cone and has the two faces described below. The two faces determine the completions used for the cusp family and the Gross--Siebert family associated with \(\pi_{\mathrm{tor}}\).

Let \(\mathcal{F}\) be the pullback of a reflection-invariant ample integral divisor on \(\bar{Y}\). Define
\[
   f_i = \mathcal{F}\cdot D_i > 0,\quad
   (c_i)_i = Q^{-1}(f_i)_i,\quad \mathcal{L} = \mathcal{F}+\sum_i c_i D_i .
\]
After scaling \(\mathcal{F}\), the \(c_i\) are positive integers. Indeed \(Q\) is an irreducible positive definite matrix with nonpositive off-diagonal entries. The divisor \(\mathcal{L}\) has degree zero on \(D\), positive degree \(c_i\) on an exceptional curve over \(D_i\), and positive degree on every other irreducible curve. Moreover \(\mathcal{L}^2 > 0\), since \(\mathcal{L}^2 = \mathcal{L}\cdot \mathcal{F} \geq \mathcal{F}^2 > 0\). We have
\[
              d_ic_i-c_{i-1}-c_{i+1} = f_i .
\]

We require the cones generated by the boundary classes \([D_i]\) and by the internal exceptional classes to be faces of the coefficient cone, exposed by \(\mathcal{L}\) and \(\mathcal{F}\), respectively. We refer to them as the boundary face and the exceptional face.

\begin{lemma}\label{lem:v26-common-coefficient-cone}

There is a \(j\)-invariant saturated coefficient monoid whose group completion is \(\operatorname{Pic}(Y)\) and whose cone contains the effective cone, such that \(\mathcal{L}\) exposes the boundary-generated face and \(\mathcal{F}\) exposes the exceptional face of \(\pi_{\mathrm{tor}}\). It may be chosen inside any given cusp coefficient cone for the same pair.

\end{lemma}

\begin{proof}

We choose a coefficient monoid for both the cusp construction and the Gross--Siebert locus of \(\pi_{\mathrm{tor}}\). For this, take \((\delta_j)_j\) to be a sufficiently small positive rational multiple of \(Q^{-1}\mathbf{1}\) and set \(\mathcal{A} = \mathcal{L}-\sum_j\delta_jD_j\). Then \(\mathcal{A}\) has positive square and positive degree on every \(D_j\) and \(E\). All other irreducible curves \(C\) satisfy \(\mathcal{A}\cdot C \geq \mathcal{F}\cdot C > 0\), so \(\mathcal{A}\) is ample by the Nakai--Moishezon criterion. Enclose the closed cone of curves in a rational polyhedral cone \(K\) on which \(\mathcal{A}\) is strictly positive away from zero, using compactness of its ample slice. The cone
\[
 \sum_j\mathbb{R}_{ \geq 0}[D_j]+
 (K\cap\bigcap_j\{x:D_j\cdot x \geq 0\})
\]
contains the effective cone, and \(\mathcal{L}\) vanishes precisely on its boundary-generated face. Intersect this cone with a Gross--Siebert coefficient cone for \(\pi_{\mathrm{tor}}\) on which \(\mathcal{F}\) exposes the exceptional face, as in Gross, Hacking and Keel~\cite[Assumptions~3.13 and Remark~6.7]{GHKmirror}, and, when prescribed, with a cusp coefficient cone for the same pair. Intersect also with its \(j\)-translate and take the saturated monoid \(\mathcal{P}\) of integral points. These intersections still contain the effective cone, so both prescribed faces are retained.
\end{proof}

Fix a coefficient monoid \(\mathcal{P}\) as in Lemma~\ref{lem:v26-common-coefficient-cone}. Its boundary face is \(\mathcal{P}\cap\mathcal{L}^{\perp}\), consisting of the integral points in the cone generated by the \([D_i]\); its exceptional face is \(\mathcal{P}\cap\mathcal{F}^{\perp}\), consisting of the integral points in the cone generated by the internal exceptional classes. Let \(\mathcal{J}\) and \(G\) be the respective complementary monoid ideals. We use the same symbols for the monomial ideals they generate in \(\mathbb{C}[\mathcal{P}]\). The two faces define the closed toric subvarieties \(\operatorname{Spec}\mathbb{C}[\mathcal{P}\cap\mathcal{L}^{\perp}]\) and \(\operatorname{Spec}\mathbb{C}[\mathcal{P}\cap\mathcal{F}^{\perp}]\) of \(B_{\mathcal{P}}\). Completion along them is respectively \(\mathcal{J}\)-adic and \(G\)-adic.

We use Simonetti's lift of \(j\) to the Gross--Hacking--Keel family. Its action on the coefficient base is
\[
 z^\beta \mapsto (-1)^{(D_0+D_q)\cdot\beta}z^{j\beta}.
\]
In the normalized local ray charts, it sends \(X_i\) to \(s_iX_{-i}\), where \(s_0 = s_q = -1\) and \(s_i = 1\) at the other indices, taken modulo \(n\) (see Simonetti~\cite[Section~3.1, equation~(9) and the ensuing chart maps]{Simonetti}). A point of the coefficient torus is a character \(\chi:P \to \mathbb{C}^*\). It is fixed precisely when

\begin{equation}\label{eq:signed-characters}
 \chi(j\alpha) = (-1)^{(D_0+D_q)\cdot\alpha}\chi(\alpha)\quad(\alpha \in \operatorname{Pic}(Y)).
\end{equation}

Let \(\mathcal{S}_k\) be the normalization of the closure in \(B_{\mathcal{P}}\) of the fixed torus locus \eqref{eq:signed-characters}. The involution acts trivially on this base. Let \(\mathcal{O}_\partial \subset \mathcal{S}_k\) be its orbit over the open orbit of the boundary toric subvariety. On \(\mathcal{S}_k\), the pullbacks of \(\mathcal{J}\) and \(G\) define the completions along the inverse images of the boundary and exceptional toric subvarieties. Write \(S_{\mathcal{F}}\) for the latter completion. The cusp family is pulled back to the former completion, over the convergence neighborhood specified below; the Gross--Siebert family is pulled back to \(S_{\mathcal{F}}\). These notations refer to the chosen pair and coefficient monoid.

Write \(D_{\mathbb{Z}} = \sum_i\mathbb{Z}[D_i]\), \(P_j = P/(1-j)P\) and \(\pi:P \to P_j\). The saturated boundary face lattice is \(S_\partial = P_j\cap(\pi D_{\mathbb{Z}})_{\mathbb{Q}}\).

The ordered boundary coefficient map sends \(y \in \mathcal{O}_\partial\) to \((z^{[D_i]}(y))_i\). For a tuple \(a = (a_i)_i\) in the image of this map, let \(P_a\) be its fiber over \(a\). The relations \eqref{eq:signed-characters} for the boundary classes extend to the closure, so \(a_{-i} = (-1)^{(D_0+D_q)\cdot D_i}a_i\). In particular, \(a_{-1} = -a_1\).

The boundary torus has coordinates \(t = (t_i)_{i \in \mathbb{Z}/n\mathbb{Z}}\). Its action on coefficient monomials and local ray coordinates is
\[
 z^\beta \mapsto \left(\prod_i t_i^{D_i\cdot\beta}\right)z^\beta,
 \quad X_i \mapsto t_iX_i.
\]
Thus \(z^{[D_i]}\) has character \(t_{i-1}t_{i+1}t_i^{D_i^2}\) (see Gross, Hacking and Keel~\cite[Definition~5.1 and Theorem~5.2]{GHKmirror}). A reflection-fixed boundary translation satisfies \(t_i = t_{-i}\); it preserves the signed fixed locus and acts on its normalization.

\begin{lemma}\label{lem:v26-boundary-characters}

The set \(P_a\) is a torsor under \(\operatorname{Hom}(S_\partial/\pi D_{\mathbb{Z}},\mathbb{C}^*)\). The torus of reflection-fixed boundary translations acts through an isogeny on \(\mathcal{O}_\partial\), and the stabilizer of \(a\) in this torus acts transitively on \(P_a\).

\end{lemma}

\begin{proof}
Use the basis of \(P\) in the proof of Lemma~\ref{lem:v26-toric-blowup-columns}. The involution fixes the fiber and section classes of \(\mathbb{F}_{2|c|}\) and interchanges the two total exceptional classes in each blowup orbit. Thus \(P_j\) is free. The sum \(D_0+D_q\) pairs evenly with both fixed classes, since its pushforward to \(\mathbb{F}_{2|c|}\) is the sum of two disjoint sections of even self-intersection. On each exchanged pair we may prescribe the value of a character on one member and use \eqref{eq:signed-characters} to determine its value on the other. This gives a solution \(\chi_0\) of \eqref{eq:signed-characters}.

Dividing by \(\chi_0\) identifies the solutions with \(\operatorname{Hom}(P_j,\mathbb{C}^*)\). Normalizing the toric closure replaces the lattice of the boundary face by its saturation \(S_\partial\) in \(P_j\). The ordered coefficients prescribe the restriction to \(\pi D_{\mathbb{Z}}\). Hence the lifts of \(a\) form a torsor under \(\operatorname{Hom}(S_\partial/\pi D_{\mathbb{Z}},\mathbb{C}^*)\).

The boundary intersection form is negative definite, so its restriction to the reflection-invariant rational subspace is nondegenerate. The character formula for the boundary action therefore gives an isogeny from the reflection-fixed torus onto the torus of \(\mathcal{O}_\partial\). Since the boundary classes are independent and \(S_\partial/\pi D_{\mathbb{Z}}\) is finite, restriction to \(\pi D_{\mathbb{Z}}\) gives a further isogeny onto the torus of tuples \((r_i)_i\) with \(r_{-i} = r_i\). A reflection-fixed translation carrying one lift of \(a\) to another necessarily fixes \(a\), which proves the last assertion.
\end{proof}

Fix chart radii \(1 < R_0 < R_1\). In each comparison below the finitely many coefficient cones have the same boundary face. In the common toric subvariety defined by that face, choose a neighborhood \(U_{\mathcal{J}}\) of the vertex contained in the convergence neighborhoods constructed by Gross, Hacking and Keel~\cite[Theorems~7.5 and~7.7]{GHKmirror} for all these cones and both radii. We may define \(U_{\mathcal{J}}\) by upper bounds on \(\lvert z^p\rvert\) for a finite set of nonzero generators \(p\) of the boundary monoid. Choose \(x\) on \(\mathcal{O}_\partial\) with image in \(U_{\mathcal{J}}\), which is possible since the orbit has the vertex in its closure. From now on take \(a = (z^{[D_i]}(x))_i\). The points of \(P_a\) may have distinct images in the ambient boundary toric subvariety.

Write \(X_{i-1}X_{i+1} = a_i^0 X_i^{d_i}\) in the normalized central ray charts of \(X^\#\). Substitution of \(s_iX_{-i}\) for \(X_i\) gives
\[
a_{-i}^0 = s_{i-1}s_{i+1}s_i^{-d_i}a_i^0 = (-1)^{(D_0+D_q)\cdot D_i}a_i^0.
\]
Thus the ratio \(a_i/a_i^0\) is invariant under reflection. By the isogenies in the proof of Lemma~\ref{lem:v26-boundary-characters}, we may choose \(t_i = t_{-i}\) with \(t_{i-1}t_{i+1}t_i^{-d_i} = a_i/a_i^0\). For this fixed \(a\), we use the same scalars \(t_i\) in \(X_i \mapsto t_iX_i\) to identify the original central charts equivariantly with those at every \(y \in P_a\).

A \emph{formal smoothing arc} through a point of \(\mathcal{O}_\partial\) is a formal arc in \(\mathcal{S}_k\) for which the pullback of the cusp family from the \(\mathcal{J}\)-adic completion has smooth generic fiber and the involution acts freely there. Its quotient is a formal \(\mathbb{Q}\)-Gorenstein smoothing of \(X\).

\begin{lemma}\label{lem:v26-source-component}

If the equivariant cusp family admits a formal smoothing arc through \(x \in \mathcal{O}_\partial\), then all formal smoothing arcs through \(x\) determine the same component in \(\mathscr{B}(X)\).

\end{lemma}

\begin{proof}

The quotient of the signed formal family is flat with central fiber identified with \(X\). In characteristic zero, averaging over the group projects onto the invariant submodule. Thus taking invariants is exact and commutes with base change when the group acts trivially on the base. Formal versality gives a classifying map to the completion of the semi-universal base of \(X\). The completed local ring of the normalized toric coefficient base \(\mathcal{S}_k\) at the chosen point is a domain, so the image lies on one analytic component.

By Lemma~\ref{lem:v26-formal-smoothing-component}, a formal smoothing arc determines a unique component independently of its classifying map. The domain argument for the family over the completed local ring of \(\mathcal{S}_k\) puts all such arcs through the chosen point on the same component. Lemma~\ref{lem:v26-analytic-realization} gives analytic equivariant realizations preserving any required finite jet. Their quotients belong to \(\mathscr{B}(X)\) and determine this same component.
\end{proof}

\begin{lemma}\label{lem:v26-boundary-transport}

A reflection-fixed boundary translation \(t\) between points of \(\mathcal{O}_\partial\) over \(U_{\mathcal{J}}\) induces an equivariant isomorphism of the corresponding formal families. On the ordered central charts it acts by \(X_i \mapsto t_iX_i\). If \(t\) fixes the ordered coefficients, its restriction to the quotient central fiber is the corresponding element of \(\mathcal{D}_X\).

\end{lemma}

\begin{proof}

We first decompose the given translation into factors compatible with the chart radii. Take a reflection-fixed translation \(t\) carrying one point of \(\mathcal{O}_\partial\) over \(U_{\mathcal{J}}\) to another. Choose logarithms \(\ell_i = \ell_{-i}\) of its scalars. Along \((\exp(s\ell_i))_i\), for \(0 \le s \le 1\), the logarithm of each \(\lvert z^p\rvert\) varies linearly between its endpoint values, so the coefficient path stays in \(U_{\mathcal{J}}\). Subdivide the path so that each successive factor \(h\) and its inverse satisfy \(R_0 \lvert h_{i \pm 1}/h_i\rvert < R_1\) for every \(i\).

For each factor, the coordinate substitutions define maps between the smaller and larger charts. Before contraction, \(X_i = 0\) cuts out the exceptional divisor in the \(i\)-th chart and the ratios \(X_{i \pm 1}/X_i\) are regular there. The substitution \(X_i \mapsto h_i X_i\) multiplies these ratios by \(h_{i \pm 1}/h_i\) and preserves the exceptional divisor. Restrict the tubular neighborhood upstairs to the inverse image of the target neighborhood. Then after shrinking the bound on \(\lvert X_i\rvert\) the \(R_0\)-chart maps into the \(R_1\)-chart with the same index. Modulo the period action the smaller charts cover the exceptional cycle, so properness of the contraction gives a cover of a punctured neighborhood of the section (see Gross, Hacking and Keel~\cite[proof of Theorem~7.5(2)]{GHKmirror}).

Modulo each power \(I = \mathcal{J}^m\) the diagram has finitely many walls and their functions are finite sums of monomials of weight zero (see Gross, Hacking and Keel~\cite[proofs of Theorems~5.2 and~7.7]{GHKmirror}). The substitutions preserve the chart equations and commute with the wall-crossing maps on adjacent overlaps. Their periodic scalars give descent under the period action, and \(h_i = h_{-i}\) gives commutation with the signed involution (see Simonetti~\cite[Section~3]{Simonetti}).

These maps extend over the vertex. On the reduced family the substitutions preserve the exceptional cycle and descend through its proper contraction, sending the vertex to the vertex. The formula \(\mathcal{O}_{X_I} = i_* \mathcal{O}_{X_I^\circ}\) for the punctured inclusion extends the maps across the section (see Gross, Hacking and Keel~\cite[proof of Theorem~7.7]{GHKmirror}). The substitutions for \(h^{-1}\) give the inverse after restriction to smaller neighborhoods. These maps commute with reduction in \(m\). Pulling back to the normalization of the signed coefficient locus, composing the factors and passing to the limit identifies the formal families at the two points.

On the ordered central charts the composite is \(X_i \mapsto t_i X_i\). An element fixing the ordered coefficients therefore transports the quotient smoothing to that at the translated lift and restricts on the central fiber to the induced diagonal automorphism of \(X\). Conversely the equations \(t_{i-1}t_{i+1}t_i^{D_i^2} = 1\) give precisely the diagonal scalars preserving the ordered cusp charts. An element fixing \(x\) preserves its component by Lemma~\ref{lem:v26-source-component}. The full stabilizer of the ordered coefficients can permute the lifts and transports a formal smoothing arc at one lift to every other lift.
\end{proof}

For the next lemma, let \(\mathcal{P}_{\mathrm{old}}\) be a coefficient monoid for the cusp construction of the same pair, and let \(\mathcal{P} \subset \mathcal{P}_{\mathrm{old}}\) be a common refinement as in Lemma~\ref{lem:v26-common-coefficient-cone}, with the same saturated boundary face lattice. The inclusion induces a monomial map from the old affine coefficient base to the new one and hence a map \(\rho:\mathcal{S}_{k,\mathrm{old}} \to \mathcal{S}_k\) between the normalizations of the closures of the fixed loci in their coefficient tori. Choose \(x_{\mathrm{old}} \in \mathcal{O}_{\partial,\mathrm{old}}\) over a common convergence neighborhood \(U_{\mathcal{J}}\), with the central-fiber identification fixed as above. Use the induced identification at \(\rho(x_{\mathrm{old}})\).

\begin{lemma}\label{lem:v26-coefficient-refinement}
Composing any formal arc through \(x_{\mathrm{old}}\) with \(\rho\) gives an isomorphic equivariant formal deformation of \(X^\#\) and preserves its signed boundary character. In particular, a formal smoothing arc determines the same component after composition.
\end{lemma}

\begin{proof}

Both group completions are the Picard lattice, and both boundary faces consist of the integral points of the cone generated by the \([D_i]\). On the two normalized boundary orbits, \(\rho\) therefore induces the identity on the character lattice \(S_\partial = \operatorname{sat}(\pi D_{\mathbb{Z}})\) of Lemma~\ref{lem:v26-boundary-characters}. It carries each lift of the prescribed ordered coefficients to the lift with the same signed boundary character.

Take a formal arc through the chosen point of \(\mathcal{S}_{k,\mathrm{old}}\) and compose it with \(\rho\). On the boundary face the wall functions are one, and the map fixes the boundary coefficients and ordered ray coordinates in the punctured cusp charts of Gross, Hacking and Keel~\cite[Theorem~7.5]{GHKmirror}. For each \(N\), both restrictions to \(\mathbb{C}[[s]]/(s^{N+1})\) factor through finite-order cusp thickenings, since every monomial off the face maps into \((s)\). The effective wall classes and the boundary kink classes belong to \(\mathcal{P}\). The chart equations, wall-crossing maps and theta sums thus have identical monomial coefficients after the two substitutions. The sums agree term by term on sufficiently small common chart neighborhoods by normal convergence in Gross, Hacking and Keel~\cite[Section~7.3 and Theorem~7.7]{GHKmirror}. The resulting identifications of the punctured families commute with the signed involution and with reduction in \(N\).

The identifications extend uniquely over the vertex. Indeed, flatness identifies each successive quotient of the \(s\)-adic filtration with the structure sheaf of the central cusp, which has depth two there. Passing to the limit and taking invariants gives an isomorphism of the quotient deformations restricting to \(\mathrm{id}_X\). In particular, a smoothing arc on the original coefficient base determines the same component after composition with the monomial map, and Lemma~\ref{lem:v26-source-component} identifies it with the component of any smoothing arc through that new point.
\end{proof}

\begin{proposition}\label{prop:v26-signed-smoothing-existence}
For every admissible ordered chain \(k\), the equivariant cusp family admits a formal smoothing arc through the chosen point \(x \in \mathcal{O}_\partial\) over \(U_{\mathcal{J}}\). Its quotient has an analytic \(\mathbb{Q}\)-Gorenstein realization as a deformation of \(X\).
\end{proposition}

\begin{proof}
We construct a nonzero annihilator of the relative singular scheme at the prescribed boundary point \(x\). We first work on the exceptional-face completion \(S_{\mathcal{F}}\), pass to the completion at the common vertex \(o\), and then work on the boundary-face completion.

Use the coefficient cone of Lemma~\ref{lem:v26-common-coefficient-cone}. Up to translation of the dense torus, \(\mathcal{S}_k\) is a normal affine toric variety. The invariant forms \(\mathcal{F},\mathcal{L}\) descend to its character lattice and expose the exceptional and boundary faces, respectively. The two families agree on completion at \(o\). Indeed, modulo each power of the maximal ideal at \(o\) they are pullbacks of the same Gross--Hacking--Keel family at the toric vertex~\cite[Theorems~2.28 and~7.7]{GHKmirror}. Their relative singular schemes agree there as well, since they are defined by Fitting ideals.

Let \(f\) denote the Gross--Siebert family on \(S_{\mathcal{F}}\) and \(Z\) its relative singular scheme. Put \(a_i = z^{[D_i]}\) and \(b_{ij} = z^{[E_{ij}]}\), where \(j\) indexes the internal exceptional curves on ray \(i\). Set
\[
g = \prod_i\left(a_i\prod_{j < l}(b_{ij}-b_{il})^2\right).
\]
The ray equations~\cite[Lemma~4.5]{GHKmirror} give \(\Supp(g\mathcal{O}_Z) \subset s((S_{\mathcal{F}})_{\mathrm{red}})\), where \(s\) is the vertex section over the reduced face. The product \(g\) is a nonzero element of the coordinate ring \(\mathbb{C}[\mathcal{S}_k]\). The Picard basis in the proof of Lemma~\ref{lem:v26-boundary-characters} gives one independent torus coordinate for each orbit of internal exceptional classes. Thus centers on a ray in different orbits have distinct coefficient functions. Two centers in the same orbit on an invariant ray have coefficients \(b\) and \(-b\).

Since \(g\mathcal{O}_Z\) has proper support over \(S_{\mathcal{F}}\), the ideal
\[
K_g = \ker\left(\mathcal{O}_{S_{\mathcal{F}}} \to f_*(g\mathcal{O}_Z)\right),\quad a \mapsto ag\cdot 1_Z,
\]
is coherent. Over the open orbit of the exceptional toric subvariety, Gross, Hacking and Keel~\cite[Proposition~4.3]{GHKmirror} give a monomial in the relative singular ideal at the section. Its restriction to \(S_{\mathcal{F}}\) is nonzero and belongs to \(K_g\) over this orbit because \(g\mathcal{O}_Z\) is supported on the section. The completion \(S_{\mathcal{F}}\) is connected. Its local rings are domains, as their maximal-ideal completions are the completed local rings of the normal toric variety \(\mathcal{S}_k\). Hence \(K_g\) has nonzero stalk at \(o\) (see \cite[proofs of Lemmas~7.15--7.16]{GHKmirror}). Multiplying a nonzero element of this stalk by \(g\) gives a nonzero annihilator of \(\mathcal{O}_Z\) on the common vertex completion.

On the boundary-face completion, let \(Z'\) be the relative singular scheme of the cusp family. Use \(g' = \prod_i a_i\) and define \(K_{g'}\) in the same way. The sheaf \(g'\mathcal{O}_{Z'}\) has proper support~\cite[Lemma~7.14]{GHKmirror}. By exactness of completion and the theorem on formal functions, the completion of \(K_{g'}\) at \(o\) is the kernel of the map defined by multiplication by \(g'1_{Z'}\) on the vertex completion (see \cite[proof of Lemma~7.15]{GHKmirror}). This kernel contains the annihilator constructed above, so \(K_{g'}\) is nonzero at \(o\).

The inverse image of \(U_{\mathcal{J}}\) in the closure of \(\mathcal{O}_\partial\) is connected, since positive monomial scaling contracts it to \(o\) within the defining bounds. The local rings of the \(\mathcal{J}\)-adic completion are domains as above. Thus \(K_{g'}\) has nonzero stalk at \(x\). Since \(g'\) is a unit at \(x\), every element of this stalk annihilates \(\mathcal{O}_{Z'}\).

In the completed local ring at \(x\), extend a nonzero annihilator to a system of parameters. Cut by the other parameters and normalize a one-dimensional component~\cite[proof of Lemma~7.17]{GHKmirror}. The annihilator becomes a unit on the generic fiber of this formal disc, so that fiber is smooth.

The fixed locus is finite over the formal disc by topological Nakayama, since its special fiber is supported at the cusp point. As in Lemma~\ref{def:prop:automatic-freeness}, antisymmetrization gives an anti-invariant generator of the relative dualizing module. At a fixed geometric point of the smooth generic fiber the tangent eigenvalues would be \(1,-1\). Linearization in characteristic zero would then give a fixed curve, contrary to finiteness. The involution therefore acts freely on the generic fiber. Lemmas~\ref{lem:v26-source-component} and~\ref{lem:v26-analytic-realization} give an analytic \(\mathbb{Q}\)-Gorenstein realization of the quotient on the component so determined.
\end{proof}

For \(y \in P_a\), let \(C_y\) be the smoothing component determined by a formal smoothing arc through \(y\). Proposition~\ref{prop:v26-signed-smoothing-existence} and Lemma~\ref{lem:v26-source-component} give its existence and independence of the arc.

\begin{corollary}\label{mc:signed-source}
For every \(y \in P_a\),
\[
 \{C_{y'} \mid y' \in P_a\} = \mathcal{D}_X C_y.
\]
\end{corollary}

\begin{proof}
Lemma~\ref{lem:v26-boundary-characters} gives transitivity of the reflection-fixed boundary translations preserving \(a\) on \(P_a\). Lemma~\ref{lem:v26-boundary-transport} identifies their action on the corresponding components with that of \(\mathcal{D}_X\).
\end{proof}

\section{Recovery of the prescribed chain}\label{sec:input-chain-recovery}

We retain the notation of Section~\ref{sec:standard-construction} for an admissible ordered chain \(k\) and a chosen equivariant pair \((Y,D,j)\), with \(q \ge 3\). For every smoothing component \(C_k\) obtained there, we prove
\[
n_i(C_k) \ge d_i-k_i\text{ for }1 \le i < q,\text{ hence }\kappa(C_k)_i \le k_i.
\]
Lemma~\ref{lem:v26-comparable-chains} then gives \(\kappa(C_k) = k\). To obtain the inequalities, we compare the cusp and Gross--Siebert families in each nonaxial ray chart and cap their vanishing thimbles with normal disks to the boundary. The analytic arc used for this calculation may depend on the ray while remaining on the same component \(C_k\).

\subsection{Comparison of the two families in a ray chart}\label{sec:ray-chart-comparison}

Fix a point \(x \in \mathcal{O}_\partial\) over \(U_{\mathcal{J}}\), and let \(C_k\) be the component determined by a formal smoothing arc there. Existence is Proposition~\ref{prop:v26-signed-smoothing-existence}, and independence of the arc is Lemma~\ref{lem:v26-source-component}. We retain \(\pi_{\mathrm{tor}},\mathcal{F},\mathcal{L},c_i,f_i,Q,n,V_n\), the coefficient monoid \(\mathcal{P}\), and the corresponding identifications of the cusp and its boundary from Section~\ref{sec:standard-construction}. As there, \(E\) denotes an internal exceptional curve. For \(p \in \mathcal{O}_\partial\) over \(U_{\mathcal{J}}\), write \(\Theta_j(p)\) for the restriction of the theta function of the primitive ray \(j\) to the central cusp at \(p\). This is the sum of the corresponding monomials over their period orbit, with coefficients specialized at \(p\).

For the following toric calculation, use boundary torus coordinates \(b\) and normal characters \(X^m\) at \(x\). The degree \(\mathcal{L}(m)\) is positive for every nonzero normal character. Let \(M_0\) be a positive integer specifying the perturbation order. Vary the boundary coordinates by multiplicative units \(1+v_\alpha t^{M_0}\), and vary the character of the normal lattice through its free torus coordinates; the orders of the normal characters are prescribed by \(\mathcal{L}\).

\begin{lemma}\label{lem:v26-toric-arc-avoidance}
For any finite collection of nonzero elements of the completed local ring at \(x\) and any sufficiently large prescribed \(M_0\), general choices of these constants and units give a formal arc on which all those elements remain nonzero. The boundary value is \(b(0) = b(x)\), and the units equal one modulo \(t^{M_0}\).

\end{lemma}

\begin{proof}

At \(x\), split torus coordinates into boundary coordinates \(b\) and normal monomials \(X^m\), and write \(b_0 = b(x)\). A nonzero element of the completed toric local ring expands as \(\sum_m h_m(b)X^m\), with \(\mathcal{L}(m) > 0\) for \(m \ne 0\). Among its nonzero terms minimize \(\mathcal{L}(m)+M_0\operatorname{ord}_{b_0}h_m\). There are finitely many minimizers. Their leading terms after substitution are distinct normal characters in the free normal torus constants, multiplied by nonzero polynomials in the boundary perturbations \(v_\alpha\). Their sum is nonzero for general choices. This argument applies simultaneously to a finite collection of nonzero elements.
\end{proof}

Choose a strictly positive \(j\)-invariant integral form \(w\) on \(\mathcal{P}\setminus\{0\}\) and a signed coefficient character \(\chi\). To vary the arc while keeping its central point, take coordinates \(m_\alpha(\bar{\beta})\) of the image of \(\beta\) in a basis of the free lattice \(\mathcal{P}^{\mathrm{gp}}/(1-j)\mathcal{P}^{\mathrm{gp}}\) extending a basis of the saturated boundary face lattice. For constants \(v_\alpha\), set \(U_\beta(t) = \prod_\alpha(1+v_\alpha t^{M_0})^{m_\alpha(\bar{\beta})}\). These units are multiplicative in \(\beta\), invariant under \(j\), and equal to one modulo \(t^{M_0}\).

Introduce an auxiliary parameter \(a\). We specialize the cusp family with parameter \(t\) and the Gross--Siebert family with parameters \(u,T\), and compare them by setting \(t = uT\). The homomorphisms on coefficient rings send a monomial \(z^\beta\) to
\[
 z_{\mathcal{L}}^\beta = \chi(\beta)a^{w(\beta)}t^{\mathcal{L}\cdot\beta}U_\beta(t),
 z_G^\beta = \chi(\beta)a^{w(\beta)}
                   u^{\mathcal{F}\cdot\beta}T^{\mathcal{L}\cdot\beta}U_\beta(uT).
\]
Both specializations respect the signed involution. We first compare them formally at \(a = 0\), then fix a sufficiently small general \(a \ne 0\). Since \(w\) is strictly positive, the boundary coefficients of \(\chi a^w\) lie in \(U_{\mathcal{J}}\) for such \(a\).

Let \(x(a)\) be the point of \(\mathcal{O}_\partial\) determined by this character. By Lemma~\ref{lem:v26-boundary-characters}, choose a reflection-fixed translation \(\tau = (\tau_i)_i\) with \(\tau x(a) = x\). The isomorphism of Lemma~\ref{lem:v26-boundary-transport} acts on the central charts by \(X_j \mapsto \tau_j X_j\), so \(\tau^*\Theta_j(x) = \tau_j\Theta_j(x(a))\). Compose this isomorphism with the prescribed identification at \(x\) to mark the central fiber at \(x(a)\). Throughout the ray calculation the prescribed Fourier functions are \(\Theta_j(x(a))\), which correspond under this marking to \(\tau_j^{-1}\Theta_j(x)\). With this choice a smoothing arc through \(x(a)\) determines \(C_k\) by Lemma~\ref{lem:v26-source-component}. Translations matching only the ordered coefficients differ by their stabilizer, which acts on components through \(\mathcal{D}_X\).

Put \(b_E = \chi(E)a^{w(E)}\) and \(a_i = \chi(D_i)a^{w(D_i)}\). We may vary \(\chi\) in the connected kernel of boundary restriction. For two centers \(E_1,E_2\) on one nonaxial ray, \((1+j)(E_1-E_2)\) is perpendicular to all boundary classes. Intersection with it gives a cocharacter of this kernel, with values \(-1,1\) on \(E_1,E_2\). General character constants therefore make the finitely many \(b_E\) on each ray pairwise distinct, without changing the boundary coefficients.

Choose \(M_0\) larger than the orders to be retained in both specializations. At \(x(a)\), apply Lemma~\ref{lem:v26-toric-arc-avoidance} to the nonzero pullbacks used in Lemma~\ref{lem:v26-analytic-realization} to detect smoothness and exclude the other components. Take general values of the normal torus constants and the \(v_\alpha\) satisfying the distinctness conditions above. This gives a formal smoothing arc on \(C_k\) with \(b(0) = b(x(a))\). With these constants fixed, the first specialization agrees modulo \(t^{M_0}\) with the one obtained by setting \(U_\beta = 1\). The same holds for the second specialization modulo \(u^{M_0}\) on bounded \(T\)-discs. Moreover, the identity \(z_{\mathcal{L}}^\beta|_{t = uT} = u^{(\mathcal{L}-\mathcal{F})\cdot\beta}z_G^\beta\) holds exactly as an identity of Laurent series in \(u\).

Let \(x_j\) and \(y_j\) denote the primitive-ray theta generators of the cusp and Gross--Siebert families, respectively. We distinguish them from the local ray coordinates \(X_j\). Reflection carries the broken lines for ray \(j\) to those for ray \(-j\) by invariance of the scattering diagram~\cite[Section~3.1]{Simonetti}. The sign is the value of the boundary torus character of the primitive ray at the sign tuple \((s_i)_i\)~\cite[Theorem~5.2 and the proof of Theorem~7.7]{GHKmirror}. Thus the signed involution sends \(x_j\) to \(s_jx_{-j}\) and \(y_j\) to \(s_jy_{-j}\).

Recall that \(G \subset \mathbb{C}[\mathcal{P}]\) is generated by the monomials \(z^\beta\) with \(\mathcal{F}\cdot\beta > 0\), namely those off the exceptional face. We use \(K\) for the order of truncation in \(u\) and \(N\) for the total order of a jet in \((t,x_1,\ldots,x_n)\).

\begin{lemma}\label{lem:v26-weighted-family-comparison}

For each positive integer \(K\), every defining relation of the specialized cusp family vanishes modulo \(u^K\) after substitution into the specialized Gross--Siebert family by
\[
              t = uT, x_j = u^{c_j}y_j .
\]

\end{lemma}

\begin{proof}
Fix \(K\). On the cusp side, work modulo \(t^K\) along the vertex section over a disc \(\Delta_a\) about zero. The family and its theta functions are analytic on a common neighborhood independent of \(K\)~\cite[Theorem~7.7 and Propositions~7.10--7.11]{GHKmirror}. At \(a = t = 0\) the primitive theta functions are the coordinates of \(V_n\). Thus, after shrinking \(\Delta_a\), they give a relative closed embedding near the section for \(t = 0\). The same coordinates give a relative closed embedding modulo \(t^K\), since surjectivity on local rings lifts successively through the powers of \(t\). Let \(\mathcal{I}_K\) be its coherent defining ideal in the coordinates \(t,x_1,\ldots,x_n\) over \(\Delta_a\), with \(t^K = 0\).

On the Gross--Siebert side, \(G^K\) maps into \((u^K)\) since each monomial in \(G\) has positive integral \(\mathcal{F}\)-degree. At \(u = 0\) the bending parameters \(z^{D_i}\) vanish, even when the \(z^E\) do not. The family is then \(V_n\times\mathbb{A}^1_T\) for every \(a\), with theta generators the vertex monomials~\cite[Theorem~2.28 and the discussion preceding Proposition~4.3]{GHKmirror}. In the \(i\)-th ray chart the consecutive coordinates are \(\xi,X_i,\eta\) and all others vanish. Since the substitution sends \((t,x_1,\ldots,x_n)\) into \((u)\), it defines a map to the ambient space of the cusp family modulo \(t^K\) from the Gross--Siebert family modulo \(u^K\). Let \(\mathcal{B}_K\) be the ideal generated by the pullback of \(\mathcal{I}_K\).

Work modulo \(a^\ell\) for any \(\ell > 0\). Before imposing \(t^K = 0\) or \(u^K = 0\), restrict to the open set where the factors \(1+v_\alpha(uT)^{M_0}\) are units. Since \(w\) is strictly positive, the two coefficient maps factor through the same finite thickening of the toric vertex~\cite[Theorems~0.2, 2.28 and~7.7]{GHKmirror}. The primitive theta functions generate the coordinate algebra over this thickening, since they generate it on \(V_n\) and the ideal of the base vertex is nilpotent. Consider their polynomial relations. After inverting \(u\), the boundary torus acts by the cocharacter \((c_j)_j\). It multiplies \(y_j\) by \(u^{c_j}\) and \(z_G^\beta\) by \(u^{(\mathcal{L}-\mathcal{F})\cdot\beta}\)~\cite[Definition~5.1 and Theorem~5.2]{GHKmirror}. Thus the substituted relations vanish after inverting \(u\). Flatness over the parameter space modulo \(a^\ell\) makes \(u\) a nonzerodivisor, so they vanish before localization at \(u\).

Now reduce modulo \(u^K\). The identification near the vertex in \cite[Theorem~7.7]{GHKmirror} preserves the theta functions. Hence the polynomial relations, pulled back to \(a^\ell = t^K = 0\), generate the image of \(\mathcal{I}_K\) there as an analytic ideal. Their analytic multiples may be substituted since \((t,x_1,\ldots,x_n)^K\) maps to zero. Thus \(\mathcal{B}_K\) vanishes modulo every \(a^\ell\), and hence near \(a = 0\) by Krull intersection. By flatness each graded piece of the filtration by powers of \(u\) is \(\mathcal{O}_{V_n\times\mathbb{A}^1_T\times\Delta_a}\). Every irreducible component of this reduced product meets \(a = 0\). Applying the identity theorem on each component successively in these graded pieces gives vanishing throughout \(\Delta_a\).

Finally, restrict a local presentation of the cusp family modulo \(t^K\) to the chosen \(a \ne 0\) and complete at \((t,x_1,\ldots,x_n)\). By right exactness of restriction and exactness of completion, the specialized generators of \(\mathcal{I}_K\) generate the completed defining ideal modulo \(t^K\). Since \(t^K\) maps to zero modulo \(u^K\), the assertion follows for every formal relation. The same disc \(\Delta_a\) works for all \(K\).
\end{proof}

Give \(t,x_1,\ldots,x_n\) weights \(1,c_1,\ldots,c_n\), respectively. Let \(I_V\) be the ideal generated by \(x_jx_l\) for distinct nonadjacent indices \(j,l\); it defines the cycle \(V_n\) of coordinate planes. At the chosen value of \(a\), let \(J_{\mathcal{L}} \subset \mathbb{C}[[t,x_1,\ldots,x_n]]\) denote the completed defining ideal of the specialized cusp family.

We also fix the lattice used to describe the central Fourier functions. Let \(M\) be the rank-two cocharacter lattice of the fan obtained by developing the dual cycle \(D\) on its universal cover. Its primitive rays \((v_j)_{j \in \mathbb{Z}}\) satisfy
\[
v_{j-1}+v_{j+1} = d_jv_j, Av_j = v_{j+n}.
\]
Here \(A\) is the period action, \(n = 2q\), and \(d_j,c_j,f_j\) are extended periodically. We write \(\mathcal{C}_D\) for the interior of the cone developed by these rays. On the central mirror torus, \(M\) is the character lattice and \(M^\vee\) is the lattice of circle subgroups (see Gross, Hacking and Keel~\cite[Example~1.10, Section~7.1, and proof of Theorem~7.5(1)]{GHKmirror}). This fan is that of the dual cycle, rather than the resolution fan of \(X^\#\).

In the \(i\)-th chart of the weighted blowup, use the cyclic cover
\[
t = uT, x_j = u^{c_j}y_j, y_i = 1.
\]
Its group is \(\mu_{c_i}\), acting by \((u,T,y_j) \mapsto (\zeta u,\zeta^{-1}T,\zeta^{-c_j}y_j)\). The strict-transform ideal on this cover is obtained by substituting in the defining ideal and saturating by powers of \(u\). We then complete in \((u)\) only. More precisely, localize \(\mathbb{C}[T,y_j \mid j \ne i]\) at functions invertible along the chosen central locus, and call the resulting coefficient ring \(A_i\). The completed ambient ring is \(A_i[[u]]\). For an analytic neighborhood \(W\) of that locus in the \((T,y_j)\) coordinates, use the sheaf \(\mathcal{O}_W[[u]]\). Neither completion completes in \(T\).

\begin{lemma}\label{lem:v26-ray-initial-ideal}

One has \(\operatorname{in}J_{\mathcal{L}} = I_V\mathbb{C}[t,x]\). On the cyclic chart cover above, the substitution induces an isomorphism, fixing \(u,T\), between the \(u\)-adically completed strict-transform chart and the \(u\)-adically completed Gross--Siebert chart cut out by \(y_i = 1\).

\end{lemma}

\begin{proof}

Every lowest weight form of a relation in \(J_{\mathcal{L}}\) belongs to \(I_V\mathbb{C}[t,x]\). To see this, apply the substitution of Lemma~\ref{lem:v26-weighted-family-comparison}, divide by the smallest \(u\)-power, and reduce modulo \(u\). The family in the \(y\) coordinates is then \(V_n\times\mathbb{A}^1_T\).

We first compute the central initial ideal in Fourier coordinates. Let \(\psi\) be the function on \(\mathcal{C}_D\) that takes the value \(c_j\) at \(v_j\) and is linear on each cone of the developed fan. The inequalities \(d_jc_j > c_{j-1}+c_{j+1}\) give strict concavity across every ray. On the boundary coefficient torus the wall functions specialize to one, and the primitive theta functions are Fourier orbit sums up to nonzero torus scalars (see Gross, Hacking and Keel~\cite[Section~7]{GHKmirror}). Give the character \(z^m\) weight \(\psi(m)\) and constants weight zero. In a product of primitive orbit sums, a term has weight equal to the sum of the weights of its factors precisely when their exponents lie in a common cone. All other terms have strictly greater weight. By unimodularity, the monomials \(x_j^a x_{j+1}^b\), with monomials on shared rays counted only once, have distinct leading orbits and account for every lattice-point orbit.

We justify the use of Fourier expansions in the completed local ring. Let \(E^\#\) be the reduced exceptional cycle on the minimal resolution of \(X^\#\). Its ideal and the pullback of the maximal ideal have the same radical, so the theorem on formal functions identifies the completed local ring with \(\varprojlim_k H^0(kE^\#,\mathcal{O}_{kE^\#})\). At a node with adjacent resolution rays \(p,p' \in M^\vee\), the two exponents of \(z^m\) are \(p(m),p'(m)\). They determine \(m\) since \(p,p'\) form a basis. For \(m = av_j+bv_{j+1}\) with \(a,b \ge 0\), both exponents are at least \(a+b\), since each resolution ray is positive and integral on the \(v_j\). Thus they tend to infinity with \(\psi(m) = ac_j+bc_{j+1}\). In local coordinates \(s_1,s_2\) at the node, \(kE^\#\) is defined by \((s_1s_2)^k\). Hence terms of sufficiently high weight vanish on each fixed thickening at every node. In particular, every formal series in the generators \(x_j\) has a coefficientwise well-defined Fourier expansion. The completed stalks at the nodes detect sections on \(kE^\#\), since this Cartier divisor has no embedded points and every component contains a node.

There are only finitely many orbits of bounded weight, as one sees on a fundamental domain consisting of finitely many cones. For a function of Fourier weight at least \(h\), successively subtract the linear combination of adjacent monomials matching the terms of least remaining weight. The weights strictly increase, so the resulting series converges in the power series ring and has variable weight at least \(h\). Its image equals the given function by the comparison at the nodes. The reverse inclusion follows from the superadditivity of \(\psi\). Thus the two filtrations agree, the adjacent monomials form a graded basis, and the central initial ideal is \(I_V\).

We claim that \(\operatorname{in}J_{\mathcal{L}} = I_V\mathbb{C}[t,x]\). For every pair of distinct nonadjacent indices \(j,l\), choose a central equation with initial form \(x_jx_l\) and lift it to the total ideal. We proceed by induction on the weight of \(x_jx_l\). Every term of lower weight in the initial form belongs to \(I_V\) and is divisible by \(t\), hence by the initial monomial of a previously lifted relation of strictly smaller weight. Subtract monomial multiples of the earlier equations to remove these terms without changing the central equation. At the target weight, every term other than the specified product also has a factor \(t\) and again can be removed by the earlier equations. This produces a lift with precisely the specified initial monomial and proves the claim.

We next identify the two chart rings. Saturating the transformed ideal by \(u\) gives the strict transform, whose special fiber is \((V_n\cap\{y_i = 1\})\times\mathbb{A}^1_T\) by the initial-ideal equality. Equivalently, one may use the homogenized equations of the deformation to the initial ideal before imposing \(y_i = 1\). The Gross--Siebert family cut out by \(y_i = 1\) is also \(u\)-flat: modulo \(u\), the element \(y_i-1\) is a nonzerodivisor on \(\mathbb{C}[T,y_1,\ldots,y_n]/I_V(y)\), where \(I_V(y)\) denotes \(I_V\) with the variables renamed.

The substitution factors through the strict transform because the target is \(u\)-flat. Modulo \(u\), it is the identity on the common special fiber. A map between separated \(u\)-adically complete, \(u\)-flat rings that is an isomorphism modulo \(u\) is an isomorphism by induction modulo \(u^K\). This proves the assertion over the stated coefficient rings. Localizing in the central coordinates and restricting to bounded analytic \(T\)-domains preserves the conclusion.
\end{proof}

For the next two lemmas, fix a nonaxial ray \(i\) and a compact disc \(\Delta_T\) in the \(T\)-plane. Work on the cyclic chart cover above, near the central double locus over \(\Delta_T\), and compare the strict-transform chart with the Gross--Siebert chart cut out by \(y_i = 1\). After eliminating \(y_j\) for \(j \notin \{i-1,i,i+1\}\), denote the two remaining coordinates by \(\xi,\eta\). Thus the central double locus is \(u = \xi = \eta = 0\), with \(T\) varying in \(\Delta_T\). We first compare reductions modulo \(u^K\), then choose an analytic approximation whose sufficiently high total-order jet in \((t,x)\) preserves the required reduction.

\begin{lemma}\label{lem:finite-embedded-ray-jets}
For every positive integer \(K\), after an ambient change of the two remaining coordinates fixing \(u,T\) and reducing to the identity modulo \(u\), the strict-transform chart has a hypersurface equation modulo \(u^K\) of the form
\[
 \xi\eta = u^{f_i}(P_i(T)+u H_K(u,T,\xi,\eta)),
 P_i(T) = a_i\prod_{E\text{ over }D_i}(1+b_ET^{c_i}).
\]
After the stated elimination, the isomorphism in Lemma~\ref{lem:v26-ray-initial-ideal} between the strict-transform chart and the Gross--Siebert chart cut out by \(y_i = 1\), reduced modulo \(u^K\), is induced by changes of the two ambient coordinates preserving \(u,T\), equal to the identity modulo \(u\), and by multiplication of the equation by a unit. At each finite order, these changes can be chosen with coefficients polynomial in \(T\).
\end{lemma}

\begin{proof}
Use the \(u\)-adic chart isomorphism of Lemma~\ref{lem:v26-ray-initial-ideal} and the Gross--Siebert ray coordinates \(\xi,X_i,\eta\). Since \(y_i \equiv X_i \pmod{u}\), the formal implicit function theorem applied to \(y_i = 1\) gives \(X_i = 1+O(u)\) at every finite order. Write \(f_{\rho_i}\) for the wall function at this ray. We need only its reduction modulo \(G\). Gross, Hacking and Keel~\cite[Lemma~3.15 and Corollary~3.16]{GHKmirror} compute the exceptional factors on the thickenings of the vertex and show that the canonical scattering diagram is defined modulo every power of \(G\). Comparing coefficients of the monomials outside \(G\) therefore gives
\[
 f_{\rho_i} \equiv \prod_{E\text{ over }D_i}(1+z^E X_i^{-1}) \pmod{G}.
\]
Since \(G\) maps into \((u)\), the ray equation gives
\[
 \xi\eta = u^{f_i}\{P_i(T)+O(u)\},
 P_i(T) = a_i\prod_{E\text{ at }i}(1+b_E T^{c_i}).
\]
Indeed, \(\mathcal{F}\cdot E = 0\) and \(\mathcal{L}\cdot E = c_i\), so the factor corresponding to \(E\) is \(1+b_E T^{c_i}U_E(uT)X_i^{-1}\). The bending parameter is \(z_G^{D_i} = a_i u^{f_i}U_{D_i}(uT)\). Since \(U_\beta(uT) = 1+O(u^{M_0})\) and \(X_i = 1+O(u)\), the coefficient of \(u^{f_i}\) is \(P_i(T)\). This computation is valid also at the zeros of \(P_i\), since only \(X_i\) is inverted. The error may depend on \(\xi,\eta\).

Over the whole central double locus above \(\Delta_T\), this calculation modulo \(u^K\) uses regular functions on the ray chart over \(\mathbb{C}[T]\). At each order the wall functions and the algebraic theta lifts are regular on the indicated affine localization. Since \(X_i\) has central value one, its inverse has a finite expansion modulo \(u^K\).

We lift the isomorphism of the two hypersurface quotients modulo \(u^K\) to their ambient coordinate rings. For \(j \notin \{i-1,i,i+1\}\) modulo \(n\), the transformed relation with initial monomial \(x_ix_j\) has central linear part \(y_j\), so these relations eliminate the corresponding variables. The two neighboring coordinates on each side reduce to \(\xi,\eta\). Lift their finite-order expressions across the hypersurface quotient. The resulting ambient coordinate change is the identity modulo \(u\), is invertible modulo \(u^K\), and takes the principal ideals into one another. Their generators therefore differ by a unit. This affine construction gives lifts with coefficients polynomial in \(T\).

\end{proof}

\begin{lemma}\label{lem:analytic-ray-chart}
For the fixed nonaxial ray \(i\) and compact disc \(\Delta_T\), and for each sufficiently large integer \(N\), one can choose an analytic smoothing arc on \(C_k\) and equivariant analytic embedding coordinates \(x_1,\ldots,x_n\) on its cover with all the following properties. On the central cusp at \(x(a)\), each \(x_j\) restricts to \(\Theta_j(x(a))\). Under the identification of the \(N\)-jets with those of the signed formal smoothing, they agree with the primitive-ray theta generators modulo \((t,x_1,\ldots,x_n)^{N+1}\). For this same arc and these coordinates, the strict transform near the central double locus over \(\Delta_T\) has analytic coordinates in which its equation is
\begin{equation}\label{eq:input-ray-chart}
 \xi'\eta' = u^{f_i}(P_i(T)+u h(u,T)),
 P_i(T) = a_i\prod_{E \text{over }D_i}(1+b_ET^{c_i}).
\end{equation}
Here \(h\) is holomorphic and the nonzero \(b_E\) are pairwise distinct.
\end{lemma}

\begin{proof}
Fix the required jet order \(N\) and a truncation order \(K > f_i+2\) for Lemma~\ref{lem:finite-embedded-ray-jets}. Apply Lemma~\ref{lem:v26-analytic-realization} with approximation order large enough to preserve the component, smoothness and the prescribed \(N\)-jet. Take this order greater than \(c_j+c_l+f_i+3\) for every nonadjacent pair \(j,l\), and increase it if necessary to retain the terms modulo \(u^K\) after division by \(u^{c_j+c_l}\).

Embed the analytic semi-universal family using equivariant lifts of \(\tau_j^{-1}\Theta_j(x)\) on the marked cusp. On the central fiber at \(x(a)\) these lifts give exactly the central values \(\Theta_j(x(a))\) of the formal theta generators. Since the formal isomorphism induces the identity on the central local ring, we may subtract lifts of central equations from its ambient representatives to make them the identity modulo \(t\). Truncating the \(t\)-divisible part and averaging equivariantly gives a polynomial coordinate change with the required jet and central restriction.

For each nonadjacent pair \(j,l\), approximate the formal relation with initial monomial \(x_jx_l\) in generators of the semi-universal ideal. The resulting analytic relations have the prescribed jets and form a standard basis for the chosen weights. Indeed, otherwise division by these relations in the completion would give a nonzero relation supported on monomials in \(x\) outside \(I_V\), with coefficients in \(\mathbb{C}[[t]]\). By flatness we could cancel the largest common power of \(t\). The resulting nonzero central relation would have initial form supported outside \(I_V\), contrary to the central initial ideal computed in Lemma~\ref{lem:v26-ray-initial-ideal}.

In the chart \(y_i = 1\), the relations for the pairs \(i,j\) with \(j \notin \{i-1,i,i+1\}\) eliminate the variables \(y_j\). The transformed relation for \(i-1,i+1\) defines a \(u\)-flat hypersurface with central equation \(\xi\eta = 0\). Its local ring surjects onto that of the strict transform, which is also \(u\)-flat and has the same special fiber. The map is thus an isomorphism on completions and hence locally analytically. The finite polynomial changes of Lemma~\ref{lem:finite-embedded-ray-jets} now give
\[
\xi\eta = u^{f_i}(P_i(T)+uH(u,T,\xi,\eta))
\]
with \(H\) holomorphic near the central double locus over \(\Delta_T\).

Apply the holomorphic Morse lemma in \(\xi,\eta\) with parameters \(u,T\). The unique nearby critical point is \(O(u^{f_i})\), so its contribution to the right hand side beyond \(u^{f_i}P_i(T)\) is divisible by \(u^{f_i+1}\). We obtain
\[
\xi'\eta' = u^{f_i}(P_i(T)+u h(u,T)),\quad t = uT.
\]
The implicit function theorem and the convergent square root of a matrix near the identity give these changes on a neighborhood of the disc. They preserve \(u,T\). Deck transformations and reflection transport the description to the corresponding charts.
\end{proof}

\subsection{Thimbles and their boundary framings}\label{sec:thimbles-framings}

To compute the self-intersection of a capped thimble, we must compare the framing given by varying its endpoint in the conic fibration with the framing given by moving the normal disk along \(D_i^\circ\). We first make the calculation assuming that the framings agree and then verify this assumption in the ray charts.

Fix a nonaxial ray \(i\) and an integer \(r \ge 1\). Suppose that a nearby canonical-cover fiber of a smoothing arc on a component \(B\) contains a neighborhood of vanishing circles identified, preserving orientation, with a neighborhood in the complex conic model
\[
       \xi\eta = P(s),
       P(s) = c s^{k_i}\prod_{h = 1}^{r}(s-p_h), c \ne 0,
\]
over a closed disk in \(\mathbb{C}^*\) containing the \(r\) distinct simple zeros in its interior. Here \(s\) is an auxiliary base coordinate; the application below takes \(s = T\).

Suppose a short boundary interval \(J\) of this disk parametrizes a smooth family of pairwise disjoint connecting annuli \(A_s\), \(s \in J\). The annulus \(A_s\) joins the circle \(\{|\xi| = |\eta|\}\) in the fiber over \(s\) to \(\partial B_s\), where the \(B_s\) are parallel normal disks along \(D_i^\circ\) in the fixed cap. The interiors of the annuli avoid the conic piece and the cap. The vector field obtained by varying the conic base point along \(J\) is carried by these annuli to the vector field obtained by varying the base point of the normal disk along \(D_i^\circ\). Require the union of the thimbles, connecting annuli, and cap disks to be disjoint from its reflected copy. These hypotheses concern the fixed ray \(i\); the arc may depend on \(i\).

\begin{lemma}\label{lem:v26-capped-thimbles}

Under these hypotheses the capped thimbles are pairwise disjoint spheres of square \(-1\), disjoint from the whole reflected configuration. They give \(r\) distinct rank-one subgroups counted by \(n_i(B)\), so \(n_i(B) \ge r\).

\end{lemma}

\begin{proof}

Choose disjoint paths in the disk from the \(r\) zeros to distinct points of \(J\), transverse to \(J\) at their endpoints. The vanishing circles sweep out thimble disks. The annuli and the normal disks close them to disjoint spheres \(S_1,\ldots,S_r\). Each meets \(D_i\) once and misses all other boundary components. To compute its square, take \(w = P(s)\) at a simple zero and a path radial there. After a rotation, its thimble in \(\xi\eta = w\) has \(\eta = \overline{\xi}\) for \(w \ge 0\). In the oriented normal coordinate \(\eta-\overline{\xi}\), variation of \(\arg w\) gives \(i\overline{\xi}\) on a small circle, of winding \(-1\). Along the regular path a transverse variation of \(s\) continues this normal field to the variation along \(J\). The annulus framing continues it to the variation of the base point of the cap disk, which extends without a zero over that disk. Thus \(S_h^2 = -1\).

The classes \(u_h = [S_h]+g_*[S_h]\) satisfy \((u_h,u_{h'})_+ = \delta_{hh'}\) by disjointness, including disjointness from the reflected configuration. Using \(g_*[D_j] = -[D_{\sigma(j)}]\) gives \(\lvert(u_h,\tau_j)_+\rvert = \delta_{ij}\). They provide \(r\) distinct lines counted in \eqref{mck:singleton}. Lemma~\ref{lem:v26-filling-count-invariance} gives the same bound throughout \(\mathcal{D}_X B\).
\end{proof}

Now fix \(i\) with \(d_i > k_i\), and use an arc on \(C_k\) and the coordinates supplied by Lemma~\ref{lem:analytic-ray-chart}. The estimates and choices through Lemma~\ref{lem:v26-boundary-framing} are for this fixed ray; different rays may use different arcs on the same component.

\begin{lemma}\label{lem:v26-ray-thimbles}

For sufficiently small nonzero \(t\), the ray chart contains \(d_i-k_i\) pairwise disjoint vanishing thimbles. Their boundary circles extend through disjoint annuli to \(|u| = \epsilon\), with the normal framing given by variation along a transverse interval. The chosen sector maps injectively to the cyclic chart quotient, so distinct thimbles remain distinct and give one thimble for each internal exceptional curve over \(D_i\).

\end{lemma}

\begin{proof}

Fix a compact disc containing all the roots of \(P_i\) in its interior and an integer \(K > f_i+2\). Choose the arc and coordinates of Lemma~\ref{lem:analytic-ray-chart} with \(N\) large enough to give the ray-chart comparison modulo \(u^K\). Away from \(t = 0\) the weighted modification is an isomorphism and the cyclic chart with \(x_i = u^{c_i}\) is its ordinary finite chart cover. For a fixed small \(t \ne 0\), equation~\eqref{eq:input-ray-chart} defines a conic fibration over the \(T\)-annulus, with \(u = t/T\). The holomorphic implicit function theorem gives a unique simple zero of \(P_i(T)+(t/T)h(t/T,T)\) near each root of \(P_i\). The \(c_i\) roots corresponding to one \(b_E\) form one free orbit of \(\mu_{c_i}\), whose action on the base is \(T \mapsto \zeta^{-1}T\).

Choose a sector of angular width \(2\pi/c_i\), with one root for each exceptional center in its interior and no root on its edges. Pass to a slightly narrower open sector containing all these representatives. In a compact part of this sector choose a closed topological disk containing the representatives in its interior and meeting \(\{|T| \le \delta\}\) in a short boundary interval \(J\) on \(|T| = \delta\), where \(\delta > 0\) is below all root radii. Choose disjoint smooth cuts in the disk from the representatives to distinct interior points of \(J\), transverse to \(J\) there. On this disk write the right side of \eqref{eq:input-ray-chart} as \(Q_t(T)\) and its simple zeros as \(p_h\). Since the disk excludes zero, \(Q_t(T)/(T^{k_i}\prod_h(T-p_h))\) is a holomorphic unit. Dividing both conic coordinates by a square root of this unit gives the conic model preceding Lemma~\ref{lem:v26-capped-thimbles}, with \(s = T\). This preserves the circles \(\{|\xi| = |\eta|\}\) and their variation along the interval. Sweeping out these circles gives disjoint thimbles with the stated normal framing. The sector maps injectively into the chart quotient, so no two of the chosen thimbles are identified.

Continue this interval radially to \(|T| = |t|/\epsilon\), where \(|u| = \epsilon\). Take first \(\delta\) and then \(\epsilon\) small enough that \(P_i(T)+uh(u,T)\) is nonzero throughout the product of these two discs. Sweeping the circles along the radial segments gives one smooth family of pairwise disjoint annuli over \(J\). Use the annuli at the cut endpoints and restrict the family to disjoint subintervals about those endpoints for the normal variations. At the outer end \(t \to 0\) reaches the smooth part of the strict central transform, where \(T = 0\) and \(u \ne 0\).
\end{proof}

Return to the lattice \(M\) and developed rays \(v_j\) introduced before Lemma~\ref{lem:v26-ray-initial-ideal}. At \(T = 0\), the wall functions specialize to one. Choose parameters on the torus with character lattice \(M\) in which the central ray monomials are \(Z_j = \lambda_j z^{v_j}\), with periodic \(\lambda_j\). The equations \(\lambda_{j-1}\lambda_{j+1} = a_j\lambda_j^{d_j}\) can be solved by the isogeny with exponent matrix \(-Q\), and two consecutive rays form a basis. This change of torus parameters expresses the same central functions \(Z_j\).

Put \(\widehat{X} = Z_i/u^{c_i}\), \(\xi = Z_{i-1}/u^{c_{i-1}}\), and \(\eta = Z_{i+1}/u^{c_{i+1}}\). Then \(\xi\eta = a_i u^{f_i}\widehat{X}^{d_i}\). Fix \(|u| = \epsilon\). On the model circle, take \(\widehat{X} = 1\) and \(|\xi| = |\eta| = |a_i|^{1/2}\epsilon^{f_i/2}\). The two angular variables are \(\theta = \arg u\) and \(\varphi = \arg\xi\); the equation determines the argument of \(\eta\). All estimates below are uniform for \(\widehat{X}\) in a fixed neighborhood of one and \(|\xi|/\epsilon^{f_i/2}\) in a fixed compact subinterval of \((0,\infty)\).

The negative logarithmic modulus is the functional \(m \mapsto -\log|z^m|\). On the model circle its leading direction is the linear form \(\ell\) determined by \(\ell(v_i) = c_i\) and \(\ell(v_{i\pm1}) = c_{i\pm1}+f_i/2\). Set \(\delta_j = \ell(v_j)-c_j\) and \(h_j = |\det(v_i,v_j)|\).

\begin{lemma}\label{lem:uniform-fourier-estimates}
On this range of \(\widehat{X}\) and the rescaled radius, the sum of the rescaled Fourier terms \(u^{-c_r}Z_j\) with \(j \equiv r \bmod n\) and \(\delta_j \ge K\), together with its first derivatives in \(\theta,\varphi\), is \(O(\epsilon^K)\) for every fixed positive integer \(K\), uniformly in both angles. For \(r \in \{i-1,i,i+1\}\), the sum over all translates other than \(r\) is \(O(\epsilon)\) relative to the leading monomial, also after either angular differentiation. In particular, \(y_i = 1\) can be solved for \(\widehat{X} = 1+O(\epsilon)\) with the same derivative control.
\end{lemma}

\begin{proof}

In either direction from \(i\) the ray recurrence gives
\[
 \delta_{j\pm1} = d_j\delta_j-\delta_{j\mp1}+f_j .
\]
Since \(d_j \ge 2\) and \(f_j \ge 1\), the gaps increase outwards from \(0,f_i/2\), with successive differences increasing by at least one. Moreover \(h_j\) satisfies the homogeneous recurrence on either side with initial values \(0,1\). Thus \(\delta_j \ge (f_i/2)h_j\), and \(\|v_j\| = O(1+\delta_j)\), since \(\ell\) and \(\det(v_i,\cdot)\) are independent. In particular, \(\ell(v_j) \ge b\|v_j\|\) for some \(b > 0\). The same bound holds on the closed developed cone by positive linear combination on each sector and passage to its boundary. Since the negative logarithmic modulus on the model circle is \((-\log\epsilon)\ell+O(1)\), the circles lie, for sufficiently small \(\epsilon\), in a region of normal convergence of the central Fourier series. There the prescribed central coordinate of ray \(r\) is the period sum \(\sum_{j \equiv r \bmod n} Z_j\) (see Gross, Hacking and Keel~\cite[proofs of Theorems~7.5 and~7.7]{GHKmirror}).

For \(\widehat{X}\) near one and \(|\xi|/\epsilon^{f_i/2}\) in a compact subinterval of \((0,\infty)\), the logarithmic modulus changes by a bounded amount. Each rescaled summand \(u^{-c_r}Z_j\) and its first logarithmic derivatives are consequently bounded by
\[
 (1+\|v_j\|)C^{1+\|v_j\|}\epsilon^{\delta_j}.
\]
The growth of the gaps gives \(O(\epsilon^K)\) for the sum over \(\delta_j \ge K\), uniformly in both angles. In the orbits of \(i,i-1,i+1\) all translates other than the indicated rays lie at distance at least \(n-1\) from \(i\). Their sums are therefore \(O(\epsilon)\) relative to the respective leading monomials, also after angular differentiation. In particular \(y_i = 1\) can be solved for \(\widehat{X} = 1+O(\epsilon)\) with the same derivative control.

\end{proof}

\begin{lemma}\label{lem:v26-fourier-circle-comparison}

At \(T = 0\), the circles and their transverse intervals in Lemma~\ref{lem:v26-ray-thimbles} are isotopic, with their normal framings, to those described by the central torus monomials. For each fixed \(K\), the Fourier terms omitted at order \(u^K\) and their first angular derivatives are \(O(\epsilon^K)\).

\end{lemma}

\begin{proof}

We first compare truncation in \(u\) with the tails estimated in Lemma~\ref{lem:uniform-fourier-estimates}. On either side of \(i\), the rescaled summand is a constant times \(u^{m_j}\widehat{X}^{p_j}\xi^{h_j}\) or \(u^{m_j}\widehat{X}^{p_j}\eta^{h_j}\), where \(p_j \in \mathbb{Z}\) and \(m_j = \delta_j-h_jf_i/2\). The integers \(m_j\) satisfy the same inhomogeneous recurrence with initial values \(0,0\), hence tend to infinity in both directions. Modulo \(u^K\), these are precisely the finite theta expansions used in Lemma~\ref{lem:analytic-ray-chart} after the wall functions are specialized to one. Every omitted term has \(m_j \ge K\), hence \(\delta_j \ge K\), and Lemma~\ref{lem:uniform-fourier-estimates} gives the claimed estimates, including first angular derivatives.

The ambient approximation in Lemma~\ref{lem:analytic-ray-chart} restricts to the identity modulo \(t\). For fixed \(K\), the inverse coordinate changes through this order are regular at the chart node. Evaluating them recovers \(\xi,\eta\) to \(O(\epsilon^K)\) in value and first angular derivatives. The coordinate change obtained from the holomorphic Morse lemma in that proof translates the critical point by \(O(u^{f_i})\) and, after translation, has differential \(I+O(u)\) on a smaller polydisc.

Take \(K > f_i+2\). Dividing the errors by the circle radius \(|a_i|^{1/2}\epsilon^{f_i/2}\) gives a \(C^1\)-small change in logarithmic coordinates, hence an isotopy of the circles together with their transverse interval. The circle runs once around \(\ker v_i \subset M^\vee\), since \(v_i,v_{i-1}\) form a lattice basis. Along the interval, \(\arg u = \arg t-\arg T\), so the derivative of \(\arg Z_i = c_i\arg u+\arg \widehat{X}\) with respect to \(\arg T\) is \(-c_i+O(\epsilon)\). This identifies the interval framing throughout the isotopy.
\end{proof}

We continue with the lattice \(M\), rays \(v_j\), torus monomials \(Z_j\), and logarithmic form \(\ell\). Choose the integral area form \(\omega\) so that the induced lattice isomorphism
\[
\omega^\flat:M \to M^\vee, \omega^\flat(w)(m) = \omega(m,w),
\]
sends the adjacent cusp cone onto the polar of the cap cone after real extension (see Gross, Hacking and Keel~\cite[Remark~7.2]{GHKmirror}). We use the same notation for its real and complex extensions. Let \(R\) be the reflection of the cap fan; \(A\) remains the period action.

Let \(\Phi\) denote the prescribed equivariant identification from the central cusp described by the signed Fourier coordinates to the affine cusp model of Lemma~\ref{lem:free-antiholomorphic-dual-plumbing}. Use the same indexed cusp rays in the two models, the sheet respecting the ordered half, and the lift of the reflection fixing the chosen axial endpoint. The area identification identifies their lattice of real translations with \(M\), and hence with the lattice \(N\) in that lemma. The rays \(v_j\) describe the dual boundary \(D\); below, \(u_j\) will denote the rays of the resolution of the central cusp.

\begin{lemma}\label{lem:boundary-model-compatibility}
Under the lattice identification induced by \(\omega^\flat\), a real torus translation intertwines the affine deck actions of these two boundary models. After removing this translation, \(\Phi\) induces an equivariant isotopy of sufficiently small embedded links with their framed curves. This isotopy can be realized in the collar relative to its opposite end, so the real torus coordinate of Lemma~\ref{lem:free-antiholomorphic-dual-plumbing} may be used at both ends.
\end{lemma}

\begin{proof}

The identities \(\omega^\flat A = A^{-\mathrm{t}}\omega^\flat\) and \(\omega^\flat(-R) = R^{-\mathrm{t}}\omega^\flat\) identify the lattices on the quotient and on its reflected half.

First identify the affine action in the Fourier model. The signed action in the ray charts sends \(Z_j\) to \(s_j Z_{-j}\) (see Simonetti~\cite[Section~3.1]{Simonetti}), where \(s_j = -1\) at the two axial indices and \(s_j = 1\) elsewhere. Thus the multiplier on \(z^{v_j}\) is \(a'_j = s_j\lambda_{-j}/\lambda_j\). The signed coefficient relations give \(a'_{j-1}a'_{j+1} = (a'_j)^{d_j}\). Two consecutive rays form a basis of \(M\), so these values define a character of \(M\). Periodicity makes it a character of the finite group \(M/(A-1)M\). In additive coordinates the involution is therefore \(\zeta \mapsto R^{-\mathrm{t}}\zeta+\delta\), with \(\delta \in M^\vee_{\mathbb{R}}/M^\vee\). The complex extension of \((\omega^\flat)^{-1}\) identifies the real torus coordinates and the cones. On the cusp tube the action becomes \(z \mapsto \Gamma z+\tau_F\), where \(\Gamma = -R\) and \(\tau_F = (\omega^\flat)^{-1}\delta\).

Next compare the translation part with that of the fixed affine model. The two actions have the same linear part \(\Gamma\). Lift \(\Phi\) to the resolutions. On each component of the exceptional cycle, this lift fixes the two labeled intersection points with neighboring components. Write \(b_j\) for its scalar in the component coordinate with character \(\det(u_j,\cdot)\). For successive cusp rays with \(u_{j-1}+u_{j+1} = e_j u_j\), the normal coordinate transition at a node gives \(b_{j-1}b_{j+1} = b_j^{e_j}\). The characters of two adjacent components form a lattice basis, so these scalars determine a torus translation \(\tau_0\) with the same restrictions on the entire cycle. Periodicity makes \(\tau_0\) translation by a torsion point of the real torus \(M_{\mathbb{R}}/M\), identified with \(N_{\mathbb{R}}/N\) above. Its two composites with the respective deck actions agree on the cycle, because \(\Phi\) and \(\tau_0\) agree there. Their discrepancy is a translation trivial on two adjacent component characters, hence the identity. Thus \(\tau_0\) intertwines the two affine actions. Since it is real, it also intertwines the extensions \(z \mapsto \Gamma\overline{z}+\tau\) on the cap.

Finally remove the translation and set \(h = \tau_0^{-1}\circ\Phi\). This map commutes with the deck action and fixes the exceptional cycle \(E_{\mathrm{cusp}}\) pointwise. Its multiplier on \(\mathcal{I}_{E_{\mathrm{cusp}}}/\mathcal{I}_{E_{\mathrm{cusp}}}^2\) is a global unit on \(E_{\mathrm{cusp}}\). At a node it is the product of the two tangent multipliers, hence equals one. For each toric chart coordinate \(\xi\), the ratio \(h^*\xi/\xi\) therefore extends as a unit equal to one on \(E_{\mathrm{cusp}}\). At a node, this follows on each branch from the tangential identity and the multiplier on the product of the two coordinates.

Write \(h^*\xi/\xi = \exp(u_\xi)\), with \(u_\xi|_{E_{\mathrm{cusp}}} = 0\). The maps \(\xi \mapsto \xi\exp(su_\xi)\), for \(0 \le s \le 1\), agree under the monomial chart changes and commute with the deck action. They are locally invertible along \(E_{\mathrm{cusp}}\) and fix it pointwise, so they give an equivariant local isotopy on a smaller neighborhood. On a sufficiently small link, this is an isotopy of embedded links with their framed curves. Equivariant isotopy extension in the collar, relative to its opposite end, realizes the prescribed identification on that link. We may therefore use the real coordinate \(x\) of Lemma~\ref{lem:free-antiholomorphic-dual-plumbing} at both collar ends. The translation \(\tau_0\) adds only constant phases.

\end{proof}

For the collar transport, let \(\mathcal{P}_c\) be the closed convex hull of the points \(v_j/c_j\) in \(M_{\mathbb{R}}\). We take the normal cone at \(v_i/c_i\) with the minimum convention:
\[
\mathcal{N}_i = \{\alpha \in M_{\mathbb{R}}^\vee : \alpha(v_j/c_j) \ge \alpha(v_i/c_i)\text{ for every }j\}.
\]
Thus the strict inequalities \(\delta_j > 0\) for \(j \ne i\) place \(\ell\) in the interior of \(\mathcal{N}_i\). The strict concavity used in Lemma~\ref{lem:v26-ray-initial-ideal} orders these cones by the lifted boundary index.

Use the lifted base coordinate \(r(y) = \tfrac{1}{2}\log|y_1/y_2|\) of Lemma~\ref{lem:free-antiholomorphic-dual-plumbing} on both adjacent cones. The Fourier circle has limiting base level \(r((\omega^\flat)^{-1}\ell)\). On the cap side, the level associated with \(D_i\) is represented by the ray \(v_i\); choose there the torus in the boundary of a toric normal-disk neighborhood along \(D_i^\circ\). Let \(r_0,r_q\) be the consecutive fixed levels of the lifted reflections at the two axial endpoints. The open interval between them represents the chosen half of the boundary torus bundle. The product collar of Theorem~\ref{thm:free-smooth-extension} uses this same base coordinate at its two ends.

\begin{lemma}\label{lem:v26-boundary-framing}

The annuli of Lemma~\ref{lem:v26-ray-thimbles} extend to meridians of \(D_i\) under the prescribed central and boundary identifications. Their framing is that of parallel normal disks, and they remain disjoint from their reflected configuration. Consequently \(n_i(C_k) \ge d_i-k_i\).

\end{lemma}

\begin{proof}

On the thimbles and annuli of Lemma~\ref{lem:v26-ray-thimbles}, including their transverse variations, we have \(|\xi'| = |\eta'| = O(|u|^{f_i/2})\) by \eqref{eq:input-ray-chart}. Since \(T\) stays in a compact disc, the inverse coordinate changes and the elimination in Lemma~\ref{lem:analytic-ray-chart} give \(y_j = o(1)\) for \(j \ne i\) as \(u \to 0\). Thus, for small \(\epsilon\), the maximum
\[
 \rho = \max_j |x_j|^{1/c_j} = |u| \le \epsilon
\]
is attained only at \(i\). Reflection preserves \(\rho\) and takes \(i\) to \(-i \ne i\) modulo \(n\). This separates the two configurations up to and including their end circles.

We next extend the circles and their transverse intervals outwards from \(\rho = \epsilon\). Work first at \(T = 0\) in the Fourier coordinates and put \(R_\epsilon = -\log\epsilon\). At the ends of the annuli the logarithmic modulus \(\alpha(m) = -\log|z^m|\) satisfies \(\alpha = R_\epsilon\ell+O(1)\) by Lemmas~\ref{lem:uniform-fourier-estimates} and~\ref{lem:v26-fourier-circle-comparison}. Keeping the phases fixed, replace \(\alpha\) by \(s\alpha\), decreasing \(s\) from one until we reach a fixed tube boundary sufficiently close to the cusp. Throughout this passage \(sR_\epsilon\) is large. Factoring the leading monomial \(Z_i\) out of the Fourier sum for \(x_i\), we obtain, for some \(b > 0\),
\[
 \frac{\partial}{\partial s}\log|x_i| = -\alpha(v_i)+O(R_\epsilon e^{-b sR_\epsilon}) < 0.
\]
Indeed, differentiation of a relative term introduces only the factor \(-\alpha(v_j-v_i)\), of order \(O(R_\epsilon(1+\|v_j\|))\), so the gap estimate in the proof of Lemma~\ref{lem:uniform-fourier-estimates} applies with \(sR_\epsilon\) in place of \(R_\epsilon\). Since \(\alpha(v_i) = R_\epsilon c_i+O(1)\), the radial paths cross the initial cut transversely and remain in \(\rho > \epsilon\) thereafter. They preserve the level \(r\).

By Lemma~\ref{lem:boundary-model-compatibility}, use the same real torus coordinate \(x\) at both ends of the collar. At an axial ray, symmetry of the neighboring rays makes the corresponding logarithmic form fixed by the lifted reflection. Under \((\omega^\flat)^{-1}\), its direction therefore has the same fixed \(r\)-level as that axial cap ray. The order of the cones \(\mathcal{N}_j\) consequently puts both \(r((\omega^\flat)^{-1}\ell)\) and the cap level for \(D_i\) in the open interval between \(r_0\) and \(r_q\). For small \(\epsilon\), the circle and its transverse interval remain in this half. Move between the two levels inside that interval in the product collar, keeping \(x\) fixed.

A cap loop \(w \in M\) has winding \(\omega^\flat(w)(v_i) = \omega(v_i,w)\) in \(Z_i\). Since \(v_i\) is primitive, \(\ker(\omega(v_i,\cdot)) = \mathbb{Z}v_i\). The framed isotopy of Lemma~\ref{lem:v26-fourier-circle-comparison} therefore identifies the model circle with an orbit of this primitive subgroup. Transport with \(x\) fixed preserves the subgroup. In the toric chart at \(D_i^\circ\), its orbit turns the normal coordinate once and fixes the tangential character \(\omega(v_i,\cdot)\). Along the transverse interval, the argument of this character varies at rate \(-c_i+O(\epsilon)\) with respect to \(\arg T\), again by Lemma~\ref{lem:v26-fourier-circle-comparison}. After shortening the interval, this variation moves the disk base points through distinct points of \(D_i^\circ\) and extends over the parallel normal disks. It thus identifies the meridians with the required normal framing.

For fixed small \(\epsilon\), the end circles with their transverse intervals vary smoothly up to \(t = 0\) along each fixed argument of \(t\), by \(T = t/u\) on \(|u| = \epsilon\). Near these circles \(\rho = |x_i|^{1/c_i}\) is smooth. We may therefore choose the smooth transport on the compact exterior to carry the intervals of circles in the cut \(\rho = \epsilon\), by isotopy extension in the cut. Transversality at the cut and compactness away from it keep the extension outside the inner configuration. The two exterior extensions lie in opposite open halves of the collar and end on distinct boundary components. Reflecting the transport on the chosen half gives disjoint configurations with the prescribed framings. Lemma~\ref{lem:v26-capped-thimbles} now makes each capped thimble a sphere of square \(-1\), giving a distinct rank-one subgroup counted by \(n_i(C_k)\). Hence \(n_i(C_k) \ge d_i-k_i\).
\end{proof}

These constructions give the required inequalities for every nonaxial ray. The following observation turns them into equality of the two admissible chains.

\begin{lemma}\label{lem:v26-comparable-chains}
Let \(k\) and \(l\) be admissible ordered chains. If \(l_i \le k_i\) for every \(1 \le i < q\), then \(k = l\).
\end{lemma}
\begin{proof}
For an admissible chain \(c\), let \(Q(c)\) have diagonal \(c_i\), adjacent entries \(-1\), and zero elsewhere. By Lemma~\ref{lem:toric-ruling}, the fiber multiplicities give a positive null vector \(w_c\). Therefore
\[
 0 = w_l^{\mathrm{t}}(Q(k)-Q(l))w_k
 = \sum_{i = 1}^{q-1}(k_i-l_i)(w_l)_i(w_k)_i .
\]
Every summand is nonnegative, so \(k = l\).
\end{proof}

\begin{theorem}[Recovery of the prescribed chain]\label{thm:input-recovery}
For every admissible ordered chain \(k\), the construction of Section~\ref{sec:standard-construction} admits a formal smoothing arc. Every component \(C_k\) determined by such an arc satisfies \(\kappa(C_k) = k\). Consequently, every admissible ordered chain occurs as \(\kappa(B)\) for a \(\mathbb{Q}\)-Gorenstein smoothing component \(B\).
\end{theorem}

\begin{proof}
Proposition~\ref{prop:v26-signed-smoothing-existence} proves existence. For every nonaxial ray with \(d_i > k_i\), Lemma~\ref{lem:v26-boundary-framing} gives \(n_i(C_k) \ge d_i-k_i\); for \(d_i = k_i\), the inequality is automatic. The arc used for this calculation may depend on \(i\), since the counts are constant on \(C_k\) by Lemma~\ref{lem:v26-filling-count-invariance}. Put \(l = \kappa(C_k)\). The inequalities give \(l_i = d_i-n_i(C_k) \le k_i\) for every \(i\). Both chains are admissible, so Lemma~\ref{lem:v26-comparable-chains} gives \(l = k\).
\end{proof}

Proposition~\ref{mc:recovery} and Theorem~\ref{thm:input-recovery} prove Theorem~\ref{thm:main-recovery}.

\section{Boundary data and diagonal automorphisms}\label{sec:boundary-diagonal}

Throughout this section, \(q \ge 3\), and we retain the order fixed in Section~\ref{sec:marked-components}. A component means an element of \(\mathscr{B}(X)\). For two components with the same ordered chain, we first use a diagonal automorphism to identify the kernels of their canonical-cover boundary maps. We then compare the filling lattices and their discriminant maps to the resulting common boundary quotient. Proposition~\ref{mck:effective-test} combines these comparisons; Section~\ref{sec:reduced-components} uses it to recover the incidence matrices of picture deformations when the fundamental cycle is reduced. We also give conditions under which a diagonal orbit consists of one component or contains at least two components.

\subsection{Boundary data for a fixed chain}
\label{mck:boundary}

Write \(L\) and \(L^\#\) for the links of \(X\) and \(X^\#\), and fix compatible basepoints. For \(B \in \mathscr{B}(X)\), put \(F = F_B\) and identify \(\partial F\) with \(L\) and \(\partial F^\#\) with \(L^\#\). Consider the kernel
\[
 J_F = \ker(H_1(L^\#;\mathbb{Z}) \to H_1(F^\#;\mathbb{Z})).
\]

Let \(\varpi\colon L^\# \to S^1\) be the torus-bundle projection. The image of the homology of a torus fiber is the torsion subgroup of \(H_1(L^\#;\mathbb{Z})\), and the quotient is \(H_1(S^1;\mathbb{Z})\). To determine \(J_F\), we need the images in \(H_1(F^\#;\mathbb{Z})\) of the fiber classes and of a lift \(z\) of the positive generator of \(H_1(S^1;\mathbb{Z})\).

Choose the toric presentation of Lemma~\ref{lem:v26-toric-blowup-columns}. Let \(N = \mathbb{Z}^2\) be its torus lattice and \(N' \subset N\) the sublattice generated by the primitive vectors of the rays supporting internal blowups. Put \(U = N/N'\). Write \(\operatorname{ab}_{L^\#}\) for abelianization on the index-two subgroup \(\pi_1(L^\#) \subset \pi_1(L)\).

\begin{lemma}\label{lem:v26-cover-fundamental-group}

One has \(\pi_1(F^\#) = H_1(F^\#;\mathbb{Z}) \cong U\), with each divisor meridian represented by its primitive ray. The boundary homomorphism for a fiber with kernel \(J\) is
\begin{equation}\label{mck:peripheral}
 \rho_J:\pi_1(L) \to G_J = \pi_1(L)/\operatorname{ab}_{L^\#}^{-1}(J),
 \quad G_J \simeq \pi_1(F).
\end{equation}

\end{lemma}

\begin{proof}

The map \(\pi_1(L) \to \pi_1(F)\) is onto by the relative handle decomposition of the Stein filling. Deform the compactifying pair, not necessarily equivariantly, to the toric presentation in Lemma~\ref{lem:v26-toric-blowup-columns}. The complement in the initial toric surface is a torus. Corner blowups preserve the complement, and each internal blowup kills the primitive meridian of its supporting divisor by van Kampen. The sublattice \(N'\) has full rank, since a nonzero toric character vanishing on \(N'\) would give a relation among the negative definite boundary classes. Thus \(\pi_1(F^\#) = H_1(F^\#;\mathbb{Z}) = U = N/N'\), with each divisor meridian represented by its primitive ray. Any boundary loop killed in \(F\) belongs to \(\pi_1(L^\#)\). Since the fundamental group of the covering fiber is abelian, this gives the displayed formula for \(\rho_J\).
\end{proof}

Put
\[
 A_L = H_1(L;\mathbb{Z}),\quad K = \ker(A_L \to G_J^{\mathrm{ab}}),\quad I = K^ \perp ,
 \quad M_F = H_2(F;\mathbb{Z})/\operatorname{Tor},
\]

Orthogonality refers to the linking pairing on \(L\).

\begin{lemma}\label{lem:v26-filling-discriminant}

One has \(I \subset K\), and the relative homology sequence and duality induce an isomorphism
\begin{equation}\label{mck:discriminant}
 \beta_F:M_F^*/M_F \rightarrow K/I .
\end{equation}

\end{lemma}

\begin{proof}
By exactness, the image of \(\partial\colon H_2(F,L;\mathbb{Z}) \to A_L\) is \(K\). Since \(H_1(F;\mathbb{Z})\) is finite, Poincar\'e--Lefschetz duality and the universal coefficient theorem identify the torsion subgroup of \(H_2(F,L;\mathbb{Z})\) with \(\operatorname{Hom}(H_1(F;\mathbb{Z}),\mathbb{Q}/\mathbb{Z})\). The linking pairing identifies its image under \(\partial\) with the characters of \(A_L\) that factor through \(H_1(F;\mathbb{Z})\). This image is \(K^\perp = I\), so \(I \subset K\).

Modulo torsion, the map from absolute to relative homology is the intersection homomorphism \(M_F \to M_F^*\). Thus \(\partial\) induces the isomorphism \eqref{mck:discriminant}.
\end{proof}

For fibers with the same kernel \(J\), the groups \(K\) and \(I\) agree. We compare their lattices by isometries whose induced maps on the discriminant groups commute with the maps \(\beta_F\) to this fixed quotient \(K/I\). Write \([M_F,\beta_F]\) for the resulting isometry class.

Identify \(A_L\) with the discriminant group of the resolution lattice and let \(q_{\mathrm{res}}\) be its canonical quadratic function
\[
 q_{\mathrm{res}}([x]) = \tfrac{1}{2}(x^2+K_{\mathrm{res}}\cdot x) \pmod{\mathbb{Z}} ,
\]
where \(K_{\mathrm{res}}\) is the canonical cycle. The polarization of \(q_{\mathrm{res}}\) is \(x\cdot y \bmod \mathbb{Z}\). With the outward boundary orientation on \(L\), the linking pairing is \(-x\cdot y \bmod \mathbb{Z}\), and the corresponding quadratic function on the link is \(-q_{\mathrm{res}}\). For these Milnor fibers, \(c_1(K_F)\) is torsion and \(M_F\) is even. For the quadratic functions associated with smoothings, see Looijenga and Wahl~\cite{LW}.

We verify the two identities below with our choice of signs. Let \(W\) be either the resolution neighborhood or \(F\), with its boundary identified with \(L\) by an orientation-preserving diffeomorphism. The complex structures on the two fillings induce the same \(\mathrm{Spin}^c\) structure on \(L\). Indeed, the resolution is an isomorphism off the exceptional set, and the complex tangencies on the transverse links vary smoothly under the boundary identification of the smoothing.

For \(a \in K\), choose an integral cycle \(A\) representing \(a\) and a rational two-chain \(S\) in \(L\) with \(\partial S = A\). On each side choose an integral relative cycle \(C_W\) with boundary \(A\). This is possible since the resolution plumbing has trivial first homology and \(a \in K\). Put \(w_W = [C_W-S] \in H_2(W;\mathbb{Q})\). Its reduction modulo \(\mathbb{Z}\) is the image of the same class \(-[S \bmod \mathbb{Z}] \in H_2(L;\mathbb{Q}/\mathbb{Z})\) on both sides. By Deloup and Massuyeau~\cite[Lemma~2.6]{DM}, the class
\[
 \frac{1}{2}\left(\langle c_1(TW),w_W\rangle-w_W^2\right) \pmod{\mathbb{Z}}
\]
is independent of the filling. Since \(L\) is a rational homology sphere, \(w_W\) is the unique rational absolute lift of the relative class. On the resolution side this gives \(-q_{\mathrm{res}}(a)\) by adjunction. On the Milnor fiber side let \(x \in M_F^*\) be the image of \([C_F]\) modulo torsion. Since \(c_1(K_F)\) is torsion, the same class is \(-x^2/2\).

For \(a \in I\) we may choose \([C_F]\) torsion by Lemma~\ref{lem:v26-filling-discriminant}, so \(x = 0\). Thus \(q_{\mathrm{res}}\) vanishes on \(I\), and since \(I = K^\perp\), its restriction to \(K\) descends to \(K/I\). For general \(a \in K\), we have \(\beta_F([x]) = a+I\). We therefore obtain the following identities in the lattice convention.
\begin{enumerate}[label=\textup{(LW\arabic*)},ref=LW\arabic*]
\item\label{mck:lw-isotropy} \(q_{\mathrm{res}}|_I = 0\),
\item\label{mck:lw-marking} \(q_{\mathrm{res},I}(\beta_F([x])) = x^2/2 \pmod{\mathbb{Z}}\), where \(q_{\mathrm{res},I}\) is induced by \(q_{\mathrm{res}}\) on \(K/I\).
\end{enumerate}

Let \(V_0 \subset U\) be the cyclic subgroup generated by the axial meridian \((0,1)\), and put \(r = |V_0|\) and \(h = |U/V_0|\). The quotient \(U/V_0\) is cyclic, generated by the image of \((1,0)\). An internal blowup orbit on \(D_0\) or \(D_q\) kills the axial meridian, so in that case \(r = 1\). By Lemmas~\ref{lem:v26-toric-blowup-columns} and~\ref{lem:v26-fan-quiddity}, the nonaxial multiplicities are \(n_i(F)\) and the total number of internal blowup orbits on \(D_0\) and \(D_q\) is \(H-\nu_q(\kappa(B))\).

Transport along the smooth-fiber locus of \(B\) preserves the identification of the boundary, so \(J_F\) and \([M_F,\beta_F]\) depend only on \(B\). We also write \(J_B = J_F\).

\subsection{Comparison under diagonal automorphisms}

\begin{lemma}\label{lem:v26-period-translation}

The action of \(\mathcal{D}_X\) fixes the images of torus-fiber classes and changes the image in \(U\) of the chosen lift \(z\) by precisely the elements of \(V_0\). Every element of \(V_0\) occurs.

\end{lemma}

\begin{proof}

Write \(A\) for the monodromy on \(N\) and \(\Gamma\) for the linear part of the deck action, so \(\Gamma A = A^{-1}\Gamma\). A translation \(t\) fixes the torus-fiber classes and changes the chosen lift \(z\) by the class of \(e = (1-A)t\) in \(T_L = N/(1-A)N = \operatorname{Tor}H_1(L^\#;\mathbb{Z})\). It commutes with the deck action modulo \(N\) precisely when the class of \(e\) is fixed by the reflection \(-\Gamma\) of the dual fan. Indeed \((1-A)\Gamma t = -\Gamma A^{-1}e\), and each such class has a representative \(e \in N\) giving \(t = (1-A)^{-1}e\).

The invariant classes of \(T_L\) are generated by the fixed meridians and sums of exchanged meridians. To see this, present \(T_L\) by the cycle intersection matrix on the permutation lattice of its vertices. The matrix is injective and the first \(C_2\)-cohomology of the permutation lattice vanishes, so invariants lift. The fixed meridians map to the axial generator of \(V_0\) up to sign. A pair of exchanged rays with primitive generators \((x,y)\) and \((-x,y)\) contributes \((0,2y)\). Thus the images of the invariant classes generate \(V_0\). Since the torus maps onto \(U\), changing the image of \(z\) by a nonzero element of \(V_0\) changes \(J\).
\end{proof}

Let \(N_D\) be the dual plumbing used in Theorem~\ref{thm:free-smooth-extension}, and let \(Y_B = F^\#\cup N_D\) be the compactification with its free smooth involution. Its quotient is \(F\cup_L C\), where \(C\) is the quotient of \(N_D\). Put
\[
 P = H_2(F\cup_L C;\mathbb{Z})/\operatorname{Tor},\quad S_F = P\cap (M_F\otimes\mathbb{Q}).
\]

Let \(d_L,d_R \in A_L\) be the differences of the two leaf meridians at the ends of weights \(b_1,b_\ell\), respectively, and put \(D_\partial = \langle d_L,d_R\rangle\). Using the total exceptional classes of Lemma~\ref{lem:v26-toric-blowup-columns}, consider the matrix of pairings with entries \((E_a-jE_a)\cdot(D_i-D_{-i})/2\), for \(1 \le i < q\).

\begin{lemma}\label{lem:cap-restriction}
The two characters of \(H_1(C;\mathbb{Z}) \cong (\mathbb{Z}/2)^2\) associated with its end projective planes have linking duals \(d_L,d_R\) on \(L\), and \(q_{\mathrm{res}}(d_L) = q_{\mathrm{res}}(d_R) = 1/2\). Under the identification \(H^2(L;\mathbb{Z}) = A_L\), one has
\[
 \im[H^2(C;\mathbb{Z}) \to H^2(L;\mathbb{Z})] = D_\partial^\perp.
\]
\end{lemma}

\begin{proof}
In the torus semibundle description of Neumann and Wahl~\cite[Section~3]{NW}, the end Klein bottle at \(s \in \{L,R\}\) has fundamental group \(\langle u_s,v_s \mid u_sv_su_s^{-1} = v_s^{-1}\rangle\), with index-two torus subgroup \(\langle u_s^2,v_s\rangle\). The cap retracts onto two real projective planes joined by a chain of spheres. At either end the elements \(u_s,v_su_s\) representing the two leaf meridians map to the generator of the corresponding projective plane, since \(v_s\) bounds a normal disk and \(u_s^2\) represents the identity in the fundamental group of the cap. The two characters of \(H_1(C) = (\mathbb{Z}/2)^2\) dual to these generators have linking duals \(d_L,d_R\) on \(L\). In the resolution discriminant group, \(d_s\) is represented up to sign by half the difference of the corresponding leaf vertices. Its linking functional has value \(1/2\) on each of those two leaf meridians and zero on the other vertices, and \(q_{\mathrm{res}}(d_s) = 1/2\).

The cohomology sequence of the pair \((C,L)\) and linking duality identify the image of \(H^2(C;\mathbb{Z})\) in \(H^2(L;\mathbb{Z})\) with the annihilator of the restrictions of these two characters. This annihilator is \(D_\partial^\perp\).
\end{proof}

\begin{lemma}\label{lem:v26-filling-saturation}

The lattice \(P\) is negative diagonal unimodular, and \(S_F\) is the integral kernel of the rows with entries \((E_a-jE_a)\cdot(D_i-D_{-i})/2\). If \(r\) is even, then \(S_F = M_F\). If \(r\) is odd, then \(S_F/M_F\) has order two; its nonzero class maps under \(\beta_F\) to the common image \(d\) of \(d_L,d_R\), and \(M_F\) is the even sublattice of \(S_F\).

\end{lemma}

\begin{proof}
Transfer identifies the underlying group of \(P\) with \(P_B^+\), spanned by the differences \(E_a-jE_a\) for the corner and internal orbits. The degree-two Cartan--Leray edge map is onto the invariants since \(H^1(Y_B;\mathbb{Z}) = H^3(C_2;\mathbb{Z}) = 0\). The intersection form upstairs is twice that on the quotient. Thus, with the positive form of Section~\ref{mck:section},
\[
 (\operatorname{tr}x,\operatorname{tr}y)_+ = -(x,y)_P\quad(x,y \in P).
\]
The lattice \(P\) is therefore negative diagonal unimodular, and \(S_F\) is the integral kernel of the rows with entries \((E_a-jE_a)\cdot(D_i-D_{-i})/2\), \(1 \le i < q\).

By Lemma~\ref{lem:cap-restriction}, the linking duals of the two cap characters are \(d_L,d_R\). A closed class in \(P\) lies in \(S_F\) precisely when its relative cap part is torsion. Conversely, relative classes from the two sides with opposite boundaries glue. Hence, using \eqref{mck:discriminant} and \(H^2(L;\mathbb{Z}) = A_L\),
\[
 \beta_F(S_F/M_F) = ((K\cap D_\partial)+I)/I.
\]
The canonical covering character extends over \(F\) and has linking dual \(d_L+d_R \in I\). Conjugation by the image of \(u_L\) acts on \(U\) by \((x,y) \mapsto (x,-y)\), so the commutator subgroup of \(G_J\) is \(2V_0\). Each of \(d_L,d_R\) maps to an axial generator up to sign. If \(r\) is even, neither belongs to \(K\) and \(S_F = M_F\). If \(r\) is odd, both belong to \(K\) and have the same nonzero image \(d \in K/I\) by \textup{(\ref{mck:lw-isotropy})}. Thus \(S_F/M_F = \langle d\rangle\) under \(\beta_F\). By \textup{(\ref{mck:lw-marking})} the other coset of \(M_F\) has odd square, so \(M_F\) is the even sublattice of \(S_F\).
\end{proof}

\begin{lemma}\label{lem:v26-leaf-translation}

Suppose that \(H-\nu_q(\kappa(B)) = 0\). There is an element \(\eta \in \mathcal{D}_X\) interchanging the leaves at exactly one end. If \(r\) is odd, then \(\eta^r\) preserves \(J_F\) and induces the nontrivial transvection \(x \mapsto x+\varepsilon(x)d\) on \(K/I\), where \(\varepsilon:K/I \to \mathbb{Z}/2\) is defined by the induced linking pairing through \(\operatorname{lk}(x,d) = \varepsilon(x)/2\).

\end{lemma}

\begin{proof}

Choose a diagonal translation \(\eta\) interchanging the leaves at exactly one end. To see that such a translation exists, write \(t_i\) for its scalars on the resolution cycle of the canonical cover \(X^\#\). They satisfy \(t_{-i} = t_i^{-1}\) and \(t_{i-1}t_{i+1} = t_i^b\) at a component of self-intersection \(-b\). The scalars at the two invariant components are signs. Starting at one of them, the recurrence gives the other sign as \(t_1^n t_0^e\), where \(n > 0\) is the determinant of the intervening chain and \(e \in \mathbb{Z}\) is determined by that chain; for the empty chain, \(n = 1\) and \(e = 0\). Since both invariant components have even self-intersection, either pair of signs extends by reflection to a periodic solution. The first two scalars specify a torus translation and periodicity gives descent. A negative sign interchanges the two fixed points of inversion on the corresponding component, and hence the two leaves.

When \(r\) is odd, the translation \(\delta = \eta^r\) fixes \(J\), since it changes the image of \(z\) by a multiple of \(r\) in \(V_0\). As \(r\) is odd, \(\delta\) still interchanges the leaves at exactly one end. On \(K/I\) it induces the transvection
\begin{equation}\label{eq:v26-end-transvection}
 x \longmapsto x+\varepsilon(x)d,\quad \operatorname{lk}(x,d) = \varepsilon(x)/2 .
\end{equation}
Indeed, the difference of the two leaf meridians is \(d\) in \(K/I\), and the linking functional of their half-difference detects the parity of their multiplicities. The transvection is nontrivial by nonsingularity.
\end{proof}

Let \(B,B_0 \in \mathscr{B}(X)\), and choose Milnor fibers \(F,F_0\) on these components. We first compare the kernels \(J_B,J_{B_0}\), and then the filling lattices with their boundary maps \(\beta_F,\beta_{F_0}\).

\begin{lemma}\label{lem:v26-kernel-alignment}

If \(\kappa(B) = \kappa(B_0)\), there is \(g \in \mathcal{D}_X\) such that \(J_B = J_{gB_0}\).

\end{lemma}

\begin{proof}

Put \(k = \kappa(B) = \kappa(B_0)\). The torus maps onto \(U\) since two consecutive meridians form a basis of its lattice. Its map \(p_T:T_L \to U\) is the same for both fillings. Indeed deformation of the pair preserves the oriented meridians of the individual divisors, and the meridian recurrences before and after the internal blowups differ by a multiple of the supporting meridian killed by an internal blowup. The nonaxial toric weights are the entries of \(k\). When two distributions of the internal blowup orbits between \(D_0\) and \(D_q\) differ by moving one orbit from one component to the other, the corresponding halves of the fans differ by \((x,y) \mapsto (x,y+x)\), fixing the endpoint axis. In this case such an orbit kills \((0,1)\), so the map to \(U\) again agrees.

Use the lift \(z\) of the positive generator chosen above and write \(w_F \in U\) for its image. If \(p_T(t) = w_F\), then \(J = \langle\ker p_T,z-t\rangle\). By Lemma~\ref{lem:v26-period-translation}, diagonal translations change \(w_F\) by every element of \(V_0\). It remains to compare \(w_F \bmod V_0\).

The left end of the central chain, of weight \(b_1\), corresponds to \(D_q\) by Lemma~\ref{lem:v26-dual-weights}. Let \(m_q,m_{q-1}\) be the consecutive meridians of \(D_q,D_{q-1}\) in the torus lattice at this end. The lift of the deck involution at the left end sends \(m_q\) to \(-m_q\) and \(m_{q-1}\) to \(-m_{q+1} = m_{q-1}-d_qm_q\). The generators \(v_L,u_L^2\) of the end torus are primitive in the anti-invariant and invariant sublattices, respectively. Since \(d_q\) is even, we obtain
\[
v_L = \pm m_q,\quad u_L^2 = \pm\left(m_{q-1}-(d_q/2)m_q\right).
\]
At the right end the same calculation uses \(m_0,m_1\) and \(d_0\). In particular, \(v_L\) and \(v_R\) both map into \(V_0\).

Take \(u_L\) to be a positive left leaf meridian. Since \(m_q,m_{q-1}\) form a basis and \(m_q\) maps to an axial generator, \(u_L^2\) generates \(U/V_0\). Use its image under the common map \(p_T\) to identify \(U/V_0\) with \(\mathbb{Z}/h\) in both fillings. Then \(\pi_1(F)/V_0\) is cyclic of order \(2h\), generated by the image of \(u_L\). The quotient map induces a character \(p_F\colon A_L \to \mathbb{Z}/(2h)\) taking value one on both positive left leaf meridians. The right leaves have a common odd value, since they differ by the image of \(v_R\) and both lie outside the covering subgroup. On \(L^\#\) the character takes even values, and division by two gives the map to \(U/V_0\). In particular, \(p_F(z)/2 = w_F \bmod V_0\).

To determine \(p_F\), denote the ordered central chain by \(E_1,\ldots,E_\ell\) and the leaves by \(L_\pm,R_\pm\). Put
\[
 a_0 = a_1 = 1,\quad a_{i+1} = b_ia_i-a_{i-1},\quad A_0 = a_\ell,\quad P_0 = a_{\ell+1}-a_\ell .
\]
The plumbing relations give \(p_F(E_i) = 2a_i \bmod 2h\) on meridians and allow only \(A_0,A_0+h\) for the right leaves. Embed \(\mathbb{Z}/(2h)\) in \(\mathbb{Q}/\mathbb{Z}\) by \(s \mapsto s/(2h)\). If a dual-lattice cycle has coefficient \(c\) at a resolution component, its boundary has linking number \(-c \bmod \mathbb{Z}\) with the positive meridian of that component. Thus the linking duals for the right-leaf values \(A_0\) and \(A_0+h\) are represented by \(-u'\) and \(-u'-d'\), respectively, where
\[
 u' = \frac{L_++L_-+2\sum_i a_i E_i+A_0(R_++R_-)}{2h},
 \quad d' = \frac{R_++R_-}{2}.
\]
The last plumbing relation gives \(h \mid P_0\), so \(u'\) belongs to the dual lattice. Adjunction and the recurrence give \(K_{\mathrm{res}}\cdot u' = \sum_i (b_i-2)a_i/h = P_0/h \in \mathbb{Z}\) and \(K_{\mathrm{res}}\cdot d' = 0\). Since \(u'\cdot d' = 0\) and \((d')^2 = -1\), we have \(q_{\mathrm{res}}([-u'-d'])-q_{\mathrm{res}}([-u']) = -1/2 \bmod \mathbb{Z}\). The linking dual of a character extending over \(F\) lies in \(I\), where \(q_{\mathrm{res}}\) vanishes by \textup{(\ref{mck:lw-isotropy})}. Only one of the two choices can occur, and both fillings have such a character. Hence their period images agree modulo \(V_0\), and a diagonal translation of \(B_0\) makes their kernels agree.

\end{proof}

\begin{lemma}\label{lem:v26-discriminant-alignment}
Suppose that \(\kappa(B) = \kappa(B_0)\) and \(J_B = J_{B_0}\). There is a diagonal automorphism \(g \in \mathcal{D}_X\) preserving this common kernel such that the filling lattices of \(B\) and \(gB_0\), with their boundary discriminant maps, are isometric.
\end{lemma}

\begin{proof}
Put \(k = \kappa(B) = \kappa(B_0)\). We first identify the integral lattices \(P\) of the two fillings together with the ordered rows of the pairing matrix above. In each half fan contract the first nonaxial ray of weight one in the order inherited from the chain, together with its reflection, until four rays remain. The possible contractions and the changes of the nonaxial weights depend only on \(k\), so the same sequence works for both fans. Reading it backwards, each corner column has the same new row and the same nonaxial parent rows, with the signs computed in Lemma~\ref{lem:v26-toric-blowup-columns}. At row \(i\) both fillings have \(d_i-k_i\) columns equal to \(\pm e_i\) from internal orbits, and both have \(H-\nu_q(k)\) zero columns from internal orbits on \(D_0\) or \(D_q\). Hence the ordered rows agree up to signs and a permutation of the diagonal basis of \(P\).

We now use one lattice \(P\) and one integral kernel \(S\) of these rows. Lemma~\ref{lem:v26-filling-saturation} identifies both filling lattices with \(S\) for even \(r\), and with its even sublattice for odd \(r\). Denote their common lattice by \(M\). Since the kernels \(J_B,J_{B_0}\) agree, the boundary discriminant maps have the same target \(K/I\). Define
\[
 \theta = \beta_{F_0}\circ\beta_F^{-1}:K/I \to K/I.
\]

For \(a \in K\cap D_\partial^\perp\), choose a class on \(C\) restricting to \(a\), as provided by Lemma~\ref{lem:cap-restriction}, and choose an extension of \(a\) over each filling. These extensions exist since \(H^2(F;\mathbb{Z}) \to H^2(L;\mathbb{Z})\) has image \(K\) by duality. The two glued classes in \(P\) have the same pairings with the ordered rows, so their difference belongs to \(S\). Their orthogonal projections to \(S\otimes\mathbb{Q}\), evaluated on \(M\), represent \(\beta_F^{-1}(a \bmod I)\) and \(\beta_{F_0}^{-1}(a \bmod I)\). The two inverse maps thus agree modulo \(S\) on all such \(a\).

If \(r\) is even, every class in \(K/I\) has a representative in \(K\cap D_\partial^\perp\). Indeed its pairings with \(d_L,d_R\) agree since \(d_L+d_R \in I\). If they are nonzero, add an element of \(I\) pairing nontrivially with \(d_L\), which exists since \(d_L \notin I^\perp = K\). As \(S = M\), the two discriminant isomorphisms agree and \(\theta\) is the identity.

If \(r\) is odd, let \(d \in K/I\) be the common image of \(d_L,d_R\) in Lemma~\ref{lem:v26-filling-saturation}. The preceding comparison shows that \(\theta\) induces the identity on \(d^\perp/\langle d\rangle\). Both boundary maps identify the nonzero class of \(S/M\) with \(d\) and preserve the quadratic function by \textup{(\ref{mck:lw-marking})}. Thus \(\theta\) fixes \(d\) and preserves \(q_{\mathrm{res},I}\). For \(a \in d^\perp\),
\[
 q_{\mathrm{res},I}(a+d)-q_{\mathrm{res},I}(a) = 1/2 \pmod{\mathbb{Z}}.
\]
It follows that \(\theta\) fixes \(d^\perp\) pointwise. For any other class \(a\), the difference \(\theta(a)-a\) lies in \((d^\perp)^\perp = \langle d\rangle\). Hence \(\theta\) is the identity or the transvection \eqref{eq:v26-end-transvection}.

It remains to treat the case in which \(r\) is odd and \(\theta\) is the transvection. If \(H-\nu_q(k) = 0\), this transvection is induced by the translation \(\eta^r\) fixing \(J\) in Lemma~\ref{lem:v26-leaf-translation}. If an internal blowup orbit on \(D_0\) or \(D_q\) is present, its zero column gives a vector of square \(-1\) in \(S\) representing \(d\), and changing its sign realizes the transvection on \(M^*/M\). Thus after a further diagonal translation if necessary, the two lattices with their boundary discriminant maps are isometric.
\end{proof}

\begin{proposition}\label{mck:effective-test}
Let \(B,B_0\) be smoothing components with \(\kappa(B) = \kappa(B_0)\). There is a \(g \in \mathcal{D}_X\) such that \(B\) and \(gB_0\) have the same kernel \(J\) and the same isomorphism class \([M_F,\beta_F]\).
\end{proposition}

\begin{proof}
Apply Lemma~\ref{lem:v26-kernel-alignment} to make the kernels agree. Lemma~\ref{lem:v26-discriminant-alignment} then matches the boundary discriminant maps, using a further diagonal translation that preserves this kernel when necessary.
\end{proof}

\subsection{The number of components in a diagonal orbit}

For the next two lemmas, fix an equivariant pair from the toric construction for an admissible chain \(k\). Use its normalized coefficient base \(\mathcal{S}_k\), boundary orbit \(\mathcal{O}_\partial\), and set \(P_a\) of lifts of the ordered boundary coefficient tuple \(a\), as in Section~\ref{sec:standard-construction}. Recall that \(P_j = \operatorname{Pic}(Y)/(1-j)\operatorname{Pic}(Y)\), with quotient map \(\pi\), and that \(D_{\mathbb{Z}} = \sum_i\mathbb{Z}[D_i]\). The coefficient face lattice is \(S_\partial = \operatorname{sat}_{P_j}(\pi D_{\mathbb{Z}})\). Proposition~\ref{prop:v26-signed-smoothing-existence} supplies a smoothing arc at each point under consideration, and Lemma~\ref{lem:v26-source-component} determines its component.

For the next lemma, suppose that the presentation has an internal blowup orbit on \(D_0\) or \(D_q\), with total exceptional classes \(e,e' = je\). Let \(\varsigma\) interchange \(e,e'\) and fix the toric pullbacks and all other total exceptional classes. It commutes with \(j\) and fixes every \([D_i]\).

\begin{lemma}\label{lem:exceptional-relabeling}
The coefficient monoid can be chosen invariant under \(\varsigma\) and \(j\) so that relabeling by \(\varsigma\) induces an isomorphism of the cusp families commuting with the signed involution and restricting to the identity on the central cusp with its given boundary coefficients. This replacement of the coefficient base preserves the component determined at each chosen normalized boundary point.
\end{lemma}

\begin{proof}
Choose distinct general internal centers. Ordered internal centers can be deformed to this configuration by successively choosing sections on the strict boundary, which is isomorphic to the previous boundary. Allow the center \(p\) on the invariant component to vary in the complement \(\Omega\) of the nodes, the fixed points and the other centers and their partners. In the product of the toric model with \(\Omega\), blow up the sections \(t \mapsto (t,t)\) and \(t \mapsto (jt,t)\), together with the other constant sections. The strict boundary is a product, since a section on its smooth part is Cartier in the boundary. The Picard group of the product before blowup is the Picard group of the toric surface since \(\Omega\) is an open subcurve of \(\mathbb{P}^1\) with \(\operatorname{Pic}(\Omega) = 0\). Each blown-up section adds one total exceptional generator. Restriction from the total Picard group to every fiber is therefore an isomorphism. The fibers at \(p\) and \(jp\) are both the blowup at the set \(\{p,jp\}\), with the other centers unchanged. Under their labeled Picard bases this identification is \(\varsigma\). Deformation invariance of the canonical scattering diagram gives \(N_{\varsigma\beta} = N_\beta\) by Gross, Hacking and Keel~\cite[Lemma~3.9]{GHKmirror}.

We next choose a coefficient monoid invariant under \(\varsigma\) and \(j\) whose boundary face is fixed pointwise by \(\varsigma\). Write \(\pi_{\mathrm{tor}}\) for the blowdown of the distinct internal centers to the toric model. For a \(j\)-invariant ample integral class \(\overline{\mathcal{A}}\) there, \(\mathcal{A} = d\pi_{\mathrm{tor}}^*\overline{\mathcal{A}}-\sum E_l\) is ample for \(d\) sufficiently large and invariant under both involutions. Choose \(c_i > 0\) with \(\mathcal{L}' = \mathcal{A}+\sum c_iD_i\) perpendicular to all \(D_i\), as in Gross, Hacking and Keel~\cite[Section~7.2]{GHKmirror}. Then \(\mathcal{L}'\) is invariant and \(\mathcal{L}'\cdot C \ge \mathcal{A}\cdot C\) on every irreducible nonboundary curve. The points \(C/(\mathcal{L}'\cdot C)\) lie in a bounded part of the slice \(\mathcal{L}' = 1\) since the ample slice of the closed cone of curves is compact. Enclose them in a rational polytope in that slice and take the convex hull of its translates under \(\langle \varsigma,j\rangle\). This polytope and the \([D_i]\) generate a strictly convex rational polyhedral coefficient cone containing the effective cone. Its \(\mathcal{L}' = 0\) face is the cone generated by the \([D_i]\). On intersecting with the integral lattice we obtain a coefficient monoid \(P_{\mathrm{c}}\) with boundary face \(P_{\mathrm{bdy}}\) fixed pointwise by \(\varsigma\).

To compare this coefficient base with the original one, intersect their coefficient cones. Lemma~\ref{lem:v26-coefficient-refinement} sends a smoothing arc on the original coefficient base to the base defined by the intersection, preserving the normalized boundary point and its smoothing component. At this point the map from the completed local ring of the base defined by the intersection to that of the invariant coefficient base is injective. Indeed, localize at the boundary monomials and split the saturated face lattice \(S_\partial\) in \(P_j\). A series in the resulting normal characters, with coefficients in the completed boundary torus ring, maps to a series with exactly the same distinct characters and coefficients.

Choose a local equation in the discriminant ideal of the quotient whose pullback along the original smoothing arc is a nonzero element of \(\mathbb{C}[[w]]\), where \(w\) is the arc parameter. Its pullback to the completed local ring of the base defined by the intersection is therefore nonzero. By the injectivity just proved, its image in the completed local ring of the invariant coefficient base is also nonzero. The same argument applies to the discriminant of the cover and to the image of its fixed locus, which is finite over the base near the isolated central fixed point. By Lemma~\ref{lem:v26-toric-arc-avoidance}, we can choose a formal arc whose generic point avoids all three closed sets. By Lemma~\ref{lem:v26-source-component} on the base defined by the intersection, the two smoothing arcs determine the same component. Put \(\mathcal{J}_{\mathrm{c}} = P_{\mathrm{c}}\setminus P_{\mathrm{bdy}}\).

Normalize the developing function \(\widetilde{\varphi}\) on the universal fan to have zero linear part on one cone. Its kinks are the classes \([D_i]\), so \(\varsigma\widetilde{\varphi} = \widetilde{\varphi}\). In this normalization the monomial map \((m,b) \mapsto (m,\varsigma b)\) fixes the primitive ray variables \(X_i\). It commutes with the period gluing and preserves every scattering wall function by the equality of the \(N_\beta\). At each bend, the map replaces the coefficient \(z^b\) of the chosen monomial by \(z^{\varsigma b}\). Thus it takes each broken line to the same path with relabeled terms and preserves each theta function of the fixed ray index. It commutes with the wall-crossing maps on all \(\mathcal{J}_{\mathrm{c}}\)-adic thickenings. In the cusp neighborhoods constructed by Gross, Hacking and Keel~\cite[Theorem~7.7]{GHKmirror} these maps glue, and extend over the cusp section by the formula \(\mathcal{O}_{X_I} = i_*\mathcal{O}_{X_I^0}\) in the proof of that theorem. Since \(\varsigma\) commutes with \(j\) and fixes \(D_0+D_q\) and the ray indices, it commutes with the signed action described in Section~\ref{sec:standard-construction}, both on the coefficient base and on each chart.

On the boundary face all nonconstant wall terms vanish, as in the proof given by Gross, Hacking and Keel~\cite[Theorem~7.7]{GHKmirror}. At the chosen boundary point \(x\) the chart of ray \(i\) has equation
\[
  X_{i-1}X_{i+1} = a_iX_i^{-D_i^2},\quad a_i = z^{[D_i]}(x).
\]
The induced map fixes \(a_i\) and each of the three displayed coordinates. These charts cover the punctured central cusp (see Gross, Hacking and Keel~\cite[Theorem~7.5(2)]{GHKmirror}). Consequently the map is the identity on the reduced central cusp, including the vertex. It preserves the signed coefficient torus closure and lifts uniquely to its normalization.
\end{proof}

\begin{lemma}\label{lem:v26-fixed-component-orbit}
If the chosen toric presentation has an internal blowup orbit on \(D_0\) or \(D_q\), then all points of \(P_a\) determine the same component in \(\mathscr{B}(X)\).
\end{lemma}

\begin{proof}
Suppose an internal blowup orbit lies on \(D_0\) or \(D_q\). For each internal orbit \(a\), denote its total exceptional classes by \(e_a,e_a' = je_a\), and let \(v_a = (x_a,y_a)\) be the primitive vector of its supporting ray on the chosen half of the fan. The reflection takes \((x,y)\) to \((-x,y)\). Quotient the toric divisor presentation by the strict boundary classes and take coinvariants. The remaining generators are \(e_a = e_a'\), and a torus character \((u,v)\) gives the relation with coefficients \(\langle(u,v),v_a+jv_a\rangle = 2vy_a\). Thus \(P_j/\pi D_{\mathbb{Z}}\) is the quotient of the free lattice on the \(e_a\) by the relation \(2W = 0\), where \(W = \sum_a y_a e_a\). For an orbit on \(D_0\) or \(D_q\), one has \(y_a = \pm1\), so \(W\) is primitive in the free lattice. Its image generates the torsion subgroup \(S_\partial/\pi D_{\mathbb{Z}}\) of order two. There are therefore two lifts of the prescribed coefficients.

Fix an internal blowup orbit \(a\) on \(D_0\) or \(D_q\), put \(e = e_a\) and \(e' = je\), and apply Lemma~\ref{lem:exceptional-relabeling} to the relabeling \(\varsigma\) that interchanges these two classes. The replacement of the coefficient base preserves the corresponding components. Take a signed coefficient character \(\chi\) representing one of the two lifts. For the indicated lift of \(W\),
\[
 \frac{(\varsigma^*\chi)(W)}{\chi(W)}
 = \left(\frac{\chi(e')}{\chi(e)}\right)^{y_a} = -1
\]
since \((D_0+D_q)\cdot e = 1\). The isomorphism exchanges the two points of \(P_a\). The quotients of a smoothing arc and its translate are therefore isomorphic as deformations of \(X\) and determine the same component by Lemma~\ref{lem:v26-source-component}.
\end{proof}

\begin{corollary}\label{cor:axial-diagonal-orbit}
If an equivariant pair obtained from the toric construction for \(k\) has an internal blowup orbit on \(D_0\) or \(D_q\), then \(\mathcal{D}_X C_k\) consists of a single component for every component \(C_k\) obtained from the smoothing construction of Section~\ref{sec:standard-construction} using that pair.
\end{corollary}

\begin{proof}
Corollary~\ref{mc:signed-source} identifies \(\mathcal{D}_X C_k\) with the components determined by the points of \(P_a\). These components coincide by Lemma~\ref{lem:v26-fixed-component-orbit}.
\end{proof}

\begin{proposition}\label{mc:orbit-comparison}
Let \(B\) be a smoothing component with \(H-\nu_q(\kappa(B)) = 0\). Then \(\mathcal{D}_X B\) contains at least two distinct components with chain \(\kappa(B)\).
\end{proposition}

\begin{proof}
Proposition~\ref{mc:recovery} shows that the chain is constant on \(\mathcal{D}_X B\). If \(r \ge 2\), Lemma~\ref{lem:v26-period-translation} gives a translation that changes the image of \(z\) by the nonzero axial meridian. This changes \(J\), so the translated component differs from \(B\).

Suppose that \(r = 1\), and take \(\delta = \eta^r\) as in Lemma~\ref{lem:v26-leaf-translation}. If \(\delta B = B\), transport along the smooth-fiber locus of \(B\) would give an isometry of \(M_F\) inducing the nontrivial transvection \eqref{eq:v26-end-transvection} on \(M_F^*/M_F\). We show that no such isometry exists.

By Lemma~\ref{lem:v26-filling-saturation}, the quotient \(S_F/M_F\) corresponds under \(\beta_F\) to the subgroup \(\langle d\rangle\), where \(d\) is the common image of \(d_L,d_R\). The transvection fixes \(d\) and acts trivially on \(d^\perp/\langle d\rangle\). Hence the isometry extends to \(S_F\) and acts trivially on \(S_F^*/S_F\). Since \(S_F\) is primitive in the unimodular lattice \(P\), the gluing subgroup is the graph of an anti-isometry between the discriminant groups of \(S_F\) and \(S_F^\perp\). The extension on \(S_F\) therefore glues to the identity on \(S_F^\perp\).

The resulting isometry of \(P\) is a signed permutation of its diagonal basis and fixes each row of the pairing matrix. By hypothesis there are no internal blowup orbits on \(D_0\) or \(D_q\), so every column is nonzero by Lemma~\ref{lem:v26-toric-blowup-columns}. Choose the signs of the basis vectors so that the first nonzero entry of each column is positive. The isometry can then only permute equal columns. If two columns agree, the difference of the corresponding basis vectors lies in \(S_F\) and has square \(-2\), so it belongs to the even sublattice \(M_F\). The transposition is the reflection in this vector and acts trivially on \(M_F^*/M_F\). Thus the induced action on the discriminant group is trivial, a contradiction.
\end{proof}

\section{Components in the reduced case}\label{sec:reduced-components}

Assume \(q \ge 3\) and that the fundamental cycle is reduced. We prove that the fibers of \(\kappa\) are the \(\mathcal{D}_X\)-orbits, as asserted in Theorem~\ref{thm:reduced-components}. We first describe \(X\) by a decorated plane curve and characterize its \(\mathbb{Q}\)-Gorenstein picture deformations. We then construct families of pictures with a fixed incidence matrix and use the action of automorphisms to compare the resulting smoothing components. Finally, we recover the incidence matrix from the filling lattice and its boundary discriminant map, to which the comparison of Section~\ref{sec:boundary-diagonal} applies.

\subsection{The decorated curve and its pictures}\label{sw:sec-reduced-pictures}

A component means an element of \(\mathscr{B}(X)\). We retain the chosen order on the central chain.

\begin{lemma}\label{sw:lem-reduced-fundamental-cycle}
The fundamental cycle of \(Q(b_1,\ldots,b_\ell)\) is reduced if and only if \(b_1,b_\ell \ge 3\).
\end{lemma}
\begin{proof}
The reduced exceptional divisor has intersection numbers \(3-b_1\) and \(3-b_\ell\) with the two end components of the central chain, \(2-b_i\) with its interior components, and \(-1\) with each leaf. It is anti-nef exactly under the stated condition. Every nonzero effective anti-nef cycle on a connected exceptional configuration has full support. Thus an anti-nef reduced exceptional divisor is the fundamental cycle, and the converse is immediate.
\end{proof}

By Lemma~\ref{sw:lem-reduced-fundamental-cycle}, our assumption is equivalent to \(b_1,b_\ell \ge 3\). Put
\[
 t_1 = b_1-3,\quad t_\ell = b_\ell-3,\quad
 t_j = b_j-2\quad(1 < j < \ell).
\]
Recall that a sandwiched singularity can be described by a decorated plane curve, consisting of a plane curve with branches \(C_i\) and integers \(l_i\), from which the singularity is obtained by blowing up and contracting (see de Jong and van Straten~\cite[Section~1]{DJV}). The next lemma gives such a presentation explicitly for these graphs. Smooth-branch presentations in the reduced-fundamental-cycle case are discussed by de Jong and van Straten~\cite[Example~1.5(4)]{DJV}.

We prescribe decorated branches \(A,B,C\) and \(Z_{j,\alpha}\), where \(1 \le \alpha \le t_j\), by the following decorations and pairwise intersection multiplicities:
\[
l_A = l_B = \ell+3,\quad l_C = 4,\quad l_{Z_{j,\alpha}} = j+2,
\]
\[
A\cdot B = \ell+1,\quad A\cdot C = B\cdot C = 2,
\]
\[
Z_{j,\alpha}\cdot A = Z_{j,\alpha}\cdot B = j+1,\quad
Z_{j,\alpha}\cdot C = 2.
\]
For distinct branches \(Z_{i,\alpha},Z_{j,\beta}\),
\[
Z_{i,\alpha}\cdot Z_{j,\beta} = \min(i,j)+1.
\]
These data specify \(N_{\mathrm{br}} = 3+\sum_j t_j = q+1\) branches.

\begin{lemma}\label{sw:lem-decorated-presentation}
The singularity \(X\) admits a standard sandwiched presentation by smooth decorated branches with the data above.
\end{lemma}
\begin{proof}
Root the resolution tree at a left \((-2)\)-leaf \(U_1\). At each nonroot vertex of self-intersection \(-b\) and valency \(v\), attach \(b-v\) terminal \((-1)\)-vertices. Each nonroot vertex of the original tree now has \(b-1\) children. The root has one child, so its final self-intersection is \(-2\). Starting with the blowup that creates \(U_1\), blow up a free point for each child on its parent. The original vertices then have the prescribed self-intersections, so their contraction gives \(X\) by tautness (see Neumann and Wahl~\cite[Introduction]{NW}).

Take curvettas of the added terminal curves. Since all centers are free, their images in the plane are smooth branches. Denote by \(A,B\) the branches at the right leaves and by \(C\) the branch at the other left leaf. At the \(j\)-th vertex of the central chain there are \(t_j\) further branches \(Z_{j,\alpha}\).

The decoration counts the centers on the path from the root to the added terminal vertex, including both endpoints. The paths to \(A,B\) have \(\ell+3\) vertices each and share the root and the \(\ell\) central vertices. The path to \(C\) has four vertices and shares just the root and the first central vertex with each of these paths. The path to \(Z_{j,\alpha}\) has \(j+2\) vertices. It shares \(j+1\) centers with each of \(A,B\) and two with \(C\). Two distinct additional branches at positions \(i,j\) share \(\min(i,j)+1\) centers. This gives the stated intersection multiplicities and \(N_{\mathrm{br}} = 3+\sum_j t_j = q+1\).

For a smooth branch \(C_i\), the total multiplicity \(M(i)\) in the minimal embedded resolution counts the centers on that branch. Thus \(M(i) \le \max_{j \ne i}(C_i\cdot C_j) < l_i\). It follows that the presentation is standard in the sense of N\'{e}methi and Popescu-Pampu~\cite[Section~3.2, p.~1049]{NPPsand}.
\end{proof}

Let \(C_{\mathrm{tot}}\) be the union of the branches in Lemma~\ref{sw:lem-decorated-presentation}, with decoration \(l = (l_i)\). Fix an identification \(X(C_{\mathrm{tot}},l) \simeq X\) and a normalization map \(X(C_{\mathrm{tot}},l) \to \{zf = g\}\) as in de Jong and van Straten~\cite[Theorem~2.4]{DJV}.

A deformation of the decorated curve consists of a \(\delta\)-constant deformation of \(C_{\mathrm{tot}}\), together with a flat deformation of the decoration on the simultaneous normalization that contains the relative multiplicity subscheme. It is a \emph{picture deformation} if the decoration on a general fiber is reduced. The general curve then has only ordinary multiple points, and its decoration contains the inverse images of these points; further decoration points may lie on the smooth locus. We call such a general decorated fiber a \emph{picture} (see de Jong and van Straten~\cite[Section~4]{DJV} and N\'{e}methi and Popescu-Pampu~\cite[Definition~3.2.3]{NPPsand}).

For the chosen normalization map, de Jong and van Straten~\cite[Theorem~3.3 and Section~3.4]{DJV} prove formal smoothness of the induced transformation of deformation functors and describe the smooth map to the analytic semi-universal base of \(X\) at the chosen central point. By their Theorem~4.4 and Lemma~4.7, a general disc on each smoothing component is realized by a picture deformation of the fixed \((C_{\mathrm{tot}},l)\). The associated surface deformation is isomorphic to the given smoothing with the chosen identification of the central fiber. After a finite base change we may order the decoration points.

For this standard presentation the Milnor fiber \(F\) of the smoothing is obtained by blowing up the decoration points in the ball and removing open tubular neighborhoods of the strict transforms of the branch disks (see de Jong and van Straten~\cite[Proposition~5.1]{DJV} and N\'{e}methi and Popescu-Pampu~\cite[Proposition~3.3.6]{NPPsand}). In the incidence matrix of a picture, rows correspond to the labeled branches and columns to the decoration points. Since the branches are smooth, the entry in row \(i\) and column \(j\) is \(1\) if the \(j\)-th point lies on the \(i\)-th branch and \(0\) otherwise. This matrix defines the middle map in the following exact sequence. For a picture with \(N\) decoration points and \(N_{\mathrm{br}}\) branches, de Jong and van Straten~\cite[Theorem~5.2]{DJV} give the integral exact sequence
\[
 0 \to H_2(F;\mathbb{Z}) \to \mathbb{Z}^N
  \xrightarrow{ \mathrm{Inc} } \mathbb{Z}^{N_{\mathrm{br}}}
 \to H_1(F;\mathbb{Z}) \to 0.
\]
The intersection form on the kernel is the restriction of the negative diagonal form on \(\mathbb{Z}^N\) (see de Jong and van Straten~\cite[Theorem~5.5]{DJV}). When each decoration point lies on exactly two of the distinguished branches \(A,B,C\), we group the columns according to the pair containing the corresponding point, and call these groups the \emph{blocks} \(AB\), \(AC\), \(BC\).

\subsection{\texorpdfstring{\(\mathbb{Q}\)-Gorenstein}{Q-Gorenstein} picture deformations}\label{sec:canonical-specialization}

The following numerical criterion applies to every quotient-cusp and does not require the fundamental cycle to be reduced. We use \(q\) and \(m\) as in Section~\ref{sec:preliminaries}. Let \(\pi\colon \mathcal{X} \to (\Delta,0)\) be a smoothing with parameter \(t\), and set \(R = \mathcal{O}_{\mathcal{X},0}\) and \(R_0 = R/(t)\). Let \(\delta_2(\pi)\) denote the length of the cokernel of the specialization map
\[
\omega_R^{[2]}/t\omega_R^{[2]} \to \omega_{R_0}^{[2]}.
\]
By adjunction this map is an isomorphism off the closed point, and it is injective since its source has depth at least one. Write \(\mu_\pi = b_2(F)\) for the second Betti number of the Milnor fiber \(F\).

\begin{proposition}\label{prop:basic-defect-identities}
For every quotient-cusp \(X\) and every smoothing \(\pi\) of \(X\),
\[
\delta_2(\pi) = \mu_\pi-m.
\]
The smoothing is \(\mathbb{Q}\)-Gorenstein if and only if \(\delta_2(\pi) = 0\), equivalently if and only if \(\mu_\pi = m\).
\end{proposition}

\begin{proof}
On the minimal resolution \(Z \to X\), let \(E_{\mathrm{c}}\) be the sum of the curves in the central chain and \(E_{\mathrm{l}}\) the sum of the four leaves. By adjunction the numerical canonical cycle is \(K = -E_{\mathrm{c}}-\tfrac{1}{2}E_{\mathrm{l}}\), with intersection numbers \(b_i-2\) on the chain and zero on the leaves. Hence \(K^2 = -q\) and \(\#\operatorname{Irr}(E_{\mathrm{c}}+E_{\mathrm{l}})+K^2 = m\). Park and Shin~\cite[Corollary~8.7]{PS} give \(\delta_2(\pi) = \mu_\pi-m\). The criterion for \(\pi\) to be \(\mathbb{Q}\)-Gorenstein follows from the specialization criterion of Lee and Nakayama~\cite[Lemma~7.3 and Proposition~7.11(i)]{LeeNakayama2018} in the form given by Park and Shin~\cite[Proposition~8.5]{PS}.
\end{proof}

We return to the reduced case. For a picture deformation, de Jong and van Straten~\cite[Theorem~5.11 and Corollary~5.12]{DJV} represent the canonical class by the all-ones vector and formulate their qG criterion in terms of the rational row span of the incidence matrix. For the presentation of Lemma~\ref{sw:lem-decorated-presentation}, Proposition~\ref{prop:basic-defect-identities} gives a criterion involving just the three rows \(A,B,C\).

\begin{proposition}\label{sw:prop-picture-defect-count}
The smoothing associated with a picture of this decorated curve is \(\mathbb{Q}\)-Gorenstein if and only if each decoration point lies on exactly two of \(A,B,C\). In that case the blocks \(AB,AC,BC\) have sizes \(\ell+1,2,2\), respectively.
\end{proposition}
\begin{proof}
Let \(n_0\) and \(x\) count the decoration points on none and on all three of \(A,B,C\), respectively. Inclusion--exclusion gives \(N = \ell+5+n_0+x\). Since the link is a rational homology sphere and its fundamental group surjects onto \(\pi_1(F)\), the group \(H_1(F;\mathbb{Z})\) is finite. The incidence sequence gives \(\mu = N-(q+1)\), so Proposition~\ref{prop:basic-defect-identities} yields
\[
  \delta_2 = \mu-m = N-(\ell+5) = n_0+x.
\]
By Proposition~\ref{prop:basic-defect-identities}, the associated smoothing is \(\mathbb{Q}\)-Gorenstein precisely when \(n_0 = x = 0\). When \(x = 0\), the two pairwise contacts on each distinguished branch already sum to its decoration, so no point lies on that branch alone. The block sizes are the pairwise contacts in Lemma~\ref{sw:lem-decorated-presentation}.
\end{proof}

\subsection{Pictures with a fixed incidence matrix}\label{mcr:section}

A matrix represents a component \(B \in \mathscr{B}(X)\) if, after a finite base change, a smoothing arc with general point on \(B\) and on no other component is induced by a picture of the fixed decorated curve with that matrix, up to permutation of its columns. The de Jong--van Straten description recalled in Section~\ref{sw:sec-reduced-pictures} gives such a picture for every component. Proposition~\ref{sw:prop-picture-defect-count} then determines its three blocks.

To compare two pictures with the same incidence matrix, we vary the central branches while keeping their contacts and decorations fixed. In the normalization of the closure of the picture locus, the reduced inverse image of this family of central curves is connected (Lemma~\ref{mcr:picture-torus}). We will use a path between two points over the original curve and transport the labeled resolution along it to compare the two smoothing components.

Consider a picture representing a component in \(\mathscr{B}(X)\), and put \(p = \ell+1\). In the presentation of Lemma~\ref{sw:lem-decorated-presentation}, label the \(p\) points of the \(AB\) block by \(1,\ldots,p\) and the two points of each of the \(AC\) and \(BC\) blocks by \(0,1\). Index the additional branches \(Z_{j,\alpha}\) by \(i\), and put \(h_i = j\) for the corresponding row.

Row \(i\) has decoration \(h_i+2\) and contacts \(h_i+1,h_i+1,2\) with \(A,B,C\), respectively. Since each point lies on exactly two of these three branches, the row contains \(h_i\) points of \(AB\) and one point of each of \(AC\) and \(BC\). Write \(S_i\) for its set of \(AB\) labels and \(\epsilon_i,\eta_i\) for its \(AC,BC\) labels, respectively. For two distinct additional rows with \(h_i \le h_j\), their intersection multiplicity gives
\begin{equation}\label{eq:picture-row-distance}
 |S_i\setminus S_j| = 1-\operatorname{dist}((\epsilon_i,\eta_i),(\epsilon_j,\eta_j)),
\end{equation}
where \(\operatorname{dist}\) counts unequal entries. The pairs \((\epsilon_i,\eta_i)\) take at most two distinct values. If there are two, they agree in one coordinate. If necessary, exchange the notational roles of \(A\) and \(B\) in the following calculation so that \(\eta_i\) is constant, and label this common \(BC\) point by \(0\). We record this permutation of the distinguished rows and undo it when comparing incidence matrices for the original labeled presentation.

Fix an incidence matrix \(P\) of a picture representing a component in \(\mathscr{B}(X)\). Let \(r_0\) be the order through which we retain the jets of the chosen central parametrizations. Choose an integer \(N_0\) larger than \(r_0\), every decoration, and the sum of the pairwise contact orders on each branch. Take polynomial representatives of these central parametrizations in the coordinates below; the coordinate changes and truncation are justified in Lemma~\ref{lem:v26-picture-polynomial-chart}. For each additional branch, write the fixed terms of order at least \(h_i+2\) as \(\tau_i \in x^{h_i+2}\mathbb{C}[x]\), of degree less than \(N_0\), allowing \(\tau_i = 0\). Let \(U \subset (\mathbb{C}^*)^{q-2}\) be the open set of tuples \((\alpha_i)\) giving the prescribed contacts, and let \(\alpha^0 \in U\) be the tuple corresponding to the chosen decorated curve.

Consider the polynomial parameter space in which \(A = 0\), the functions \(B,C\) are monic of degrees \(p,2\), and each additional \(F_i\) has degree less than \(N_0\). Restrict to the open subset on which the coefficients of \(x^{h_i+1}\) in the \(F_i\) form a tuple in \(U\). Add one decoration abscissa \(u_a\) for each column \(a\) of \(P\), with the block labels fixed above, and take the quotient by permutations of columns with identical incidences. Denote this parameter space by \(\mathcal{H}\). The coefficient projection defines a morphism \(\mathcal{H} \to U\). It has the section \(s\colon U \to \mathcal{H}\) given by \(u_a = 0\) for every \(a\) and
\[
 A = 0,\quad B = x^p,\quad C = x^2,\quad
 F_i = \alpha_i x^{h_i+1}+\tau_i(x).
\]

For the incidence conditions, write \(F_i\) for the polynomial of any branch, including the distinguished branches. In the coordinates with column labels, the decoration point belonging to column \(a\) lies on precisely those graphs \(y = F_i(x)\) for which \(P_{ia} = 1\). Thus the values \(F_i(u_a)\) agree for the incident branches, and the nonincident branches avoid that point. Any two columns share a distinguished branch, so distinct decoration points have distinct abscissae.

Near each \(s(\alpha)\), with \(\alpha \in U\), choose a sufficiently small disc about \(x = 0\). By Weierstrass preparation, each difference \(F_i-F_j\) for \(i \ne j\) is a unit times a monic polynomial of degree equal to the central contact order of the two branches. This degree is the number of columns common to the two rows of \(P\). After shrinking the parameter neighborhood, all the \(u_a\) lie in the disc. On the incidence locus with distinct abscissae, the common columns therefore give all the roots of the Weierstrass polynomial, each with multiplicity one. Thus the intersections are ordinary and there are no other intersections in the disc.

We take the reduced analytic closure of this picture locus locally along \(s(U)\) in \(\mathcal{H}\). The preceding description by the incidence conditions and distinct abscissae is independent of the chosen disc after shrinking. Hence the local closures agree on overlaps, and their normalizations glue to a space \(T'\) since normalization commutes with restriction to open sets. Put \(T'_0 = (T'\times_{\mathcal{H}}s(U))_{\mathrm{red}}\). Lemma~\ref{mcr:picture-torus} describes the map \(T'_0 \to U\).

\begin{lemma}\label{lem:v26-picture-polynomial-chart}
Allow \(B,C\) to vary through monic polynomials of degrees \(p,2\), and the additional \(F_i\) through polynomials of degree less than \(N_0\), keeping \(A = 0\). Every deformation over a disc of the fixed parametrized branches is induced by this chart, up to source and plane coordinate changes inducing the identity on the central fiber.
\end{lemma}
\begin{proof}
The induced map from the polynomial parameter space to a semi-universal deformation base of the parametrized smooth branches is submersive. To check this, source reparametrizations absorb horizontal variations, and a vertical translation fixes \(A\). The ambient fields \(xH(x)\partial_x+yJ(x)\partial_y\) eliminate the higher-order terms of \(B\) and \(C\) independently, since their effects divided by \(x^p,x^2\) are \(J-pH,J-2H\) and \(p \ne 2\). For the other branches the field \(w(x)\prod_{j \ne i}(y-F_j(x))\partial_y\) removes all terms above the sum of the contacts of branch \(i\) alone. These variations span the infinitesimal deformations of the parametrization modulo source and target vector fields. By the infinitesimal versality theorem of Mond~\cite[Theorem~1.2]{MondVersal}, every unfolding of these parametrizations over a disc is induced by this chart, up to source and plane coordinate changes restricting to the identity on the central fiber.

The recorded exchange of the roles of the distinguished branches \(A,B\), if needed, is achieved by \(y' = x^p-y, x' = u(x)x, y'' = u(x)^p y'\) with \(u^{p-2}(x)(x^{p-2}-1) = 1\). In the new coefficient coordinates, the tuples with the prescribed contacts again form a Zariski open subset of a torus. The same interpolation on each branch allows us to truncate its defining series beyond the contact and decoration orders.
\end{proof}

Let \(T = \bigoplus_{j = 1}^p\mathbb{Z} e_j\oplus\mathbb{Z} e\), put \(d = \sum_j e_j-e\), and write \(\mathbf{1}_S = \sum_{j \in S} e_j\). For the row data fixed above, define
\[
 v_i = e-\mathbf{1}_{S_i}\quad(\epsilon_i = 0),\quad
 v_i = d-\mathbf{1}_{S_i}\quad(\epsilon_i = 1).
\]

\begin{lemma}\label{lem:v26-picture-characters}
Suppose a linear functional \(w:T \to \mathbb{R}\) is strictly positive on \(e_1,\ldots,e_p,e,d\) and vanishes on all \(v_i\). Then the characters \(v_i\) are linearly independent.
\end{lemma}
\begin{proof}
Write \(w_j = w(e_j)\), and group the indices according to the value of \(\epsilon_i\). The weight of \(S_i\) is \(w(e)\) for \(\epsilon_i = 0\) and \(w(d)\) for \(\epsilon_i = 1\). Within either group the smaller of the two differences of any distinct sets has size one by \eqref{eq:picture-row-distance}. Thus the sets form a \(1\)-Sperner family: for any two distinct members \(S,S'\), one has \(\min(|S\setminus S'|,|S'\setminus S|) = 1\). Their indicator vectors are linearly independent over \(\mathbb{R}\) by Boros, Gurvich and Milani\v{c}~\cite[Theorem~33]{BGMSperner}. If only one group occurs, take its corresponding character to be \(e\), interchanging \(e,d\) if necessary. Projection along \(e\) sends the vectors \(v_i\) to the negatives of these indicator vectors.

With two groups, \eqref{eq:picture-row-distance} makes every pair of sets in different groups comparable by inclusion. Since the weights are positive and constant within each group, every set in the group of smaller weight is contained in every set in the other group. At equal weights the two sets in each such pair coincide. Interchange \(e,d\) if necessary so the group of smaller weight uses \(e\). Since \(d = \sum_j e_j-e\), projection along \(e\) now gives the negatives of the indicator vectors in this group and the indicator vectors of the complements of the sets in the other group. These two families have disjoint supports. Both consist of nonempty sets, since \(1 \le |S_i| \le \ell < p\), and complementation preserves the \(1\)-Sperner property. The union of the two families of indicator vectors is therefore linearly independent.
\end{proof}

\begin{lemma}\label{mcr:picture-torus}
The induced map \(T'_0 \to U\) is a connected finite cover.
\end{lemma}
\begin{proof}
We first keep the column labels. Write \(a_1,\ldots,a_p\), \(c_0,c_1\), and \(b_0,b_1\) for the abscissae in the blocks \(AB\), \(AC\), and \(BC\), respectively. Put
\[
 X_j = b_0-a_j,\quad D = b_0-c_0,\quad E = b_0-c_1,\quad z = b_1-b_0.
\]
Since \(B = \prod_j(x-a_j)\) and \(C = (x-c_0)(x-c_1)\), the two equations \(B(b_t) = C(b_t)\) on the distinct-point locus give
\[
 DE = \prod_j X_j,\quad D+E+z =
 \frac{\prod_j(X_j+z)-\prod_jX_j}{z}.
\]
The polynomial on the right has order \(p-1 \ge 2\) at the origin. Thus the second equation eliminates \(z\) analytically. The first defines a normal irreducible toric hypersurface, and \(b_0\) is a free parameter.

At distinct abscissae, monic division gives
\[
 \begin{aligned}
 F_i(x)& = (x-c_{\epsilon_i})\prod_{j \in S_i}(x-a_j)
                (\lambda_i+(x-b_0)H_i(x)),\\
 \lambda_i\prod_{j \in S_i}X_j& =
 \begin{cases}
 E &\text{if }\epsilon_i = 0,\\
 D &\text{if }\epsilon_i = 1.
 \end{cases}
 \end{aligned}
\]
The coefficients of the \(H_i\) are free. For general distinct decoration points, varying the constant term of \(H_i\) changes the value of \(F_i\) at each unselected abscissa and its slope at each selected one. Thus each unwanted coincidence can be avoided. Since the prescribed points exhaust the local intersection number of each pair of branches, the picture locus is open and dense in the graph closure near \(s(U)\).

The characters of \(X_j,E,D\) are \(e_j,e,d\), respectively, so those of the \(\lambda_i\) are \(v_i\). Apart from the free parameters, the graph closure has semigroup generated by \(e_j,e,d,v_i\). Put \(L = \sum_i\mathbb{Z}v_i\) and \(L^{\mathrm{sat}} = T\cap (L\otimes\mathbb{Q})\).

Since \(P\) represents a component, the labeled closure contains a point over \(s(\alpha^0)\) by Lemma~\ref{lem:v26-picture-polynomial-chart}. There the \(X_j,E,D\) vanish and \(\lambda_i = \alpha_i^0 \ne 0\). Hence the face of nonvanishing monomials has group \(L\). A rational supporting functional for this face vanishes on \(L\) and is strictly positive on \(e_j,e,d\). Lemma~\ref{lem:v26-picture-characters} shows that the \(v_i\) form a basis of \(L\). After normalization the group of the face becomes \(L^{\mathrm{sat}}\). Thus the local branches over a central tuple \(\alpha\) correspond to extensions of \(v_i \mapsto \alpha_i\) to \(L^{\mathrm{sat}}\).

Forgetting the column labels is finite near the central tuple, since \(B,C,B-C\) are regular in \(x\) of orders \(p,2,2\), respectively. Over a picture the only ambiguity is the permutation of identical columns. Such permutations in the \(AB\) block fix each \(\mathbf{1}_{S_i}\), hence fix \(L^{\mathrm{sat}}\) pointwise. An additional row distinguishes the two columns in each of the other blocks. If there are no additional rows, \(L^{\mathrm{sat}} = 0\). Thus the quotient preserves the branches just described.

The implicit function theorem determines \(z\) uniquely near zero, and monic division determines each quotient uniquely. Thus the labeled coordinates and the characters \(v_i\) agree on overlaps. Since permutations of identical columns fix \(L^{\mathrm{sat}}\) pointwise, the resulting identifications of the normalized face agree along \(s(U)\). Along this section we have \(b_0 = 0\) and \(F_i = x^{h_i+1}(\lambda_i+xH_i)\), so the section prescribes \(\lambda_i = \alpha_i\) and \(H_i(x) = \tau_i(x)/x^{h_i+2}\). The reduced inverse image of the section is therefore the restriction over \(U\) of the finite isogeny
\[
 \operatorname{Hom}(L^{\mathrm{sat}},\mathbb{C}^*) \to
 \operatorname{Hom}(L,\mathbb{C}^*).
\]
Its source over \(U\) is a nonempty Zariski open subset of a complex algebraic torus and is path connected. The inverse image of the picture locus is dense in every local branch of the normalization along \(T'_0\). By analytic curve selection, through every point of \(T'_0\) there is an analytic arc whose general point represents a picture with the prescribed incidences.
\end{proof}

We now construct a surface family over \(T'\). For each labeled branch, set
\[
 Q_i(x) = \prod_{a:P_{ia} = 1}(x-u_a),\quad Z_i = Q_i/(y-F_i).
\]
The polynomials \(Q_i\) are invariant under permutations of columns with identical incidences and therefore descend to \(T'\). Work locally at a point \(s' \in T'_0\), and put \(R = \mathcal{O}_{T'\times\mathbb{C},(s',0)}\). This is a domain because \(T'\) is normal. Let \(\mathcal{A} \subset \operatorname{Frac}(R)(y)\) be the \(R\)-algebra generated by \(y\) and the \(Z_i\). The analytic spaces defined by these generators near \(x = y = Z_i = 0\) agree on overlaps, since they use the same meromorphic functions. They define a family \(\mathcal{X} \to T'\) near \(T'_0\); the assertions about \(R\) and \(\mathcal{A}\) below are local at each \(s'\).

\begin{lemma}\label{lem:v26-picture-surface-family}
The algebra \(\mathcal{A}\) is free over \(R\), so \(\mathcal{X} \to T'\) is a flat family near \(T'_0\) whose fibers over \(T'_0\) are the sandwiched singularities determined by the corresponding decorated curves.
\end{lemma}
\begin{proof}
On the dense open subset where the decoration points are pairwise distinct, \(F_i-F_j\) vanishes at all decoration points common to branches \(i\) and \(j\). Division by their monic product gives zero remainder, also when decoration points coincide, and the quotient is a unit at the central point by the prescribed contact order. In particular \(Q_i/(F_i-F_j)\) and \(Q_j/(F_i-F_j)\) are holomorphic. The equations for smooth branches in de Jong and van Straten~\cite[proof of Theorem~4.19, p.~489]{DJV} give the identities
\[
 (y-F_i)Z_i = Q_i,\quad
 Z_iZ_j = \frac{Q_j}{F_i-F_j}Z_i-\frac{Q_i}{F_i-F_j}Z_j
\]
These identities reduce all monomials to the \(R\)-span of \(1,y^n,Z_i^n\) for \(n \ge 1\). Partial fractions over \(\operatorname{Frac}(R)\) prove their independence. These relations present the algebra, and the basis above shows that it is free over \(R\), hence flat. The presentation remains valid after restriction to a central tuple for which the \(F_i\) remain distinct. Local analytification preserves flatness, as one also sees on completed local rings.

For a central tuple, the fiber over \(x = 0\) is the reduced union of the coordinate axes because \(l_i > F_i\cdot F_j\) for all \(i \ne j\). It is Cohen--Macaulay and \(x\) is regular, so the surface satisfies \(S_2\). Away from the origin of the union of axes the equations eliminate the \(Z_i\) on the \(y\)-axis, and eliminate \(y\) and all other \(Z_j\) on the \(Z_i\)-axis. Where \(x \ne 0\) the graph generators are regular on the complement of their poles. This proves normality. Projection to \((x,y,\sum_i Z_i)\) is finite by the isolated-fiber criterion and birational. Its image has equation
\[
 z\prod_i(y-F_i) = \sum_i Q_i\prod_{j \ne i}(y-F_j).
\]
On branch \(i\) the right side has order \(l_i+\sum_{j \ne i}(F_i\cdot F_j)\). By de Jong and van Straten~\cite[Theorem~2.4]{DJV}, the normalization of this hypersurface is \(X(C_{\mathrm{tot}},l)\) over the plane. The finite birational projection therefore identifies the central fiber with \(X(C_{\mathrm{tot}},l)\) by the identity on the plane function field.
\end{proof}

\begin{lemma}\label{lem:picture-disc-comparison}
For every picture-deformation disc \(\Delta \to T'\) through \(T'_0\), the pullback \(\mathcal{X}\times_{T'}\Delta \to \Delta\) is isomorphic to the associated de Jong--van Straten deformation with the prescribed identification of the central surface.
\end{lemma}
\begin{proof}
For a picture with the prescribed incidences, this construction gives the open blowup described by de Jong and van Straten~\cite[Construction~4.3]{DJV}. At an ordinary intersection \((a,b)\), put \(v = x-a\) and write \(F_i(a+v) = b+s_i v+v^2R_i(v)\) and \(Q_i(a+v) = v q_i(v)\) for each incident branch, with \(q_i(0) \ne 0\). In the chart \(y-b = vs\) the fraction \(Q_i/(y-F_i)\) equals \(q_i(v)/(s-s_i-vR_i(v))\). Its restriction to the exceptional line is \(q_i(0)/(s-s_i)\). In the other chart \(v = w(y-b)\) the fraction is \(wq_i(v)/(1-w(s_i+vR_i(v)))\), regular at \(w = 0\). The open subset of the blowup on which all these fractions are regular is smooth and meets the exceptional line in the complement of the incident strict transforms.

On a disc \(\Delta\) whose general point represents a picture with the prescribed incidences, put \(f_i = y-F_i\), \(f = \prod_i f_i\), and \(d_i = \prod_{j \ne i}(F_i-F_j)\).

The analytic space over the disc is defined by adjoining \(Q_i/f_i\) to the local plane algebra. It depends only on the decorated branches. Indeed another equation of branch \(i\) is \(a_i f_i\), and another lift of its decoration generator is \(b_iQ_i+c_i f_i\), with \(a_i,b_i\) units. These replacements generate the same algebra.

On the normalization of the union of the graphs, the conductor on branch \(i\) is \((d_i)\). A plane function supported on that branch modulo \(f\) is divisible by all \(f_j\) for \(j \ne i\), hence by their product, whose restriction is \(d_i\). In their proof, de Jong and van Straten~\cite[Theorem~4.4]{DJV} construct the surface family by simultaneously normalizing \(zf = g\), where the restriction of \(g\) to each branch generates the product of its conductor and decoration ideals. Hence \(g|_i = \varepsilon_iQ_id_i\) for a unit \(\varepsilon_i\) on branch \(i\). Lifting the units to the plane gives
\[
 g/f = c+\sum_i \varepsilon_i Z_i
\]
for a plane function \(c\), since subtracting the indicated numerators gives a multiple of \(f\). This defines a finite map of the pullback family to \(zf = g\). Indeed on the central axes above \(x = y = 0\), the translated coordinate \(z-c\) vanishes only at their common origin. The map is an isomorphism where \(f \ne 0\). The pullback family is normal by flatness over the smooth disc, normality of its central fiber and smoothness of its other fibers. It is therefore the normalization used in the picture deformation. The comparison induces \(\mathrm{id}_{X(C_{\mathrm{tot}},l)}\) on the central fiber, since both maps agree on the dense open subset of the plane where \(f \ne 0\). For the same reason a coordinate change restricting to the identity on the central plane induces the identity on \(X(C_{\mathrm{tot}},l)\).
\end{proof}

\begin{lemma}\label{lem:v26-picture-central-resolution}
The restriction of \(\mathcal{X}\) to \(T'_0\) admits a simultaneous labeled minimal good resolution. This resolved family and its contraction are locally trivial. A classifying map for a local trivialization to the minimal semi-universal base of \(X\) is constant on \(T'_0\).
\end{lemma}
\begin{proof}
The space \(T'_0\) is smooth by Lemma~\ref{mcr:picture-torus}, and all decoration points there lie at the origin, so \(Q_i = x^{l_i}\). Blow up the successive common sections of the branches and then their separate sections up to their decoration orders, as in Lemma~\ref{sw:lem-decorated-presentation}. The prescribed contacts are constant on \(T'_0\), so at each stage the distinct centers are disjoint sections. After \(k\) blowups along branch \(i\), write \(y = J_{k-1}F_i+x^kw\), where \(J_{k-1}\) denotes the Taylor polynomial through degree \(k-1\). In this chart the ratio \(Z_i\) is
\[
 \frac{x^{l_i-k}}{w-(F_i-J_{k-1}F_i)/x^k}.
\]
Before \(k = l_i\) its only remaining base point on this exceptional line is the point of the strict transform of branch \(i\). At \(k = l_i\) it is a reciprocal affine coordinate. Thus the blowups resolve the graph of all maps \([Q_i:f_i]\) to \(\mathbb{P}^1\). The map to the graph closure is proper, since the blowups are proper over the plane. Restriction to the product of the affine ratio charts remains proper and removes exactly the strict transforms of the branches. In these affine charts the graph closure has the algebra generated by the \(Z_i\). Indeed, the presentation and \(R\)-module basis in Lemma~\ref{lem:v26-picture-surface-family} remain valid on \(T'_0\) and identify this algebra with a subalgebra of the meromorphic functions on the plane family.

Every nonterminal exceptional curve is contracted, since all ratios are generically zero there. Each terminal curve maps nonconstantly by its reciprocal coordinate. This is the simultaneous labeled minimal good resolution of the displayed family, with the graph of Lemma~\ref{sw:lem-decorated-presentation}. Its target is normal by flatness and normality of the fibers over the smooth base \(T'_0\), so the direct image of the structure sheaf is its structure sheaf.

For a minimal good resolution \(Z\) with reduced exceptional divisor \(E\), the tangent space for deformations of the resolution preserving \(E\) with its crossings is \(H^1(Z,\Theta_Z(-\log E))\) (see Wahl~\cite{Wahl1976} and Wahl~\cite[p.~126]{Wahl2017}). Quotient-cusps are rational and taut (see Neumann and Wahl~\cite{NW}), so this group vanishes by Wahl~\cite[Theorem~9.1]{Wahl2017}. Its semi-universal base is therefore a point. Locally on \(T'_0\) the resolved pair is a product with its components labeled, and the direct image description gives a product after contraction.

A classifying map to the minimal semi-universal base is constant on \(T'_0\). Indeed, on an arc of the trivial family a nonconstant map would have a first nonzero term of order \(n\), with nonzero Kodaira--Spencer class by minimality. Any change of the trivialization modulo \(t^n\) extends one order further. After removal of its constant automorphism, its logarithm is a nilpotent derivation whose coefficients are derivations of the central algebra, and these extend coefficient by coefficient. Thus the class at order \(n\) must vanish.
\end{proof}

\subsection{Automorphisms and smoothing components}\label{sec:picture-automorphisms}

We compare the smoothing components determined by local trivializations of the surface family along \(T'_0\). The transition automorphisms preserve the labeled resolution graph. We first describe their action on smoothing components and then apply the connectedness of \(T'_0\).

\begin{lemma}\label{lem:v26-graph-diagonal-action}
Let \(\psi\) be an automorphism of \(X\) preserving the labeled resolution graph. There is \(t \in \mathcal{D}_X\) such that \(t^{-1}\psi\) admits a lift to \(X^\#\) commuting with the deck involution and fixing the exceptional cycle of the minimal resolution pointwise.
\end{lemma}
\begin{proof}
To lift \(\psi\) to \(X^\#\), write the canonical algebra as \(\mathcal{O}_X\oplus\omega_X\) using a trivialization of \(\omega_X^{[2]}\). Pullback changes this trivialization by a unit. The unit has a holomorphic square root near the singular point, so the action on \(\omega_X\) can be rescaled to preserve multiplication. The two lifts differ by the deck involution \(\iota\). Both commute with \(\iota\) and lift to the minimal resolution \(Z^\#\). The action on the cycle graph descends to the identity on the ordered central chain, so, after composition with \(\iota\) if necessary, we have a lift \(\widetilde{\psi}\) preserving each component and fixing its two nodes. For a cycle of length two we distinguish the two nodes in making this choice.

In coordinates with the two nodes of each component at zero and infinity, \(\widetilde{\psi}\) acts there by a scalar \(s_i\). Transition of the normal coordinate at adjacent nodes gives \(s_{i-1}s_{i+1} = s_i^{d_i'}\), where \(-d_i'\) is the self-intersection. In the coordinates of Lemma~\ref{lem:free-antiholomorphic-dual-plumbing}, the translation by \(\delta\) has scalar \(\exp(2\pi\sqrt{-1}\det(v_i,\delta))\) on the component with primitive ray \(v_i\). Two adjacent rays form a lattice basis, so their scalars determine \(\delta\) modulo the ray lattice \(N\). Since \(v_{i-1}+v_{i+1} = d_i'v_i\), the translation has the required scalars on every ray. Periodicity on two adjacent rays gives \((A-I)\delta \in N\) for the lattice monodromy \(A\), so the translation descends to \(X^\#\). Conjugation by \(\iota\) acts compatibly on translations and on their scalars. The scalars of \(\widetilde{\psi}\) are compatible with \(\iota\), hence the unique translation \(\widetilde{t}\) with these scalars commutes with \(\iota\) and descends to \(t \in \mathcal{D}_X\). Thus \(\widetilde{t}^{-1}\widetilde{\psi}\) fixes the exceptional cycle pointwise.
\end{proof}

\begin{lemma}\label{lem:v26-pointwise-cycle-action}
Suppose an automorphism \(\phi\) of \(X\) admits a lift to \(X^\#\) commuting with the deck involution and fixing the exceptional cycle of the minimal resolution pointwise. Then \(\phi\) acts trivially on \(\mathscr{B}(X)\).
\end{lemma}
\begin{proof}
Let \(\widetilde{\phi}\) be the equivariant lift of \(\phi\), and let \(E^\#\) be the exceptional cycle. Its action on the conormal line bundle \(\mathcal{I}/\mathcal{I}^2\), where \(\mathcal{I}\) is the ideal of \(E^\#\), is multiplication by a global unit of this connected proper cycle. At a node the two tangent multipliers are one, so the unit is one. Thus \(\widetilde{\phi}^*-1\) raises the \(\mathcal{I}\)-adic filtration. The theorem on formal functions identifies \(\widehat{\mathcal{O}}_{X^\#}\) with \(\varprojlim_k H^0(Z^\#,\mathcal{O}/\mathcal{I}^k)\), since \(\mathcal{I}\) and \(\mathfrak{m}_{X^\#}\mathcal{O}_{Z^\#}\) have the same radical. On each quotient \(\exp(a\log\widetilde{\phi}^*)\) is polynomial in \(a\) and is multiplicative for \(a \in \mathbb{N}\), hence for every \(a \in \mathbb{C}\). At \(a = 1/n\) these maps give compatible \(n\)-th roots on the finite quotients. They commute with \(\iota\), so their inverse limit restricts to an \(n\)-th root of \(\phi^*\) on \(\widehat{\mathcal{O}}_X = (\widehat{\mathcal{O}}_{X^\#})^\iota\).

The analytic smoothing components correspond to the smoothing components of the completed base, since the analytic local rings are excellent and henselian. The completed semi-universal base is a minimal hull for continuous deformations of \(\widehat{\mathcal{O}}_X\). Indeed, completion of a degreewise finite free resolution of the analytic cotangent complex computes the continuous tangent and obstruction groups. These groups are supported at the isolated point, so completion preserves them and the small-extension criterion gives versality and minimality.

A formal automorphism of \(\widehat{\mathcal{O}}_X\) changes the central identification on the family over each completed smoothing component. A general smoothing arc of that component determines the component of the resulting classifying map independently of its choice, by Lemma~\ref{lem:v26-formal-smoothing-component}. The full image lies in this component because the completed component is irreducible and its general point has smooth fiber. Changing the identification commutes with pullback, so the inverse automorphism gives the inverse permutation, and taking a power of an automorphism takes the same power of its permutation. For analytic automorphisms this agrees with the original action on components.

Choose \(n\) divisible by the exponent of the symmetric group of this finite set. The \(n\)-th root constructed above then shows that \(\phi\) fixes every smoothing component.
\end{proof}

\begin{lemma}\label{mcr:picture-orbit}
All components in \(\mathscr{B}(X)\) represented by pictures with the same incidence matrix lie in one \(\mathcal{D}_X\)-orbit.
\end{lemma}
\begin{proof}
Fix a component represented by the given matrix, and choose a picture deformation over a disc that represents it. By Lemma~\ref{lem:v26-picture-polynomial-chart}, coordinate changes identify the parametrized branches with a family in our chart with central coefficient tuple \(\alpha^0\). Under these changes, the decoration divisors on the punctured disc extend to the prescribed flat decoration. Indeed, on the punctured disc each decoration point lies on exactly two of \(A,B,C\) by Proposition~\ref{sw:prop-picture-defect-count}. Any two such pairs share a branch, which is a graph over \(x\), so distinct decoration points have distinct abscissae. After a finite base change the points are sections, and their divisors on each branch extend across the origin as the given flat decoration, since the monic decoration polynomials agree on the punctured disc and hence on the whole disc.

The resulting arc in the closure of the locus of pictures with the prescribed incidences lifts to \(T'\) after a further finite base change, by taking a component of the pullback of the finite normalization that dominates the disc and normalizing it. Lemma~\ref{lem:picture-disc-comparison} identifies its surface family with the original smoothing as a deformation of \(X\). Consequently the local irreducible component of \(T'\) at the lifted point has classifying image in the represented component, since its image is irreducible and contains an arc whose general point belongs to that component alone.

Apply this to two represented components over \(\alpha^0\). By Lemma~\ref{lem:v26-picture-central-resolution}, over a local trivialization of the central family a single classifying map takes \(T'_0\) to the origin. Its irreducible source near a point of \(T'_0\) has image in one component, which is therefore the same at nearby points of \(T'_0\). On an overlap, the transition automorphism of \(X\) carries the component determined by one trivialization to that determined by the other. Indeed, after applying this automorphism, Lemma~\ref{lem:analytic-arc-component} applies to the surface smoothing induced by an arc through the common point whose general picture has the prescribed incidences. By Lemma~\ref{mcr:picture-torus} a path in \(T'_0\) joins the two points over \(\alpha^0\) and projects to a loop in \(U\). Composing the local trivializations of the labeled resolution along this path gives an automorphism \(\psi\) of \(X\) preserving the labeled graph and taking the first component to the second.

Lemma~\ref{lem:v26-graph-diagonal-action} gives \(t \in \mathcal{D}_X\) such that \(t^{-1}\psi\) has an equivariant lift fixing the exceptional cycle pointwise. By Lemma~\ref{lem:v26-pointwise-cycle-action}, \(t^{-1}\psi\) fixes each component. Thus \(t\) carries the first component to the second. Undoing the recorded exchange of the roles of \(A,B\), if any, gives the assertion for the original labeled presentation.
\end{proof}

\subsection{Recovery of the incidence matrix}\label{sec:incidence-recovery}

For a standard decorated curve, N\'{e}methi and Popescu-Pampu~\cite[Theorem~4.3.3]{NPPsand} recover the incidence matrix, up to column permutation, from the Milnor fiber with its boundary marking. For our fixed labeled presentation we show that the subgroup \(K\) and the filling lattice with its boundary discriminant map determine the lattice of their capped manifold with its labeled classes. This suffices to recover the incidence matrix and allows us to apply Proposition~\ref{mck:effective-test} and Lemma~\ref{mcr:picture-orbit}.

Use the subgroups \(I = K^\perp \subset K \subset A_L = H_1(L;\mathbb{Z})\) and the identification \(\beta:M^*/M \to K/I\) of \eqref{mck:discriminant}, where \(M = H_2(F;\mathbb{Z})\). The group \(M\) is free by the incidence sequence.

We use the cap associated with the fixed decorated presentation. Let \(\mathbb{B} \subset \mathbb{C}^2\) be the ball containing the decorated curve, and take a copy \(\mathbb{B}'\) with the opposite orientation. Attach to \(\mathbb{B}'\) one \(2\)-handle along each copied branch knot, with framing \(-l_i\). The resulting manifold is \(W\). The union of the \(i\)-th handle core and its copied branch disc defines a sphere \(\Sigma_i\). On the filling side, the attaching circles are regular fibers of the corresponding plumbing pieces, with the plumbing framings increased by one (see N\'{e}methi and Popescu-Pampu~\cite[Lemmas~4.2.4 and~4.2.5]{NPPsand}). The boundary identification gives an orientation-reversing attaching map \(\gamma\colon\partial W \to \partial F\). Thus \(F\cup_\gamma W\) is the oriented closed manifold obtained by joining the blown-up ball to \(\mathbb{B}'\). Write \(L_W\) for the intersection lattice of \(W\), with the labeled classes \([\Sigma_i]\).
\begin{lemma}\label{mcr:cap-picture}
For the fixed labeled decorated presentation, the subgroup \(K \subset A_L\) and the isometry class of \((M,\beta)\), with \(K/I\) fixed, determine the incidence matrix of a generic picture up to a permutation of its columns.
\end{lemma}
\begin{proof}
The presentation of Lemma~\ref{sw:lem-decorated-presentation} is standard. For this fixed decorated curve, the canonical identification of the Milnor boundaries extends, up to isotopy, the identity outside a tubular neighborhood of the branch link (see N\'{e}methi and Popescu-Pampu~\cite[Section~2.1 and the discussion after Proposition~3.3.6]{NPPsand}). By Lemma~\ref{lem:picture-disc-comparison}, this boundary transport agrees with that of the surface family. Both pictures therefore use the same ordered framed attaching link.

The cap \(W\) has trivial first homology. Identify \(A_{L_W} = L_W^*/L_W\) with \(A_L\) by sending the class of a relative cap cycle \(u\) to \(-\gamma_*(\partial u)\), and put \(A_M = M^*/M\). In the negative diagonal intersection lattice of \(F\cup_\gamma W\), the quotient by \(L_W\oplus M\) is the following subgroup of \(A_{L_W}\oplus A_M\).
\[
 \{(a,x):a \in K,\quad a+I = \beta(x)\}.
\]
Indeed the relative restrictions of a closed cycle have canceling boundaries. Conversely, the displayed condition permits a change by relative torsion on the filling side that makes the boundaries cancel, and the relative cycles then glue. This subgroup determines the intersection lattice of \(F\cup_\gamma W\) together with its labeled classes \([\Sigma_i]\). Its vectors of square \(-1\) are the signed elements of a diagonal basis. Every decoration point lies on a labeled branch. Thus for each basis vector there is a unique choice of sign for which its intersections with all \([\Sigma_i]\) are nonnegative. These intersections recover the matrix up to column permutation (see N\'{e}methi and Popescu-Pampu~\cite[Lemma~4.3.1, Proposition~4.3.2 and Theorem~4.3.3]{NPPsand}).
\end{proof}

For an admissible ordered chain \(k\), put
\[
 \mathscr{B}_k = \{B \in \mathscr{B}(X):\kappa(B) = k\},
\]
and let \(C_k\) be any component obtained from the construction of Section~\ref{sec:standard-construction}. By Theorem~\ref{thm:input-recovery}, \(\kappa(C_k) = k\). The next theorem identifies \(\mathscr{B}_k\) with the diagonal orbit of \(C_k\).

\begin{theorem}\label{mc:reduced-orbit}
For every \(B_0 \in \mathscr{B}(X)\) one has
\[
 \{B \in \mathscr{B}(X):\kappa(B) = \kappa(B_0)\}
 = \mathcal{D}_X B_0 .
\]
Consequently, for every admissible ordered chain \(k\) and every component \(C_k\) obtained from the construction of Section~\ref{sec:standard-construction} for \(k\), one has \(\mathscr{B}_k = \mathcal{D}_X C_k\).
\end{theorem}
\begin{proof}
Fix \(B\) with \(\kappa(B) = \kappa(B_0)\). Proposition~\ref{mck:effective-test} gives \(C \in \mathcal{D}_X B_0\) with the same kernel \(J\) of the canonical-cover boundary map and the same filling lattice with its boundary discriminant map \([M,\beta]\) as \(B\). The kernel \(J\) determines \(K\) by \eqref{mck:peripheral}. For one fixed labeled decorated presentation, Lemma~\ref{mcr:cap-picture} now identifies the incidence matrices of pictures representing \(B\) and \(C\) up to a permutation of columns. By Lemma~\ref{mcr:picture-orbit}, \(B \in \mathcal{D}_X C = \mathcal{D}_X B_0\). The opposite inclusion follows from diagonal invariance of \(\kappa\) in Proposition~\ref{mc:recovery}. By Theorem~\ref{thm:input-recovery}, the construction of Section~\ref{sec:standard-construction} realizes every admissible chain \(k\), and every component \(C_k\) obtained in this way satisfies \(\kappa(C_k) = k\). Taking \(B_0 = C_k\) gives the last assertion.
\end{proof}

Theorem~\ref{mc:reduced-orbit}, together with the surjectivity of \(\kappa\) in Theorem~\ref{thm:input-recovery}, proves Theorem~\ref{thm:reduced-components}.

\begin{corollary}\label{mc:reduced-criterion}
Assume that the fundamental cycle is reduced and \(q \ge 3\). For every admissible ordered chain \(k\), the incidence \(\nu_q(k)\) at the distinguished vertex is one or two. If it is one, \(\mathscr{B}_k\) consists of a single smoothing component. If it is two, \(\mathscr{B}_k\) contains at least two distinct components.
\end{corollary}
\begin{proof}
By Theorem~\ref{mc:reduced-orbit}, \(\mathscr{B}_k = \mathcal{D}_X C_k\) for a component \(C_k\) constructed from \(k\). By Lemma~\ref{sw:lem-reduced-fundamental-cycle} and the dual-weight formula in Section~\ref{sec:triangulations}, the reduced condition gives \(d_0 = d_q = 2\), so \(H = 2\) and \(1 \le \nu_q(k) \le 2\). By Proposition~\ref{sw:prop-triangulation-pair-equivalence} the sum of the weights of the two invariant toric boundary components is \(2\nu_q(k)\). Hence the number of internal blowup orbits on the two invariant boundary components is
\[
                  \eta_0+\eta_q = H-\nu_q(k) = 2-\nu_q(k).
\]
For \(\nu_q(k) = 1\) an internal blowup orbit lies on an invariant boundary component, and by Corollary~\ref{cor:axial-diagonal-orbit} the orbit \(\mathcal{D}_X C_k\) consists of a single component. For \(\nu_q(k) = 2\) there is no internal blowup orbit on either invariant boundary component, and Proposition~\ref{mc:orbit-comparison} gives at least two distinct components in the orbit.
\end{proof}

\begin{example}\label{mcr:q35}
For \(X = Q(3,5)\), the fundamental cycle is reduced and the ordered dual weights are \((d_0;d_1,d_2,d_3;d_4) = (2;2,2,3;2)\). Both triangulations of the quadrilateral are admissible. The diagonal joining vertices \(1\) and \(3\) gives the chain \((2,1,2)\) with \(\nu_4 = 1\), and the diagonal joining vertices \(2\) and \(4\) gives \((1,2,1)\) with \(\nu_4 = 2\). By Corollary~\ref{mc:reduced-criterion}, exactly one smoothing component has chain \((2,1,2)\), and at least two have chain \((1,2,1)\).
\end{example}

\section*{Declarations}

\subsection*{Data availability}

All data supporting the results of this article are included in the article.

\subsection*{Competing interests}

The authors declare that they have no competing interests.

\subsection*{Declaration of AI use}

The authors used ChatGPT-6 Astra (OpenAI) to assess the feasibility of several extensions they proposed and to check the list of cusps in Table~\ref{tab:ten-cusps} against the criteria proved in this paper. They also used the model to improve the clarity of the exposition and to help identify errors. The authors take full responsibility for the contents of this paper.


\begin{thebibliography}{99}

\bibitem{Altmann1998} K. Altmann, \emph{P-resolutions of cyclic quotients from the toric viewpoint}, in \emph{Singularities (Oberwolfach, 1996)}, Progr. Math. \textbf{162}, Birkh\"auser, Basel, 1998, 241--250, \href{https://doi.org/10.1007/978-3-0348-8770-0_12}{doi:10.1007/978-3-0348-8770-0\_12}.

\bibitem{ArtinAnalytic} M. Artin, \emph{On the solutions of analytic equations}, Invent. Math. \textbf{5} (1968), 277--291, \href{https://doi.org/10.1007/BF01389777}{doi:10.1007/BF01389777}.

\bibitem{BGMSperner} E. Boros, V. Gurvich and M. Milani\v{c}, \emph{Decomposing 1-Sperner hypergraphs}, Electron. J. Combin. \textbf{26} (2019), no.~3, Paper No.~3.18, \href{https://doi.org/10.37236/7890}{doi:10.37236/7890}.

\bibitem{BrownCohomology} K.~S.~Brown, \emph{Lectures on the cohomology of groups}, in \emph{Cohomology of groups and algebraic K-theory}, Adv. Lect. Math. \textbf{12}, International Press, 2010, 131--166.

\bibitem{BFDef} R.-O. Buchweitz and H. Flenner, \emph{Deformation Theory}, lecture notes, \url{https://grk1670.math.uni-hamburg.de/moduli2013/BuchweitzFlenner-Defotheory.pdf}.

\bibitem{Christophersen1991} J.~A.~Christophersen, \emph{On the components and discriminant of the versal base space of cyclic quotient singularities}, in \emph{Singularity Theory and its Applications, Warwick 1989, Part I}, Lecture Notes in Math. \textbf{1462}, Springer, Berlin, 1991, 81--92, \href{https://doi.org/10.1007/BFb0086376}{doi:10.1007/BFb0086376}.

\bibitem{ConleyOvsienko} C.~H.~Conley and V.~Ovsienko, \emph{Quiddities of polygon dissections and the Conway--Coxeter frieze equation}, Ann. Sc. Norm. Super. Pisa Cl. Sci. (5) \textbf{24} (2023), no.~4, 2125--2170, \href{https://doi.org/10.2422/2036-2145.202109_025}{doi:10.2422/2036-2145.202109\_025}.

\bibitem{ConwayCoxeter} J.~H.~Conway and H.~S.~M.~Coxeter, \emph{Triangulated polygons and frieze patterns}, Math. Gazette \textbf{57} (1973), no.~400, 87--94, \href{https://doi.org/10.2307/3615344}{doi:10.2307/3615344}, and no.~401, 175--183, \href{https://doi.org/10.2307/3615561}{doi:10.2307/3615561}.

\bibitem{DJVS90} T. de Jong and D. van Straten, \emph{Deformations of the normalization of hypersurfaces}, Math. Ann. \textbf{288} (1990), 527--547, \href{https://doi.org/10.1007/BF01444547}{doi:10.1007/BF01444547}.

\bibitem{DJVS91} T. de Jong and D. van Straten, \emph{On the base space of a semi-universal deformation of rational quadruple points}, Ann. of Math. (2) \textbf{134} (1991), 653--678, \href{https://doi.org/10.2307/2944359}{doi:10.2307/2944359}.

\bibitem{DJVS92} T. de Jong and D. van Straten, \emph{A construction of \(\mathbb{Q}\)-Gorenstein smoothings of index two}, Internat. J. Math. \textbf{3} (1992), 341--347, \href{https://doi.org/10.1142/S0129167X92000126}{doi:10.1142/S0129167X92000126}.

\bibitem{DJV} T. de Jong and D. van Straten, \emph{Deformation theory of sandwiched singularities}, Duke Math. J. \textbf{95} (1998), 451--522, \href{https://doi.org/10.1215/S0012-7094-98-09513-8}{doi:10.1215/S0012-7094-98-09513-8}.

\bibitem{DM} F. Deloup and G. Massuyeau, \emph{Quadratic functions and complex spin structures on three-manifolds}, Topology \textbf{44} (2005), 509--555, \href{https://doi.org/10.1016/j.top.2004.11.003}{doi:10.1016/j.top.2004.11.003}.

\bibitem{Doan} A.-K. Doan, \emph{Equivariant deformations of isolated singularities and applications}, arXiv:2606.09199 (2026).

\bibitem{EF} P. Engel and R. Friedman, \emph{Smoothings and rational double point adjacencies for cusp singularities}, J. Differential Geom. \textbf{118} (2021), no.~1, 23--100, \href{https://doi.org/10.4310/jdg/1620272941}{doi:10.4310/jdg/1620272941}. 

\bibitem{Greuel} G.-M. Greuel, \emph{Deformation and smoothing of singularities}, \href{https://arxiv.org/abs/1903.03661}{arXiv:1903.03661} (2019).

\bibitem{GHKmirror} M. Gross, P. Hacking, and S. Keel, \emph{Mirror symmetry for log Calabi--Yau surfaces I}, Publ. Math. Inst. Hautes \'{E}tudes Sci. \textbf{122} (2015), 65--168, \href{https://doi.org/10.1007/s10240-015-0073-1}{doi:10.1007/s10240-015-0073-1}.

\bibitem{GHK} M. Gross, P. Hacking, and S. Keel, \emph{Moduli of surfaces with an anti-canonical cycle}, Compos. Math. \textbf{151} (2015), 265--291, \href{https://doi.org/10.1112/S0010437X14007611}{doi:10.1112/S0010437X14007611}. 

\bibitem{Jiang} Y. Jiang, \emph{Equivariant smoothing of cusp singularities}, \href{https://arxiv.org/abs/2302.00637v3}{arXiv:2302.00637v3} (2025).

\bibitem{KN} J. Koll\'{a}r and A. N\'{e}methi, \emph{Holomorphic arcs on singularities}, Invent. Math. \textbf{200} (2015), no.~1, 97--147, \href{https://doi.org/10.1007/s00222-014-0530-3}{doi:10.1007/s00222-014-0530-3}. 

\bibitem{LeeNakayama2018} Y.~Lee and N.~Nakayama, \emph{Grothendieck duality and \(\mathbb{Q}\)-Gorenstein morphisms}, Publ. Res. Inst. Math. Sci. \textbf{54} (2018), 517--648, \href{https://doi.org/10.4171/PRIMS/54-3-3}{doi:10.4171/PRIMS/54-3-3}.

\bibitem{Looijenga1981} E. Looijenga, \emph{Rational surfaces with an anti-canonical cycle}, Ann. of Math. (2) \textbf{114} (1981), no.~2, 267--322, \href{https://doi.org/10.2307/1971295}{doi:10.2307/1971295}.

\bibitem{LW} E. Looijenga and J. Wahl, \emph{Quadratic functions and smoothing surface singularities}, Topology \textbf{25} (1986), 261--291, \href{https://doi.org/10.1016/0040-9383(86)90044-3}{doi:10.1016/0040-9383(86)90044-3}.

\bibitem{MondVersal} D.~Mond, \emph{Some open problems in the theory of singularities of mappings}, J. Singul. \textbf{12} (2015), 141--155, \href{https://doi.org/10.5427/jsing.2015.12j}{doi:10.5427/jsing.2015.12j}.

\bibitem{NPPsand} A. N\'{e}methi and P. Popescu-Pampu, \emph{On the Milnor fibers of sandwiched singularities}, Int. Math. Res. Not. IMRN \textbf{2010} (2010), no.~6, 1041--1061, \href{https://doi.org/10.1093/imrn/rnp167}{doi:10.1093/imrn/rnp167}.

\bibitem{NPPcyclic} A.~N\'{e}methi and P.~Popescu-Pampu, \emph{On the Milnor fibres of cyclic quotient singularities}, Proc. Lond. Math. Soc. (3) \textbf{101} (2010), 554--588, \href{https://doi.org/10.1112/plms/pdq007}{doi:10.1112/plms/pdq007}.

\bibitem{NW} W. D. Neumann and J. Wahl, \emph{Universal abelian covers of quotient-cusps}, Math. Ann. \textbf{326} (2003), 75--93, \href{https://doi.org/10.1007/s00208-002-0405-6}{doi:10.1007/s00208-002-0405-6}. 

\bibitem{PS} H.~Park and D.~Shin, \emph{Positivity of Wahl defects and specialization of reflexive powers of the canonical sheaf}, \href{https://arxiv.org/abs/2610.21092v2}{arXiv:2610.21092v2} (2026).

\bibitem{Pinkham} H. C. Pinkham, \emph{Automorphisms of cusps and Inoue--Hirzebruch surfaces}, Compositio Math. \textbf{52} (1984), no.~3, 299--313.

\bibitem{Shinder} E. Shinder, \emph{The Bogomolov--Prokhorov invariant of surfaces as equivariant cohomology}, Bull. Korean Math. Soc. \textbf{54} (2017), no.~5, 1725--1741, \href{https://doi.org/10.4134/BKMS.b160689}{doi:10.4134/BKMS.b160689}. 

\bibitem{Simonetti} A. Simonetti, \emph{\(\mathbb{Z}/2\mathbb{Z}\)-equivariant smoothings of cusp singularities}, Trans. Amer. Math. Soc., published electronically (2026), \href{https://doi.org/10.1090/tran/9714}{doi:10.1090/tran/9714}. References to numbered results and tables follow \href{https://arxiv.org/abs/2201.02871v1}{arXiv:2201.02871v1}.

\bibitem{Stevens91Quad} J. Stevens, \emph{Partial resolutions of rational quadruple points}, Internat. J. Math. \textbf{2} (1991), 205--221, \href{https://doi.org/10.1142/S0129167X91000144}{doi:10.1142/S0129167X91000144}.

\bibitem{Stevens1991Cyclic} J. Stevens, \emph{On the versal deformation of cyclic quotient singularities}, in \emph{Singularity Theory and its Applications, Warwick 1989, Part I}, Lecture Notes in Math. \textbf{1462}, Springer, Berlin, 1991, 302--319, \href{https://doi.org/10.1007/BFb0086390}{doi:10.1007/BFb0086390}.

\bibitem{Viro} O.~Viro, \emph{Complex orientations of real algebraic surfaces}, in \emph{Topology of Manifolds and Varieties}, Adv. Soviet Math. \textbf{18} (1994), 261--284, \href{https://doi.org/10.1090/advsov/018/15}{doi:10.1090/advsov/018/15}. 

\bibitem{Wahl1976} J.~Wahl, \emph{Equisingular deformations of normal surface singularities, I}, Ann. of Math. (2) \textbf{104} (1976), 325--356, \href{https://doi.org/10.2307/1971049}{doi:10.2307/1971049}.

\bibitem{Wahl2017} J. Wahl, \emph{The number of equisingular moduli of a rational surface singularity}, Methods Appl. Anal. \textbf{24} (2017), 125--154, \href{https://doi.org/10.4310/MAA.2017.v24.n1.a9}{doi:10.4310/MAA.2017.v24.n1.a9}. 

\end{thebibliography}
\end{document}